\documentclass[11pt]{article}
\usepackage{graphicx} 
\usepackage{amsmath}
\usepackage{amsfonts}
\usepackage{amssymb}
\usepackage{amsthm}
\usepackage{bbm}
\usepackage{enumitem}
\usepackage{mathrsfs}
\usepackage[margin=1in]{geometry}
\usepackage{xcolor}
\usepackage[colorlinks,linkcolor=blue,citecolor=blue,urlcolor=blue]{hyperref}

\newcommand{\cA}{\mathcal{A}}
\newcommand{\cB}{\mathcal{B}}
\newcommand{\cC}{\mathcal{C}}
\newcommand{\cD}{\mathcal{D}}
\newcommand{\cE}{\mathcal{E}}
\newcommand{\cF}{\mathcal{F}}
\newcommand{\cH}{\mathcal{H}}
\newcommand{\cL}{\mathcal{L}}

\newcommand{\cP}{\mathcal{P}}
\newcommand{\cT}{\mathcal{T}}
\newcommand{\cW}{\mathcal{W}}
\newcommand{\cM}{\mathcal{M}}

\newcommand{\cX}{\mathcal{X}}

\newcommand{\R}{\mathbb R}

\newcommand{\Z}{\mathbb Z}

\newcommand{\dd}{\mathrm{d}}
\newcommand{\1}{\mathbbm{1}}

\newcommand{\Lip}{\textnormal{Lip}}

\newcommand{\dbE}{\mathbb{E}}
\newcommand{\dbF}{\mathbb{F}}
\newcommand{\dbM}{\mathbb{M}}
\newcommand{\dbN}{\mathbb{N}}
\newcommand{\dbP}{\mathbb{P}}
\newcommand{\dbQ}{\mathbb{Q}}

\newcommand{\dbK}{\mathbb{K}}
\newcommand{\dbS}{\mathbb S}
\newcommand{\dbL}{\mathbb L}

\DeclareMathOperator*{\argmin}{\arg\!\min}

\DeclareMathOperator{\trace}{tr}

\DeclareMathOperator{\sgn}{sgn}

\numberwithin{equation}{section}

\newcommand{\transpose}{\mathsf{T}}
\newcommand{\ie}{{\it{i.e.}}}
\newcommand{\abs}[1]{\left\vert#1\right\vert}
\newcommand{\norm}[1]{\left\|#1\right\|}

\newtheorem{thm}{Theorem}[section]
\newtheorem{lem}[thm]{Lemma}
\newtheorem{cor}[thm]{Corollary}
\newtheorem{prop}[thm]{Proposition}
\newtheorem{rem}[thm]{Remark}

\newtheorem{defn}[thm]{Definition}
\newtheorem{assu}[thm]{Assumption}

\newif\ifshownotes
\shownotestrue

\title{Unbalanced optimal transport via branching diffusion processes}
\author{
	Wenjing Cao\thanks{Department of Mathematics, The Chinese University of Hong Kong. wjcao25@link.cuhk.edu.hk}
	\and Zhenjie Ren\thanks{LaMME, Universit\'e Evry Paris-Saclay. zhenjie.ren@univ-evry.fr}
        \and Xiaolu Tan\thanks{Department of Mathematics, The Chinese University of Hong Kong. xiaolu.tan@cuhk.edu.hk.}
}
\date{\today}

\begin{document}

\maketitle

\begin{abstract}
We consider a probabilistic, particle-based formulation of unbalanced optimal transport (OT) between two finite measures on $\R^d$ with possibly different total masses. 
In this formulation, the mass is carried by a controlled branching diffusion: each particle follows a controlled diffusion and, at a controlled rate, dies and is replaced by a random number of offspring.
The transport cost is the expected running cost of the controls, and the marginal constraints are imposed on the marginal measures induced by the branching process at the initial and terminal times.
We first introduce a strong formulation of the problem and an equivalent relaxed formulation.
In additive-cost scenarios, we relate the problem to an OT problem for a single diffusion carrying a multiplicative mass process and, 
for controlled dynamics with zero volatility, to classical dynamic and static formulations of unbalanced OT.
Under certain coercivity conditions, we prove that a Kantorovich-type duality holds with continuous dual potentials of polynomial growth,
along with the existence of an optimal branching diffusion.
Finally, we obtain a dual attainment result in a class of extended-real-valued functions, which characterizes the primal optimizers.
A counter-example of non-attainment of the dual problem with finite-valued potentials is provided.

\end{abstract}



\section{Introduction}\label{sec:intro}

Classical optimal transport (OT) compares measures of equal total mass by minimizing the cost of moving one onto the other (cf., e.g.,~\cite{villani2008optimal}).
In many applications, however, the measures to be compared do not have the same mass, or mass is naturally created and destroyed along the evolution.
This has motivated a large literature on \emph{unbalanced} optimal transport, in which the mass-conservation constraint is relaxed.
Typical approaches include the generalized Wasserstein distances of Piccoli and Rossi (cf.~\cite{piccoli2016properties}), the optimal entropy-transport problems and the Hellinger--Kantorovich distance of Liero, Mielke and Savar\'e (cf.~\cite{liero2018optimal}), and the dynamic and Kantorovich formulations of Chizat, Peyr\'e, Schmitzer and Vialard (cf.~\cite{chizat2018unbalanced}), in which the continuity equation of the Benamou--Brenier formulation is complemented by a source term,
and the branching Schr\"odinger bridge problem by Baradat and Lavenant~\cite{baradat2021regularized}.

In the OT theory, a cornerstone is the dynamic formulation of Benamou and Brenier~\cite{benamou2000computational}, which recasts classical OT as the minimization of a kinetic energy over curves of measures solving the continuity equation.
This Eulerian viewpoint underlies much of the modern theory of OT (cf.~\cite{villani2008optimal}), and it is precisely by complementing the continuity equation with a source term that the dynamic formulations of unbalanced OT in~\cite{chizat2018unbalanced,liero2018optimal} are obtained.
In the balanced case, the Eulerian formulation has a Lagrangian counterpart, given by laws of (controlled) processes on path space and connected to it by the superposition principle; with stochastic dynamics, this leads to the OT problems under controlled diffusions studied by Tan and Touzi~\cite{10.1214/12-AOP797} (see also~\cite{10.1214/20-AIHP1092,guo2021path}, and~\cite{henry2026bridging}, etc.).
In the unbalanced case, such a Lagrangian picture is less apparent: mass is created or destroyed, and thus cannot be carried by a single particle along its path.

In this paper, we follow such a Lagrangian picture to introduce a probabilistic, particle-based formulation of unbalanced OT via controlled \emph{branching diffusions}.
Each particle moves according to a controlled diffusion with characteristics $(\alpha,\beta)$ and, at a controlled rate $\gamma$, dies and gives birth to a random number of offspring with a fixed distribution $\mathbf{p}=(p_l)_{l\in\dbN}$, so that mass evolves through branching.
Given a pair of finite measures $\mu,\nu$ on $\R^d$, we define the optimal transport cost $C_D(\mu,\nu)$ in~\eqref{eq:branching_OT} by minimizing the expected running cost $J(\dbP)$ over all admissible laws $\dbP$ of controlled branching diffusions which induce the initial and terminal of marginal measures $\mu$ and $\nu$, respectively.
The induced marginale measures of a controlled branching diffusion solve, in the weak sense, a Fokker--Planck equation with a source term proportional to the branching rate, whose sign is determined by $\mathbf{p}$.
Our formulation can therefore be viewed as a particle-based lift of the dynamic formulation of unbalanced OT, which reduces to \cite{chizat2018unbalanced} with additive costs and zero volatility.
Meanwhile, it also allows for diffusive dynamics, controls acting on the drift, the diffusion coefficient and the branching rate, and general convex costs that may depend on the whole population of particles.
Without branching, it reduces to the problem of~\cite{10.1214/12-AOP797}.
In the unbalanced OT setting, the closest work to ours is~\cite{baradat2021regularized}, which characterizes a regularized unbalanced OT problem as an entropy minimization with respect to branching Brownian motion, \ie, as a branching analogue of the Schr\"odinger problem (cf.~\cite{leonard2014survey}).
Branching diffusions themselves date back to~\cite{ikeda1968branching,skorokhod1964branching}; their optimal control has been studied in both classical (cf.~\cite{nisio1985stochastic,claisse2018optimal,kharroubi2024stochastic}) and mean-field settings (cf.~\cite{claisse2025optimal,claisse2024mckean,claisse2023mean}), and they provide probabilistic representations of semi-linear PDEs (cf.~\cite{henry2019branching,henry2014numerical}).
\vspace{0.2em}

Our main contributions are threefold.
\vspace{0.2em}

\emph{(i) Equivalent formulations.}
We formulate the primal problem as a controlled martingale problem on the space of finite labelled point configurations, in both strong and relaxed forms, and show that they have the same value (see Subsections~\ref{subsec:strong} and~\ref{subsec:relaxed}).
For additive costs and bounded branching rates, we show that the branching problem is equivalent to an OT problem for a single classical diffusion carrying a multiplicative mass process (see Theorem~\ref{thm:classical_equivalence}) and, for zero volatility, to the dynamic and static (semi-coupling) formulations of~\cite{chizat2018unbalanced}, under a quadratic, resp.\ linear, coercivity of the cost in the drift (see Theorem~\ref{thm:dyn_static}).
This makes the above Lagrangian interpretation rigorous, and extends the equivalence of the dynamic and static formulations of~\cite{chizat2018unbalanced}, in particular to unbounded domains.

\vspace{0.2em}

\emph{(ii) Duality and existence of an optimal branching diffusion.}
Under a coercivity condition on the cost (see Assumption~\ref{coercivity_branching_transport_kernel}), we prove that $C_D$ is jointly convex and lower semi-continuous in the marginals (see Proposition~\ref{prop:branching_regularity}), that an optimal branching diffusion exists, and that a Kantorovich-type duality $C_D=V_D$ holds with continuous dual potentials of $p$th order growth (see Theorem~\ref{thm:branching_duality}).

\vspace{0.3em}

\emph{(iii) Dual attainment.}
The dual problem is in general not attained by continuous potentials of polynomial growth (see Remark~\ref{rem:attainment_example} for a counter-example).
We therefore extend the dual problem to a class of extended-real-valued measurable potentials, in which we prove the existence of a dual optimizer (see Theorem~\ref{thm:dual_attainment}), and we use it to characterize the primal optimizers (see Corollary~\ref{cor:primal_dual}).

Technically, our equivalence result (i) between the static, dynamic and the probabilistic formulations of the unbalanced OT relies mainly on the superposition principle for the continuity equation with reaction (cf.~\cite{almi2026lagrangian}), rather than the regularization argument of~\cite{chizat2018unbalanced}.
For duality result in (ii), the key step is the tightness of optimizing sequences, in the spirit of~\cite{10.1214/12-AOP797}.
In contrast to~\cite{10.1214/12-AOP797}, the sample paths of branching diffusions are c\`adl\`ag rather than continuous and take values in a non-Euclidean state space where the number of particles is unbounded.
To overcome this, we employ a Lyapunov function controlling both the population size and the spatial moments (see Subsection~\ref{subsec:moments}), together with Aldous' tightness criterion (cf.~\cite{aldous1978stopping}).
For (iii), we follow the approach of~\cite{beiglbock2025fundamental} for weak OT: we construct a maximizing sequence bounded in $\dbL^1(\nu)$, extract an a.e.\ convergent sequence of convex combinations by Koml\'os' theorem (cf.~\cite{delbaen2006general,komlos1967generalization}), and identify the limit by an Egorov-type argument.
The main challenge specific to the unbalanced setting is the $\dbL^1(\nu)$ bound: unlike in classical OT, translating the potentials by a constant changes the value of the dual cost, since the mass of the competing terminal measures is not fixed (see~\eqref{eq:dual_competing}). 
Hence, we obtain this bound by estimating the effect of perturbing the mass of terminal measures (see Lemma~\ref{lem:mass_perturbation}).
Similar estimate was used in \cite[Lemma 4.8]{liero2018optimal} to obtain upper and lower bounds for dual potentials of unbalanced optimal entropy-transport problems.

The rest of the paper is organized as follows.
Subsection~\ref{subsec:notation} collects notation.
In Section~\ref{sec:branching_transport}, we introduce the strong and relaxed formulations of unbalanced optimal transport by branching diffusions, together with the equivalent formulations via classical diffusions and via the dynamic and static problems.
Section~\ref{sec:duality} contains the main results: duality, existence of an optimal branching diffusion, and existence of a dual optimizer.
All proofs are collected in Section~\ref{sec:proofs}.

\subsection{Notation}\label{subsec:notation}
\emph{(i)}
Denote by $\abs{\cdot}$ the Euclidean norm and by $\norm{\cdot}$ the Frobenius norm of matrices.
Denote by $\dbS^d\subset\R^{d\times d}$ the space of symmetric matrices and by $\dbS^d_+\subset\dbS^d$ that of positive semi-definite matrices.

Let $(\cX,d_\cX)$ be a metric space,
and we denote by $\cC(\cX):=\cC(\cX;\R)$ the space of continuous functions on $(\cX,d_\cX)$, and by $\cC_b(\cX)$ that of bounded continuous functions.
For $p\geq 1$, we denote by $\cC_p(\cX)$ the space of continuous functions on $\cX$ with at most $p$th-moment growth, \ie, for some (and thus each) $x_0\in\cX$, there exists some constant $C>0$ such that
\[\abs{f(\cdot)}\leq C\big(1+d_\cX(\cdot,x_0)^p\big),\quad\forall f\in\cC_p(\cX).\]
On $\R^d$, denote by $\cC^r(\R^d),\,r\geq 1$ the space of continuously differentiable functions on $\R^d$ up to the $r$th order,
and by $\cC_b^r(\R^d)$ that of $f\in\cC^r(\R^d)$ such that $f$ and its derivatives are bounded.

\emph{(ii)}
Denote by $\cM(\cX)$ (resp. $\cP(\cX)$) the space of (nonnegative) finite (resp. probability) measures on $\cX$.
For $p\geq 1$, denote by $\cM_p(\cX)$ (resp. $\cP_p(\cX)$) the space of (nonnegative) Borel finite (resp. probability) measures on $\cX$ with at most $p$th-moment growth, \ie
\[\cM_p(\cX):=\big\{\mu\in\cM(\cX):\,\int_\cX d(x,x_0)^p\,\mu(\dd x)<\infty\big\}.\]
$\cM(\cX)$, $\cP(\cX)$, $\cM_p(\cX)$, and $\cP_p(\cX)$ are naturally viewed as convex subsets of the vector space of signed measures, denoted by $\tilde\cM(\cX)$.

The space $\cM(\cX)$ (resp. $\cP(\cX)$) is equipped with weak convergence topology, denoted by
$\mu^n\to\mu$ for any sequence $(\mu^n)_{n\geq 1}$ in $\cM(\cX)$ (resp. $\cP(\cX)$) and $\mu\in\cM(\cX)$ (resp. $\mu\in\cP(\cX)$) such that, for all $f\in\cC_b(\cX)$,
\[\int_\cX f(x)\,\mu^n(\dd x)\to\int_\cX f(x)\,\mu(\dd x),\quad n\to\infty,\]
\ie, $\mu^n$ converges weakly to $\mu$.
The topology on $\cM_p(\cX)$ is defined as follows.
\begin{defn}[Convergence in $\cM_p$]\label{defn_Mp}
    Consider the Polish space $(\cX,d_\cX)$ and $\cM_p(\cX)$ for some $p\geq 1$.
    For any sequence $(\mu^n)_{n\geq 1}$ in $\cM_p(\cX)$ and $\mu\in\cM_p(\cX)$,
    we say $\mu^n\to\mu$ in $\cM_p(\cX)$, if $f\in\cC_p(\cX)$
    \[\int_\cX f(x)\,\mu^n(\dd x)\to\int_\cX f(x)\,\mu(\dd x),\quad n\to\infty.\]
\end{defn}

\begin{rem}\label{rem:Mp}
    We observe that $\mu^n\to\mu$ in $\cM_p(\cX)$ is equivalent to the weak convergence
    \[\big(1+d_\cX(\cdot,x_0)^p\big)\mu^n\to \big(1+d_\cX(\cdot,x_0)^p\big)\mu\]
    in $\cM(\cX)$ for some $x_0\in\cX$.
    Restricted on $\cP_p(\cX)$, convergence in $\cM_p$ is metrized by the Wasserstein distance $\cW_p$ (cf.~\cite[Theorem 6.9]{villani2008optimal}).
    $\cM_p(\cX)$ and $\cP_p(\cX)$, equipped with the topology of Definition~\ref{defn_Mp}, are Polish spaces.
\end{rem}

\begin{rem}\label{rem:weak_lipschitz}
    Let us recall the Portmanteau Theorem (cf.~\cite[Theorem 2.1]{billingsley1999convergence}), which shows that the term $\lim_{n\to\infty}\int_\cX f(x)\,\mu^n(\dd x)=\int_\cX f(x)\,\mu(\dd x)$
    for all bounded Lipschitz functions $f$ ensures the weak convergence $\mu^n\to\mu$ in $\cP(\cX)$.
    In fact, the test function used in the proof of \cite{billingsley1999convergence} is Lipschitz continuous.
\end{rem}

\begin{rem}\label{rem:as_continuity}
    By \cite[Theorems 2.7, 3.5]{billingsley1999convergence} and \cite[Proposition A.1]{lacker2015mean},
    the condition $f\in\cC_b(\cX)$ (resp. $f\in\cC_p(\cX)$) in the definition of $\mu^n\to\mu$ in $\cP(\cX)$ (resp. $\cP_p(\cX)$) can be weakened to almost-sure continuity.
    In particular, let $f:\cX\to\R$ be a Borel function that is bounded (resp. has at most $p$th-moment growth) and satisfies
    \[\mu\big\{x\in\cX:\,f\text{ is discontinuous at }x\big\}=0\]
    for some $\mu\in\cP(\cX)$ (resp. $\mu\in\cP_p(\cX)$).
    Then $\mu^n\to\mu$ in $\cP(\cX)$ (resp. $\cP_p(\cX)$) implies that
    \[\int_\cX f(x)\,\mu^n(\dd x)\to\int_\cX f(x)\,\mu(\dd x),\quad n\to\infty.\]
\end{rem}

For $\mu\in\cM(\cX)$ and $f\in\mathbb{L}^1(\mu)$, denote by
\[\langle f,\mu\rangle:=\int_\cX f(x)\,\mu(\dd x).\]
For a signed measure $\mu=\mu^+-\mu^-\in\tilde\cM(\cX)$, we denote by
\[\langle f,\mu\rangle:=\langle f,\mu^+\rangle-\langle f,\mu^-\rangle.\]

For $p\geq 1$, define the vector space of signed measures with finite $p$th order, in the sense that
\begin{equation}\label{eq:signed_p_order}
    \tilde{\cM}_p(\R^d):=\Big\{\mu\in\tilde{\cM}(\R^d):\quad \abs{\mu}\in\cM_p(\R^d)\Big\}.
\end{equation}
The space $\tilde{\cM}_p(\R^d)$ is naturally equipped with the coarsest topology, denoted by $\cT_{\cC_p}$, that makes $\mu\mapsto\langle f,\mu\rangle$ continuous for all $f\in\cC_p(\R^d)$.
Through a combination of \cite[Section 3.2]{MR997938} and the isomorphism
\[\mu\in\tilde{\cM}_p(\R^d)\,\mapsto\, (1+\abs{\cdot}^p)\mu\in\tilde{\cM}(\R^d),\]
we can check that $(\tilde{\cM}_p(\R^d),\cT_{\cC_p})$ is a locally convex Hausdorff topological vector space, whose topology restricted to $\cM_p(\R^d)$ coincides with the convergence in $\cM_p(\R^d)$ of Definition~\ref{defn_Mp} (so that $\cM_p(\R^d)$ is a Polish subspace by Remark~\ref{rem:Mp}),
and additionally, the duality relation (cf.~\cite[Lemma 3.2.3]{MR997938})
\[(f,\mu)\mapsto\langle f,\mu\rangle,\quad (f,\mu)\in\cC_p(\R^d)\times\tilde{\cM}_p(\R^d),\]
determines a representation of the dual space $(\tilde{\cM}_p(\R^d))^*$ as $\cC_p(\R^d)$.

\emph{(iii)}
To label particles, we use the Ulam--Harris--Neveu notation
\[\dbK:=\bigcup_{n=1}^\infty\dbN^n=\big\{k_1k_2...k_n\in\dbN^n:\quad k_i\in\dbN,\,1\leq i\leq n,\,n\geq 1\big\},\]
equipped with the discrete topology.
For $k=k_1k_2...k_n,\,k^\prime=k^\prime_1 k^\prime_2...k^\prime_m\in\dbK$, define the concatenation
\[kk^\prime:=k_1...k_n k^\prime_1...k^\prime_m\in\dbK\]
and consequently, for all $k,\tilde{k}\in\dbK$,
$k\prec \tilde{k}$ (resp. $k\preceq\tilde{k}$) if and only if $\tilde{k}=kk^\prime$ for some $k^\prime\in\dbK$ (resp. $\tilde{k}=kk^\prime$ or $k=\tilde{k}$).
Denote by
\[E:=\Big\{\sum_{k\in K}\delta_{(k,x^k)}:\quad K\subset \dbK\text{ finite, }k\nprec\tilde{k}\text{ for all }k,\tilde{k}\in K;\,x^k\in\R^d\Big\}\]
the state space of a branching process, where in particular, $K=K(e)=\emptyset$ for $e=0\in E$.
For all $e=\sum_{k\in K}\delta_{(k,x^k)},\tilde{e}=\sum_{k\in\tilde{K}}\delta_{(k,y^k)}$, define the distance
\[d_E(e,\tilde{e}):=\sum_{k\in K\setminus\tilde{K}}(1+|x^k|)+\sum_{k\in\tilde{K}\setminus K}(1+|y^k|)+\sum_{K\cap\tilde{K}}\abs{x^k-y^k},\]
which makes $(E,d_E)$ a complete separable metric space.
On $\dbK\times\R^d$, denote by $\cC^r(\dbK\times\R^d),\,r\geq 1$, the space of all $f=(f^k)_{k\in\dbK}:\dbK\times\R^d\to\R$ such that
$f^k\in\cC^r(\R^d)$ for each $k\in\dbK$.
Consequently, $\cC_b^r(\dbK\times\R^d)$ denotes the space of all $f=(f^k)_{k\in\dbK}\in\cC^r(\dbK\times\R^d)$ such that
$f^k\in\cC_b^r(\R^d)$ for each $k\in\dbK$, with boundedness uniform for all $k\in\dbK$.
For $e=\sum_{k\in K}\delta_{(k,x^k)}\in E$ and $f=(f^k)_{k\in\dbK}\in\cC(\dbK\times\R^d)$, we have
\[\langle f,e\rangle=\sum_{k\in K}f^k(x^k).\]
For $f\in\cC(\R^d)$, we can view it as $(f^k=f)_{k\in\dbK}$ and write
\[\langle f,e\rangle:=\sum_{k\in K}f(x^k).\]

\section{Unbalanced optimal transport by branching diffusions and equivalent formulations}\label{sec:branching_transport}
In this section, we formulate unbalanced optimal transport between $\mu,\nu\in\cM_p(\R^d)$, $p>1$, via controlled martingale problems of branching diffusions.
We first introduce the strong formulation in Subsection~\ref{subsec:strong} and its relaxation in Subsection~\ref{subsec:relaxed}.
For additive costs, we then give an equivalent formulation via classical diffusions carrying a mass process in Subsection~\ref{subsec:classical} and relate it to the dynamic and static formulations of~\cite{chizat2018unbalanced} in Subsection~\ref{subsec:dyn_static}.
Technical proofs are postponed to Section~\ref{sec:proofs}.

\subsection{Branching diffusions: strong formulation}\label{subsec:strong}
Let $\cA\subset\dbS^d_+\times\R^d\times[0,\infty)$ be a closed convex control set such that $0\in\cA$, where we define
\begin{equation}\label{eq:death_rate_bound}
    \bar{\gamma}:=\inf\big\{\gamma> 0:\,\cA\subset\dbS^d_+\times\R^d\times[0,\gamma]\big\}\in[0,\infty].
\end{equation}
Consequently, we recall spaces $\dbK,E$  and introduce the complete separable metric space
\begin{equation}\label{branching_control_action_space}
    \bar{\cA}:=\Big\{\bar{a}=(v^k)_{k\in\dbK}\in\cA^\dbK:\quad\norm{\bar{a}}_1:=\sum_{k\in\dbK}\abs{v^k}<\infty\Big\},
\end{equation}
equipped with the distance $\norm{\cdot-\cdot}_1$.

Let us consider the canonical space $\Omega=\cD_E:=\cD([0,1];E)$ of all $E$-valued c\`adl\`ag sample paths on $[0,1]$, equipped with Skorokhod topology.
Note that $\Omega$ is a Polish space metrized by the distance
\begin{equation}\label{skorokhod_distance}
    d_\Omega(\omega^1,\omega^2):=\inf_{\substack{\lambda:[0,1]\to[0,1]\text{ increasing},\\\\\lambda(0)=0,\,\lambda(1)=1}}\max\Big\{\sup_{0\leq t<s\leq 1}\Big|\log\frac{\lambda(s)-\lambda(t)}{s-t}\Big|,\sup_{t\in[0,1]}d_E(\omega^1_t,\omega^2_{\lambda(t)})\Big\},
\end{equation}
under which $\Omega$ is complete (cf.~\cite[Theorem 14.2]{billingsley1999convergence}).
In particular, it holds for all $\omega\in\Omega$ that
\[d_\Omega(\omega,0)=\sup_{t\in[0,1]}d_E(\omega_t,0).\]
For any $\omega\in\Omega$, we naturally set $\omega_{0-}:=\omega_0$.
Now we define the canonical process $Z=(Z_t)_{t\in[0,1]}$ such that $Z_t(\omega)=\omega_t\in E,\,\omega\in\Omega$,
along with its natural filtration $\dbF=(\cF_t)_{t\in[0,1]}$.
For each $k\in\dbK$, denote by
\[S_k:=\inf\big\{t\geq 0:\,\langle \mathbf{1}_{k},Z_t\rangle=1\big\},\quad T_k=\inf\big\{t> S_k:\,\langle \mathbf{1}_{k},Z_t\rangle=0\big\}\]
the ``birth'' and ``death'' times of the particle $k$, where
\[\mathbf{1}_{k}=\mathbbm{1}_{\{k\}\times\R^d}\in\cC(\dbK\times\R^d).\]
Similarly, we define the label set
\[K_t:=\{k\in\dbK:\langle \mathbf{1}_{k},Z_t\rangle=1\}\]
of all particles alive at $t$, along with the total mass
\[N_t:=\# K_t=\langle 1,Z_t\rangle.\]
In particular, $Z_t=0$ if and only if $K_t=\emptyset,\,N_t=0$.
Consequently, we can write
\[Z_t:=\sum_{k\in K_t}\delta_{(k,X^k_t)},\quad t\in[0,1],\]
where $X^k=(X^k_t)_{t\in[S_k,T_k]}$ denotes the trajectory of a particle $k$.
Let
\[\mathbf{p}:=(p_l)_{l\in\dbN}\in[0,1]^\dbN\]
be a fixed offspring distribution, \ie, a probability mass function on $\dbN=\{0,1,2,\ldots\}$, and denote by
\begin{equation}\label{eq:average_birth_death}
    \kappa:=\sum_{l\in\dbN} lp_l-1\in[-1,\infty],\qquad\kappa_+:=\kappa\vee 0,
\end{equation}
the mean number of offspring minus one.
For $\Phi\in\cC^2(\R),\tilde{\varphi}=(\varphi^k)_{k\in\dbK}\in\cC^2(\dbK\times\R^d)$, we define $\Phi_{\tilde{\varphi}}:E\to\R$ by
\[\Phi_{\tilde{\varphi}}(\cdot):=\Phi(\langle\tilde{\varphi},\cdot\rangle).\]
Consequently, we define, for $\bar{a}=\big(v^k=(\alpha^k,\beta^k,\gamma^k)\big)_{k\in\dbK}\in\cA^\dbK$ and $e=\sum_{k\in K}\delta_{(k,x^k)}\in E$, the infinitesimal generator
\begin{equation}\label{infinitesimal_branching}
    \begin{aligned}
    \cH^{\bar{a}}\Phi_{\tilde\varphi}(e):=\,&\frac{1}{2}\Phi_{\tilde\varphi}''(e)\sum_{k\in K}D\varphi^k(x^k)^\transpose\alpha^k D\varphi^k(x^k)\\
    &\quad+\Phi_{\tilde\varphi}^{\prime}(e)\sum_{k\in K}\Big(\beta^k\cdot D\varphi^k(x^k)+\frac{1}{2}\trace(\alpha^k D^2\varphi^k(x^k))\Big)\\
    &\quad+\sum_{k\in K}\gamma^k\Big(\sum_{l\in\dbN}\Phi_{\tilde\varphi}\big(e-\delta_{(k,x^k)}+\sum_{i=1}^l\delta_{(ki,x^k)}\big)p_l-\Phi_{\tilde\varphi}(e)\Big).
\end{aligned}
\end{equation}
Here $\Phi_{\tilde\varphi}^{\prime}(\cdot):=\Phi^{\prime}(\langle\tilde\varphi,\cdot\rangle)$ and $\Phi_{\tilde\varphi}''(\cdot):=\Phi''(\langle\tilde\varphi,\cdot\rangle)$.
Now we fix constants $p>1,M_p\in(0,\infty)$ and a countably infinite subset $\mathscr{K}:=\{k_i\}_{i=1}^\infty$ of $\dbK$, where $k_i\nprec k_j$ for all $i,j$, and define the ``admissible'' space as follows.
\begin{defn}\label{admissible_branching_canonical}
    Let $\cP_{ad}\subset \cP_1(\Omega)$ be the space of admissible laws of the canonical c\`adl\`ag process
    \[Z=\Big(Z_t=\sum_{k\in K_t}\delta_{(k,X^k_t)}\Big)_{t\in[0,1]}\]
    on the filtered space $(\Omega,\dbF)$ such that, for each $\dbP\in\cP_{ad}$,\\
    \emph{(i)}
    There exists an $\mathbb F$-predictable family
    \[
        {\bar{a}}_t
        =
        \big(v^k_t:=(\alpha^k_t,\beta^k_t,\gamma^k_t)\big)_{k\in\dbK},\quad t\in[0,1]
    \]
    such that
    \[
        v^k_t\in\cA,\,\dd t\otimes \dd\dbP\text{-a.e.},\quad I(\dbP):=\dbE^\dbP\Big[\int_0^1\sum_{k\in K_{t-}}\abs{v^k_t}\,\dd t\Big]<\infty,
    \]
    with the convention
    \[
        v^k_t|_{\{k\notin K_{t-}\}}\equiv0.
    \]
    In particular, $\bar{a}_t\in\bar{\cA}$, $\dd t\otimes \dd\dbP$-a.e..
    Additionally, for all $(\Phi,\tilde\varphi)\in\cC_b^2(\R)\times\cC_b^2(\dbK\times\R^d)$,
    \begin{equation}\label{branching_martingale_problem}
        M^{\Phi_{\tilde\varphi}}_t:=
        \Phi_{\tilde\varphi}(Z_t)-\int_0^t
            \cH^{\bar{a}_s}
            \Phi_{\tilde\varphi}(Z_s)\,\dd s,\quad t\in[0,1]
    \end{equation}
    is an $(\dbF,\dbP)$-martingale.

    \emph{(ii)}
    It holds $\dbP$-a.s. that the initial label set $K_0$ admits the normalization such that (recall $N_0=\# K_0$ and that $K_0=\emptyset$ if $Z_0=0$)
    \[K_0=\{k_1,k_2,...,k_{N_0}\}\subset\mathscr{K},\quad \dbE^\dbP[(N_0)^p]\leq M_p.\]
\end{defn}

\begin{rem}\label{rem:dynamics}
    The branching diffusion $Z$ under $\dbP\in\cP_{ad}$ evolves as a birth-death process such that, (cf. e.g.~\cite{claisse2024mckean})
    \begin{itemize}
        \item For each particle $k\in\dbK$ born at $S_k$, it goes along the continuous trajectory $X^k=(X^k_t)_{t\in[S_k,T_k)}$, a diffusion with the characteristic $(\alpha^k_t,\beta^k_t)_{t\in[S_k,T_k)}$, \ie
        \[X^k_t=X^k_{S_k}+\int_{S_k}^t\beta^k_s\,\dd s+\int_{S_k}^t\sigma^k_s\,\dd W^k_s,\quad t\in[S_k,T_k).\]
        Here $W^k$ is a standard Brownian motion and $\alpha^k_t=\sigma^k_t(\sigma^k_t)^\transpose$.
        \item The particle $k$ runs a death clock with the intensity $\gamma^k_t$.
        At $T_k$, $k$ dies and gives birth to $l\geq 0$ particle(s) labeled as $k1,k2,...,kl$ with a probability $p_l$.
        In particular, each $k$ is born $\dbP$-a.s. at most once.
        Each offspring of $k$ starts at the same position where the ancestral particle dies, \ie
        \[X^{ki}_{S_{ki}}=X^k_{T_{k}-},\quad i=1,...,l.\]
    \end{itemize}
\end{rem}

\begin{rem}\label{rem:char_unique}
Given some $\dbP\in\cP_{ad}$, we can check, for each $k\in\dbK$, that the characteristic $v^k=(\alpha^k,\beta^k,\gamma^k)$ induced by Definition~\ref{admissible_branching_canonical} is $\dd t\otimes\dd\dbP$-unique.
In fact, we write
    \[
    Y^k_t:=
    \begin{cases}
        0, & t<S_k,\\
        X^k_t-X^k_{S_k}, & S_k\leq t<T_k,\\
        X^k_{T_k-}-X^k_{S_k}, & t\geq T_k,
    \end{cases}
    \]
and obtain, utilizing the continuous part of the martingale problem \eqref{branching_martingale_problem},
    \[
        Y^k_t=\int_0^t \beta^k_s\,\dd s+M^k_t,
    \]
where $M^k$ is a continuous $\dbP$-martingale satisfying
    \[
        \langle M^{k,i},M^{k,j}\rangle_t
        =
        \int_0^t \alpha^k_{s,ij}\,\dd s.
    \]
Consequently, the a.e.-uniqueness of $(\alpha^k,\beta^k)$ follows by uniqueness of the continuous semi-martingale decomposition.
Moreover, define the death counting process
    \[N_t^k:=\sum_{0<s\leq t}\1_{\{k\in K_{s-}\setminus K_s\}},\]
then
    \[
        N^k_t-\int_0^t \gamma^k_s\,\dd s,\quad t\in[0,1]
    \]
is a $\dbP$-martingale, while
    \[
        \int_0^t \gamma^k_s\,\dd s,\quad t\in[0,1]
    \]
is the predictable compensator of $N^k$.
By the Doob--Meyer decomposition theorem, a.e.-uniqueness of $\gamma^k$ holds.
\end{rem}

\begin{rem}\label{rem:normalization}
    The normalization (ii) of Definition~\ref{admissible_branching_canonical} is introduced for tightness of sequences in $\bar{\cP}_{ad}$ (refer to Proposition~\ref{prop:enlarged_pre_compact}).
    In practice, we can choose a sufficiently large $M_p\in(0,\infty)$ and an arbitrary countable set $\mathscr{K}\subset\dbK$, where $k_i\nprec k_j$ for each $i,j$.
\end{rem}

\begin{prop}\label{prop:Pad_convex}
    The space $\cP_{ad}$ is convex.
\end{prop}

The proof of convexity is postponed to Subsection~\ref{subsec:proofs_sec2}.
Now we introduce the transport cost kernel $\ell:[0,1]\times E\times\bar{\cA}\to\R$, which satisfies the following assumption.
\begin{assu}\label{assum:branching_transport_kernel}
    $\ell$ is a nonnegative (Borel) measurable function that satisfies
    $\ell(t,\cdot,\cdot)\in\cC(E\times\bar{\cA})$ for all $t\in[0,1]$ and that
    $\ell(t,e,\cdot)$ is convex for all $(t,e)\in[0,1]\times E$.
    Additionally, $\ell$ is dependent only on ``living'' particles of $e$ in the sense that, for $(t,e)\in[0,1]\times E$ and $\bar{a},\bar{a}^\prime\in\bar{\cA}$ such that
    \[e=\sum_{k\in K}\delta_{(k,x^k)},\quad \bar{a}=(v^k)_{k\in\dbK},\,\bar{a}^\prime=(u^k)_{k\in\dbK},\]
    we have $\ell(t,e,\bar{a})=\ell(t,e,\bar{a}^\prime)$ if $v^k=u^k$ for all $k\in K$.
    In particular, $\ell(t,0,\cdot)$ is a constant on $\bar{\cA}$.
\end{assu}
Consequently, we can associate each $\dbP\in\cP_{ad}$ with a transport cost
\begin{equation}\label{eq:branching_cost}
    J(\dbP):=\dbE^\dbP\Big[\int_0^1\ell(t,Z_{t-},\bar{a}_t)\,\dd t\Big]\in[0,\infty].
\end{equation}
Note that $Z$ is c\`adl\`ag with at most countable discontinuity points and thus we can replace $Z_{t-}$ with $Z_t$ without changing the value of integral.
\begin{rem}\label{rem:branching_transport_kernel}
    A natural example of $\ell$ satisfying Assumption~\ref{assum:branching_transport_kernel} is the additive form
    \[\ell(t,e,\bar{a}):=\sum_{k\in K}L(t,x^k,v^k),\quad\big(t,\,e=\sum_{k\in K}\delta_{(k,x^k)},\,\bar{a}=(v^k)_{k\in\dbK}\big)\in[0,1]\times E\times\bar{\cA},\]
    for some measurable $L:[0,1]\times \R^d\times\cA\to[0,\infty)$ such that $L(t,\cdot,\cdot)$ is continuous for all $t\in[0,1]$ and that
    $L(t,x,\cdot)$ is convex for all $(t,x)\in[0,1]\times\R^d$.
\end{rem}

For each $\dbP\in\cP_{ad}$, denote by $\mu_t=\mu_t^\dbP\in\cM(\R^d),\,t\in[0,1]$ the environment measure of $(Z,\dbP)$ such that, for all $\varphi\in\cC_b(\R^d)$,
\begin{equation}\label{eq:branching_environment}
    \langle\varphi,\mu_t\rangle:=\dbE^\dbP\big[\langle\varphi,Z_t\rangle\big]=\dbE^\dbP\Big[\sum_{k\in K_t}\varphi(X^k_t)\Big],\quad t\in[0,1].
\end{equation}
Given $\mu,\nu\in\cM_p(\R^d)$, the coupling is denoted by
\begin{equation}\label{eq:branching_coupling}
    \begin{aligned}
        &\cP_{ad}(\mu):=\big\{\dbP\in\cP_{ad}:\,\mu_0^\dbP=\mu\big\},\\
        &\cP_{ad}(\mu,\nu):=\big\{\dbP\in\cP_{ad}(\mu):\,\mu_1^\dbP=\nu\big\}.
    \end{aligned}
\end{equation}
Our main object of study is the unbalanced optimal transport problem
\begin{equation}\label{eq:branching_OT}
    C_D(\mu,\nu)=\inf_{\dbP\in\cP_{ad}(\mu,\nu)}J(\dbP),\quad \mu,\nu\in\cM_p(\R^d),
\end{equation}

\begin{rem}\label{rem:nonempty}
    Let $\mu\in\cM_p(\R^d)$ with $m:=\mu(\R^d)>0$.
    Then $\cP_{ad}(\mu)\neq\emptyset$ as soon as $M_p\geq(1+m)^p$.
    Indeed, let $N_0$ be a random variable with values in $\{\lfloor m\rfloor,\lceil m\rceil\}$ and $\dbE[N_0]=m$, and, conditionally on $N_0$, let $X^{k_1}_0,\ldots,X^{k_{N_0}}_0$ be i.i.d.\ with law $\mu/m$.
    The law of the constant process $Z_t\equiv\sum_{i=1}^{N_0}\delta_{(k_i,X^{k_i}_0)}$ (\ie, $\bar a\equiv0$) belongs to $\cP_{ad}(\mu)$, since $\langle\varphi,\mu^\dbP_0\rangle=\dbE[N_0]\langle\varphi,\mu\rangle/m=\langle\varphi,\mu\rangle$ and $\dbE[N_0^p]\leq(1+m)^p$.
    Conversely, $\mu^\dbP_0(\R^d)=\dbE^\dbP[N_0]\leq\dbE^\dbP[N_0^p]^{1/p}\leq M_p^{1/p}$ for $\dbP\in\cP_{ad}$, so that $\cP_{ad}(\mu)=\emptyset$, and thus $C_D(\mu,\cdot)\equiv\infty$, if $m>M_p^{1/p}$.
    Throughout the paper, $M_p$ is fixed and typically considered large enough; the value $C_D$ is non-increasing in $M_p$.
\end{rem}

\subsection{Relaxed formulation}\label{subsec:relaxed}
To study the duality problems of \eqref{eq:branching_OT}, we introduce in this subsection the relaxed formulation of Definition~\ref{admissible_branching_canonical} and \eqref{eq:branching_cost}.
Consider an enlarged canonical space
\[\bar{\Omega}:=\Omega\times\dbM,\]
where
\[
\begin{aligned}
    \dbM:=\Big\{&\Lambda\in\cP_1([0,1]\times\bar{\cA}):\,\Lambda(\dd t,\dd \bar{a})=\dd t\,\Lambda_t(\dd \bar{a}),\,\Lambda_t\in\cP(\bar{\cA})\text{ a.e. } t\in[0,1]\Big\}.
\end{aligned}\]
We also denote by $\Lambda^k(\dd t,\dd v^k):=\dd t\Lambda^k_t(\dd v^k),\,\Lambda^k_t\in\cP(\cA)$ a.e., the push-forward of $\Lambda$ by $\pi^k:(t,\bar{a})\mapsto (t,v^k)$,
\ie, $\Lambda^k=(\pi^k)_\#\Lambda=\Lambda\circ(\pi^k)^{-1}$.
$\dbM$ is naturally equipped with the $\cW_1$ metric, under which it is closed in $\cP_1([0,1]\times\bar{\cA})$ and thus Polish.
Consequently, the distance on $\bar{\Omega}$ is defined as (recall~\eqref{skorokhod_distance})
\[d_{\bar{\Omega}}\big((Z,\Lambda),(Z^\prime,\Lambda^\prime)\big):=d_\Omega(Z,Z^\prime)+\cW_1(\Lambda,\Lambda^\prime),\quad (Z,\Lambda),\,(Z^\prime,\Lambda^\prime)\in\bar{\Omega},\]
which makes $(\bar{\Omega},d_{\bar{\Omega}})$ a complete separable metric space.

Let $\Lambda^*(\dd t,\dd\bar a)=\dd t\,\delta_0(\dd\bar a)$ and
\begin{equation}\label{eq:A}
    \norm{\Lambda}_r:=\int_{[0,1]\times\bar{\cA}}\|\bar a\|_1^r\,\Lambda(\dd t,\dd\bar a),\quad r\in(0,\infty).
\end{equation}
Then it is clear that
\begin{equation}\label{eq:A-distance}
    \norm{\Lambda}_1=\cW_1(\Lambda,\Lambda^*),\quad \big|\norm{\Lambda}_1-\norm{\Lambda^\prime}_1\big|\leq \cW_1(\Lambda,\Lambda^\prime),\quad\Lambda,\Lambda^\prime\in\dbM.
\end{equation}
Hence, each $\bar{\dbP}\in\cP_1(\bar\Omega)$ satisfies $\dbE^{\bar{\dbP}} \norm{\Lambda}_1<\infty$.
Moreover, $\bar{\dbP}^n\to \bar{\dbP}$ in $\cW_1$ implies (cf.~\cite[Proposition A.1]{lacker2015mean})
\begin{equation}\label{eq:outer-ui}
 \lim_{R\to\infty}\sup_n
 \dbE^{\bar{\dbP}^n}\big[\norm{\Lambda}_1\1_{\{\norm{\Lambda}_1>R\}}\big]=0.
\end{equation}

Now let us consider the enlarged canonical process $(Z,\Lambda)$,
along with the filtration
\[\cF^\Lambda_t:=\sigma(\mathbbm{1}_{[0,t]}\Lambda)=\sigma(\Lambda|_{\cB([0,t]\times\bar{\cA})}),\quad t\in[0,1],\]
and consequently,
\[\bar{\cF}_t:=\cF_t\otimes \cF^\Lambda_t,\quad \bar{\dbF}:=(\bar{\cF}_t)_{t\in[0,1]}.\]
Analogously to Definition~\ref{admissible_branching_canonical}, we define the enlarged space of admissible laws.
\begin{defn}\label{branching_admissible_enlarged}
    Let $\bar{\cP}_{ad}\subset\cP_1(\bar{\Omega})$ be the enlarged space of admissible laws of canonical sample paths on the filtered space $(\bar{\Omega},\bar{\dbF})$ that satisfies, for each $\bar{\dbP}\in\bar{\cP}_{ad}$,\\
    \emph{(i)}
    For all $\Phi\in\cC_b^2(\R),\tilde{\varphi}=(\varphi^k)_{k\in\dbK}\in\cC_b^2(\dbK\times\R^d)$, the process $\bar{M}^{\Phi_{\tilde{\varphi}}}=(\bar{M}^{\Phi_{\tilde{\varphi}}}_t)_{t\in[0,1]}$, given by (recall \eqref{infinitesimal_branching})
    \[\bar{M}^{\Phi_{\tilde{\varphi}}}_t=\Phi_{\tilde{\varphi}}(Z_t)-\int_{[0,t]\times\bar{\cA}}\cH^{\bar{a}}\Phi_{\tilde\varphi}(Z_s)\,\Lambda(\dd s,\dd \bar{a}),\quad t\in[0,1],\]
    is an $(\bar{\dbF},\bar{\dbP})$-martingale.

    \emph{(ii)}
    It holds $\bar{\dbP}$-a.s. that
    the initial label set $K_0$ admits the normalization such that (recall (ii) of Definition~\ref{admissible_branching_canonical})
    \[K_0=\{k_1,k_2,...,k_{N_0}\}\subset\mathscr{K},\quad \dbE^{\bar\dbP}[(N_0)^p]\leq M_p.\]
\end{defn}

Analogously to $\cP_{ad}$, the enlarged space $\bar{\cP}_{ad}$ is convex, and additionally, it is closed in $\cP_1(\bar{\Omega})$ as follows.
\begin{prop}\label{branching_closedness_enlarged}
    The enlarged space $\bar{\cP}_{ad}$ is a closed convex subset of $\cP_1(\bar{\Omega})$.
\end{prop}

The proof, as for all the other propositions in this subsection, is given in Subsection~\ref{subsec:proofs_sec2}.
Analogously to \eqref{eq:branching_environment}, we define the environment measure $\mu_t=\mu_t^{\bar{\dbP}}\in\cM(\R^d)$ by, for all $\bar{\dbP}\in\bar{\cP}_{ad},\varphi\in\cC_b(\R^d)$,
\[\langle\varphi,\mu_t^{\bar{\dbP}}\rangle:=\dbE^{\bar{\dbP}}\big[\langle\varphi,Z_t\rangle\big]=\dbE^{\bar{\dbP}}\Big[\sum_{k\in K_t}\varphi(X^k_t)\Big],\]
along with the coupling
\begin{equation}
    \begin{aligned}
        &\bar{\cP}_{ad}(\mu):=\big\{\bar{\dbP}\in\bar{\cP}_{ad}:\,\mu_0^{\bar{\dbP}}=\mu\big\},\\
        &\bar{\cP}_{ad}(\mu,\nu):=\big\{\bar{\dbP}\in\bar{\cP}_{ad}(\mu):\,\mu_1^{\bar{\dbP}}=\nu\big\}.
    \end{aligned}
\end{equation}
for any $\mu,\nu\in\cM(\R^d)$.
For each $\bar{\dbP}\in\cP(\bar{\Omega})$, we can associate it with a transport cost
\begin{equation}\label{branching_cost_enlarged}
    \bar{J}(\bar{\dbP}):=\dbE^{\bar{\dbP}}\Big [\int_{[0,1]\times\bar{\cA}}\ell(t,Z_{t-},\bar{a})\,\Lambda(\dd t,\dd \bar{a})\Big]\in[0,\infty],
\end{equation}
which is, as is shown in the following proposition, lower semi-continuous on $\cP(\bar{\Omega})$ and consequently on $\cP_1(\bar{\Omega})$ and $\bar{\cP}_{ad}$.
\begin{prop}\label{prop:Jbar_lsc}
    Let Assumption~\ref{assum:branching_transport_kernel} hold.
    For $\bar{\dbP}^n\to\bar{\dbP}$ in $\cP(\bar{\Omega})$, it holds that
    \[\liminf_{n\to\infty}\bar{J}(\bar{\dbP}^n)\geq \bar{J}(\bar{\dbP}).\]
\end{prop}

Now we reveal a link between the strong and relaxed formulations via the following projection property.
\begin{prop}\label{prop:branching_probability_enlarged}
    Let Assumption~\ref{assum:branching_transport_kernel} hold.
    Consider $\mu,\nu\in\cM_p(\R^d)$.\\
    \emph{(i)} For $\dbP\in\cP_{ad}$ (resp.\ $\dbP\in\cP_{ad}(\mu,\nu)$), there exists some $\bar{\dbP}\in\bar{\cP}_{ad}$ (resp.\ $\bar{\dbP}\in\bar{\cP}_{ad}(\mu,\nu)$) such that
    \[\dbP=(\pi_Z)_\#\bar{\dbP}=\bar{\dbP}\circ(\pi_Z)^{-1},\quad J(\dbP)=\bar{J}(\bar{\dbP}),\]
    where $\pi_Z:\bar{\Omega}\to\Omega$ denotes the projection
    \[(Z,\Lambda)\mapsto Z.\]
    \emph{(ii)} For $\bar{\dbP}\in\bar{\cP}_{ad}(\mu,\nu)$,
    its marginal projection $\dbP:=(\pi_Z)_\#\bar{\dbP}$ belongs to $\cP_{ad}(\mu,\nu)$ and satisfies
    \[I(\dbP)\leq\dbE^{\bar{\dbP}}\norm{\Lambda}_1,\quad J(\dbP)\leq\bar{J}(\bar{\dbP}).\]
\end{prop}
In particular, by Proposition~\ref{prop:branching_probability_enlarged}, the strong and relaxed formulations have the same value:
\[C_D(\mu,\nu)=\inf_{\bar\dbP\in\bar\cP_{ad}(\mu,\nu)}\bar J(\bar\dbP),\quad\mu,\nu\in\cM_p(\R^d).\]

The following proposition addresses the $\cW_1$-tightness in $\bar{\cP}_{ad}$, which plays a vital role in the lower semi-continuity of $C_D$ (see Subsection~\ref{subsec:proof_regularity}).
\begin{prop}\label{prop:enlarged_pre_compact}
Suppose $\sum_l lp_l<\infty$.
Let $(\bar{\dbP}^n)_{n\geq 1}$ be a sequence in $\bar{\cP}_{ad}$ such that, for each $n$,
\begin{equation}\label{eq:inactive}
    \Lambda_t\big\{\bar a=(v^k)_{k\in\dbK}:\,v^k|_{\{k\notin K_{t-}\}}\equiv0\big\}=1,
 \quad\dd t\otimes\dd\bar\dbP^n\text{-a.e.},
\end{equation}
and, for some $s,q>1$, that (recall \eqref{eq:A})
\begin{equation}\label{eq:abstract}
 \sup_n\dbE^{\bar\dbP^n}\norm{\Lambda}_s<\infty,
 \quad \sup_n\dbE^{\bar\dbP^n}\Big[\sup_{t\in[0,1]}d_E(Z_t,0)^q\Big]<\infty.
\end{equation}
Then $(\bar\dbP^n)$ is relatively compact in $(\bar{\cP}_{ad},\cW_1)$.
\end{prop}

\subsection{An equivalent formulation via classical diffusions}\label{subsec:classical}
In this and the next subsection, as well as in Subsection~\ref{subsec:dual_attainment}, we consider additive costs, as in Remark~\ref{rem:branching_transport_kernel}, satisfying the following assumption.
\begin{assu}\label{assum:additive}
    The kernel $\ell$ has the additive form
    \[\ell(t,e,\bar{a})=\sum_{k\in K}L(t,x^k,v^k),\quad (t,e,\bar{a})\in[0,1]\times E\times\bar{\cA},\]
    for some measurable $L:[0,1]\times\R^d\times\cA\to[0,\infty)$ such that $L(t,\cdot,\cdot)$ is continuous and $L(t,x,\cdot)$ is convex for each $(t,x)\in[0,1]\times\R^d$.
    Moreover, we assume the following conditions for $L$ and the control set $\cA$.\\
    \emph{(i)}
    It holds that
    \[\Big\{(0,\beta,\gamma):\quad \beta\in\R^d,\,\gamma\in[0,\bar{\gamma}]\cap\R\Big\}\subset\cA.\]
    Additionally, there exists, for each $s\geq 0$, some constant $C_s\in(0,\infty)$ such that
    \[L(t,x,0,\beta,\gamma)\leq C_s (1+\abs{x}^p+\abs{\beta}^p),\]
    for all $(t,x)\in [0,1]\times\R^d,\,\beta\in\R^d,\,\gamma\in[0,\bar{\gamma}\wedge s]$.\\
    \emph{(ii)}
    For each $b\in(1,\infty)$, there exists some constant $C=C(b)\in(0,\infty)$ such that,
    for each $t\in[0,1],\,x\in\R^d$, and $v\in\cA,\,c\in(1,b]$ with $cv\in\cA$,
    \[\limsup_{\theta\downarrow 1,\,\theta v\in\cA} \theta^{-1} L(t/\theta,x,\theta v)\leq L(t,x,v),\quad c^{-1} L(t/c,x,cv)\leq C\big(1+\abs{x}^p+L(t,x,v)\big).\]
\end{assu}
It is clear that Assumption~\ref{assum:additive} implies Assumption~\ref{assum:branching_transport_kernel}.

For additive costs, the branching structure can be integrated out: by a many-to-one argument, the marginal measure induced by the branching diffusion coincides with the weighted law of a single particle along a typical ancestral line, the weight being the expected number of descendants.
This leads to the following formulation.
Let us consider the Polish canonical space
\[\hat\Omega:=\cC([0,1];\R^d\times\R),\]
along with the canonical process $(X,\Gamma)$ given by $(X_t,\Gamma_t)(\omega):=\omega(t)$, $\omega\in\hat\Omega$, $t\in[0,1]$,
and the natural filtration $\hat\dbF=(\hat\cF_t)_{t\in[0,1]}$ generated by $(X,\Gamma)$.
Throughout this subsection, we assume $\sum_l lp_l<\infty$, so that $\kappa\in[-1,\infty)$.
In classical non-branching scenarios, we consider the unbalanced OT problem as follows.
\begin{defn}\label{admissible_canonical_classical}
    Given $\mu\in\cM_p(\R^d)\setminus\{0\}$, let $\hat\cP_{ad}(\mu)\subset \cP_1(\hat\Omega)$ be the set of laws $\dbP$ of the canonical process $(X,\Gamma)$ on $(\hat\Omega,\hat\dbF)$ such that the following hold.\\
    \emph{(i)}
    There exists an $\hat\dbF$-predictable process $v_t=v^\dbP_t=(\alpha_t,\beta_t,\gamma_t)$, $t\in[0,1]$, such that
    \[v_t\in\cA,\,\dd t\otimes\dd\dbP\text{-a.e.,}\quad \hat{I}(\dbP):=\dbE^\dbP\int_0^1\abs{v_t}\exp(\kappa\Gamma_t)\,\dd t<\infty,\]
    and, possibly on an enlargement of the probability space, there exists a standard Brownian motion $W$ such that
    \begin{equation}\label{canonical_decomposition}
            X_t=X_0+\int_0^t \beta_s\,\dd s+\int_0^t \sigma_s\,\dd W_s,\qquad
            \Gamma_t=\int_0^t\gamma_s\,\dd s,\qquad t\in[0,1],
    \end{equation}
    where $\sigma_t:=\alpha_t^{1/2}$ in the sense that $\sigma_t\sigma_t^\transpose=\alpha_t$.\\
    \emph{(ii)}
    $X_0\sim\mu/\mu(\R^d)$.
\end{defn}
For $\dbP\in\hat\cP_{ad}(\mu)$, we define the mass process
\[Y_t:=\mu(\R^d)\exp(\kappa\Gamma_t),\quad t\in[0,1].\]
Here $\Gamma_t$ is the cumulated branching rate along the path, and $Y_t$ is the expected mass at time $t$ of the descendants of the initial mass.

\begin{rem}
    Analogously to Remark~\ref{rem:char_unique}, the characteristic $v=(v_t)_{t\in[0,1]}$ of the $(\hat\dbF,\dbP)$-semimartingale $(X,\Gamma)$ is $\dd t\otimes\dd\dbP$-a.e.\ unique (cf., e.g.,~\cite[Chapter II, Proposition 2.9]{jacod1987limit}), and $\hat\cP_{ad}(\mu)$ is convex.
\end{rem}

For $\dbP\in\hat\cP_{ad}(\mu)$, denote by $\hat\mu_t=\hat\mu_t^\dbP\in\cM(\R^d)$, $t\in[0,1]$, the measures given by
\[\langle\varphi,\hat\mu_t\rangle:=\dbE^\dbP [\varphi(X_t)Y_t],\quad \varphi\in\cC_b(\R^d),\]
so that $\hat\mu^\dbP_0=\mu$, and set, for $\nu\in\cM_p(\R^d)$,
\[
    \hat\cP_{ad}(\mu,\nu):=\big\{\dbP\in\hat\cP_{ad}(\mu):\,\hat\mu_1^\dbP=\nu\big\}.
\]
With $L$ as in Assumption~\ref{assum:additive}, we define the transport cost and the optimal transport problem
\begin{equation}\label{eq:OT_classical}
    \hat J(\dbP):=\dbE^\dbP\Big [\int_0^1 L\big(t,X_t,v_t\big)Y_t\,\dd t\Big],\qquad
    \hat C_D(\mu,\nu):=\inf_{\dbP\in\hat\cP_{ad}(\mu,\nu)} \hat J(\dbP),
\end{equation}
which is equivalent to \eqref{eq:branching_OT} as is shown in the following theorem.
\begin{thm}\label{thm:classical_equivalence}
    Let Assumption~\ref{assum:additive} hold, and suppose that $\bar{\gamma}<\infty$ and $\sum_l l p_l<\infty$.
    Let $\mu\in\cM_p(\R^d)\setminus\{0\}$, and suppose that $M_p\geq(1+\mu(\R^d))^p$ (see Remark~\ref{rem:nonempty}).
    Then
    \[C_D(\mu,\nu)=\hat C_D(\mu,\nu),\quad\forall\nu\in\cM_p(\R^d).\]
\end{thm}

\subsection{Dynamic and static formulations}\label{subsec:dyn_static}
In this subsection, we restrict the analysis to zero-volatility scenarios, \ie,
\[\cA=\{0\}\times\R^d\times\big([0,\bar\gamma]\cap\R\big),\]
Under Assumption~\ref{assum:additive}, we write, with a slight abuse of notation, $L(t,x,\beta,\gamma):=L(t,x,(0,\beta,\gamma))$.
In particular, $X$ in~\eqref{canonical_decomposition} is absolutely continuous, and the induced marginal measures $(\hat\mu_t)$ solve a continuity equation with a source term.

\paragraph{Dynamic formulation.}
Given $\mu,\nu\in\cM_p(\R^d)$, let $\cE(\mu,\nu)$ be the set of triples $(\rho,\omega,\zeta)$ such that
$\rho(\dd t,\dd x)=\rho_t(\dd x)\,\dd t\in\cM([0,1]\times\R^d)$ with $t\mapsto\rho_t\in\cM(\R^d)$ weakly continuous, $\rho_0=\mu$, $\rho_1=\nu$;
$\omega$ is a finite $\R^d$-valued Borel measure and $\zeta\in\cM([0,1]\times\R^d)$, with $\omega,\zeta\ll\rho$;
and the continuity equation with source
\begin{equation}\label{continuity_equation}
    \partial_t\rho+\nabla\cdot\omega=\kappa\zeta
\end{equation}
holds in the weak sense, \ie, for all $\varphi\in\cC_c^1(\R^d)$ and $t\in[0,1]$,
\[\langle\varphi,\rho_t\rangle=\langle\varphi,\mu\rangle+\int_{[0,t]\times\R^d}D\varphi(x)\cdot\omega(\dd s,\dd x)+\kappa\int_{[0,t]\times\R^d}\varphi(x)\,\zeta(\dd s,\dd x).\]
We define
\[J_{\rm dyn}(\rho,\omega,\zeta):=\int_{[0,1]\times\R^d}L\Big(t,x,\frac{\dd\omega}{\dd\rho}(t,x),\frac{\dd\zeta}{\dd\rho}(t,x)\Big)\,\rho(\dd t,\dd x),\]
\[C_{\rm dyn}(\mu,\nu):=\inf_{(\rho,\omega,\zeta)\in\cE(\mu,\nu)}J_{\rm dyn}(\rho,\omega,\zeta),\]
with the convention $L(t,x,\beta,\gamma)=\infty$ if $\gamma\notin[0,\bar\gamma]$.
This is a dynamic formulation of the type of~\cite{chizat2018unbalanced}, with the source term written as $\kappa\zeta$ so that $\dd\zeta/\dd\rho$ is the branching rate.

\paragraph{Static formulation.}
For $x,y\in\R^d$ and $m_0,m_1\geq0$, define the path cost
\[c_L(x,m_0;y,m_1):=\inf\Big\{\int_0^1 m(t)L\big(t,x(t),x'(t),\gamma(t)\big)\,\dd t\Big\},\]
where the infimum is taken over absolutely continuous $x:[0,1]\to\R^d$ with $x(0)=x$, $x(1)=y$, and $\gamma\in\dbL^1([0,1];[0,\bar\gamma]\cap\R)$, such that the mass $m(t):=m_0\exp\big(\kappa\int_0^t\gamma(s)\,\dd s\big)$ satisfies $m(1)=m_1$ (with $\inf\emptyset=\infty$, and $c_L(x,0;y,0)=0$).
Note that $c_L(x,\cdot\,;y,\cdot)$ is positively $1$-homogeneous, in the sense that
\[c_L(x,\theta m_0\,;y,\theta m_1)=\theta c_L(x,m_0\,;y,m_1),\quad\forall \theta>0,\,m_1,m_0\geq0.\]
Its convexification is
\[\tilde c_L(x,m_0;y,m_1):=\inf\big\{c_L(x,m_0^a;y,m_1^a)+c_L(x,m_0^b;y,m_1^b):\,m_0^a+m_0^b=m_0,\,m_1^a+m_1^b=m_1\big\}.\]
Following~\cite{chizat2018unbalanced}, let
    \[
        \Pi(\mu,\nu):=\Big\{(\pi_0,\pi_1)\in \big(\cM_p(\R^d\times\R^d)\big)^2:\quad
    (\mathrm{proj}_0)_\#\pi_0=\mu,\quad
    (\mathrm{proj}_1)_\#\pi_1=\nu
    \Big\}
    \]
be the set of semi-couplings for each $(\mu,\nu)\in\cM_p(\R^d)\times \cM_p(\R^d)$, where $\mathrm{proj}_0$ and $\mathrm{proj}_1$ are two marginal projections of $\R^d\times\R^d\to\R^d$. 
Consequently, define
\[C_{\rm stat}(\mu,\nu):=\inf_{(\pi_0,\pi_1)\in\Pi(\mu,\nu)}\int_{\R^d\times\R^d}\tilde c_L\Big(x,\frac{\dd\pi_0}{\dd\lambda};y,\frac{\dd\pi_1}{\dd\lambda}\Big)\,\lambda(\dd x,\dd y),\]
where $\lambda$ is any measure dominating $\pi_0$ and $\pi_1$. By homogeneity, the integral does not depend on the choice of $\lambda$.
Under the above setting, we have the following equivalence between dynamic and static formulations, as well as $\hat{C}_D$ of \eqref{eq:OT_classical}.
\begin{thm}\label{thm:dyn_static}
    Let Assumption~\ref{assum:additive} hold with $\cA=\{0\}\times\R^d\times([0,\bar\gamma]\cap\R)$ and $\sum_l lp_l<\infty$.
    Let $\mu\in\cM_p(\R^d)\setminus\{0\}$ and $\nu\in\cM_p(\R^d)$. Then\\
    \emph{(i)} $C_{\rm dyn}(\mu,\nu)\leq\hat C_D(\mu,\nu)$.\\
    \emph{(ii)} Suppose in addition that $\bar\gamma<\infty$ and that there exists $C\in(0,\infty)$ such that
    \begin{equation}\label{eq:quadratic_coercivity}
        \abs{\beta}^2\leq C\big(1+L(t,x,\beta,\gamma)\big),\quad\forall(t,x,\beta,\gamma)\in[0,1]\times\R^d\times\R^d\times[0,\bar\gamma].
    \end{equation}
    Then $C_{\rm dyn}(\mu,\nu)=\hat C_D(\mu,\nu)$.\\
    \emph{(iii)} It holds that $C_{\rm stat}(\mu,\nu)\leq\hat C_D(\mu,\nu)$.
    If, in addition, $\bar\gamma<\infty$ and there exists $C\in(0,\infty)$ such that
    \begin{equation}\label{eq:linear_coercivity}
        \abs{\beta}\leq C\big(1+L(t,x,\beta,\gamma)\big),\quad\forall(t,x,\beta,\gamma)\in[0,1]\times\R^d\times\R^d\times[0,\bar\gamma],
    \end{equation}
    then $C_{\rm stat}(\mu,\nu)=\hat C_D(\mu,\nu)$.
    In particular, under the assumptions of (ii), 
    \[C_{\rm dyn}(\mu,\nu)=C_{\rm stat}(\mu,\nu)=\hat C_D(\mu,\nu).\]
\end{thm}

\begin{rem}
    Theorem~\ref{thm:dyn_static} extends the equivalence between the dynamic and static (semi-coupling) formulations of~\cite[Theorem 4.3]{chizat2018unbalanced} in several directions.\\
    \emph{(a) Unbounded domain.}
    In~\cite[Theorem 4.3]{chizat2018unbalanced}, the measures live on a compact domain $\Omega\subset\R^d$, star-shaped with respect to a set of points with nonempty interior; this assumption is needed for the smoothing step of their proof.
    Here, the measures are only required to have finite $p$th moments on the whole space $\R^d$.\\
    \emph{(b) General dependence on $(t,x)$.}
    In~\cite{chizat2018unbalanced}, the infinitesimal cost does not depend on time and depends on $x$ only multiplicatively, \ie, it is of the form $\sum_{i=1}^N\lambda_i(x)\tilde f_i$ for continuous $\lambda_i>0$ (their assumption (C1)), and it satisfies a doubling condition in the source variable (their assumption (C2)).
    Here, $L$ may depend on $(t,x)$ in a general (measurable in $t$, continuous in $x$) way, and no doubling condition is required.
    For the equalities in (ii) and (iii), this is because the rate $\gamma$ ranges over the bounded set $[0,\bar\gamma]$; the inequalities in (i) and in the first part of (iii) also allow $\bar\gamma=\infty$.
    In particular, the static formulation is meaningful for time-dependent Lagrangians, with the path cost $c_L$ defined on $[0,1]$.\\
    \emph{(c) Fewer assumptions for one inequality.}
    The inequalities $C_{\rm dyn}\leq\hat C_D$ and $C_{\rm stat}\leq\hat C_D$ hold under Assumption~\ref{assum:additive}, with $\cA=\{0\}\times\R^d\times([0,\bar\gamma]\cap\R)$ and $\sum_llp_l<\infty$, without any coercivity condition and possibly with $\bar\gamma=\infty$, and the reverse inequality only requires $\bar\gamma<\infty$ and the linear coercivity~\eqref{eq:linear_coercivity}.\\
    \emph{(d) Probabilistic interpretation.}
    Combined with Theorem~\ref{thm:classical_equivalence}, under the assumptions of (ii) and $M_p\geq(1+\mu(\R^d))^p$, the dynamic and static problems coincide with the branching problem $C_D$, so that optimal (or $\varepsilon$-optimal) solutions of the formulations of~\cite{chizat2018unbalanced} are realized by branching processes.
    Moreover, under the additional assumptions of Section~\ref{sec:duality} (Assumption~\ref{coercivity_branching_transport_kernel}, and, for the dual attainment, Assumption~\ref{assum:cone} and~\eqref{eq:mass_strict}, with the corresponding conditions on $M_p$), the duality and existence results of Section~\ref{sec:duality} apply to them.\\
    The methods of proof also differ.
    Instead of the regularization argument of~\cite{chizat2018unbalanced}, we use, in (ii), the superposition principle for the continuity equation with reaction of~\cite{almi2026lagrangian} (see also~\cite{maniglia2007probabilistic} for bounded reaction terms), which requires the finite quadratic energy $\int(\abs{b}^2+\abs{\kappa g}^2)\,\dd\rho<\infty$ ensured by~\eqref{eq:quadratic_coercivity}; the latter holds, e.g., if $p\geq2$ and~\eqref{eq:additive_coercivity} holds.
    In (iii), instead of the atomic approximation of semi-couplings of~\cite[Lemma 4.4]{chizat2018unbalanced} combined with lower semicontinuity of the dynamic cost, we use a measurable selection of nearly optimal paths.\\
    On the other hand, in our setting the source term $\kappa\zeta$ has the sign of $\kappa$, and, when $\bar\gamma<\infty$ (as required for the equalities), its density $\kappa\,\dd\zeta/\dd\rho$ is bounded by $\abs{\kappa}\bar\gamma$, since mass is created or destroyed only through branching at bounded rates.
    The framework of~\cite{chizat2018unbalanced} allows unbounded source terms of both signs, as for the Wasserstein--Fisher--Rao metric, which is not covered by Theorem~\ref{thm:dyn_static}.
\end{rem}

Combining Theorems~\ref{thm:classical_equivalence} and~\ref{thm:dyn_static}, the four formulations coincide:
\[C_D=\hat C_D=C_{\rm dyn}=C_{\rm stat},\]
if all their assumptions simultaneously hold.

\section{Duality and existence of primal and dual optimizers}\label{sec:duality}
In this section, we state our main results on the duality of unbalanced optimal transport via branching diffusions and on the existence of primal and dual optimizers.
The proofs are given in Section~\ref{sec:proofs}.

\subsection{Duality and existence of an optimal branching diffusion}\label{subsec:duality_results}
We impose the following coercivity condition on the transport kernel $\ell$ (recall Assumption~\ref{assum:branching_transport_kernel}).
\begin{assu}\label{coercivity_branching_transport_kernel}
    Under the conventions of Section~\ref{sec:branching_transport},
    there exist some constants $r\in(1,p\wedge2],\,C\in(0,\infty)$
    such that $\sum_{l\in\dbN}l^ rp_l<\infty$ and that either of the following holds:\\
    \emph{(I)}
    For all
    \[t\in[0,1],\quad e=\sum_{k\in K}\delta_{(k,x^k)}\in E,\quad\bar{a}=\big(v^k=(\alpha^k,\beta^k,\gamma^k)\big)_{k\in\dbK}\in\bar{\cA},\]
    we have
    \[\sum_{k\in K}|v^k|^p+\kappa_+\Big((\#K)^{r-1}\sum_{k\in K}\gamma^k+\sum_{k\in K}\gamma^k\big(1+|x^k|^p\big)\Big)\leq C\big(\# K+\ell(t,e,\bar{a})\big),\]
    where $\kappa_+$ is given by~\eqref{eq:average_birth_death}.\\
    \emph{(II)}
    It holds that $\bar{\gamma}<\infty$ (recall~\eqref{eq:death_rate_bound}), and additionally, for all $(t,e,\bar{a})\in[0,1]\times E\times\bar{\cA}$, that
    \[\sum_{k\in K}|v^k|^p\leq C\big(\# K+\ell(t,e,\bar{a})\big).\]
\end{assu}

The coercivity condition yields the following moment estimate on the terminal marginal measures.
\begin{lem}\label{lem:endpoint_moment}
    Let Assumptions~\ref{assum:branching_transport_kernel} and~\ref{coercivity_branching_transport_kernel} hold, and let $\mu\in\cM_p(\R^d)$.
    Then there exists a constant $C\in(0,\infty)$, depending only on $\mu$, $M_p$, $p$, $r$, $\mathbf{p}$, $\bar\gamma$ and the constant in Assumption~\ref{coercivity_branching_transport_kernel}, such that
    \[\sup_{t\in[0,1]}\langle 1+\abs{\cdot}^p,\mu^\dbP_t\rangle\leq C\big(1+J(\dbP)\big),\quad\forall\dbP\in\cP_{ad}(\mu).\]
    In particular, $\mu^\dbP_t\in\cM_p(\R^d)$ for all $t\in[0,1]$ whenever $J(\dbP)<\infty$.
\end{lem}

For $\mu,\nu\in\cM_p(\R^d)$, we consider the dual problem
\begin{equation}\label{eq:branching_duality}
    V_D(\mu,\nu):=\sup_{\varphi\in\cC_p(\R^d)}D_\nu(\varphi),\qquad D_\nu(\varphi):=\inf_{\dbP\in\cP_{ad}(\mu),\,J(\dbP)<\infty}\big\{J(\dbP)+\langle\varphi,\mu^\dbP_1-\nu\rangle\big\},
\end{equation}
where the dependence of $D_\nu$ on $\mu$ is suppressed from the notation.
By Lemma~\ref{lem:endpoint_moment}, $D_\nu$ is well defined on $\cC_p(\R^d)$ with values in $[-\infty,\infty]$, and it is concave as an infimum of affine functionals.
Moreover, the weak duality $V_D(\mu,\nu)\leq C_D(\mu,\nu)$ is immediate, since $D_\nu(\varphi)\leq J(\dbP)$ for every $\dbP\in\cP_{ad}(\mu,\nu)$.
Under the above coercivity condition, we can prove that the duality has no gap and that the primal OT problem is attained.
\begin{thm}\label{thm:branching_duality}
    Let Assumptions~\ref{assum:branching_transport_kernel} and~\ref{coercivity_branching_transport_kernel} hold, and let $\mu,\nu\in\cM_p(\R^d)$.\\
    \emph{(i) Duality:} $C_D(\mu,\nu)=V_D(\mu,\nu)$.\\
    \emph{(ii) Existence of an optimal branching diffusion:} if $C_D(\mu,\nu)<\infty$, there exists $\dbP^*\in\cP_{ad}(\mu,\nu)$ such that $J(\dbP^*)=C_D(\mu,\nu)$.
\end{thm}

\begin{rem}\label{rem:additive_coercive}
    Consider some measurable $L:[0,1]\times \R^d\times\cA\to[0,\infty)$, where
    $L(t,\cdot,\cdot)$ is continuous for all $t\in[0,1]$ and
    $L(t,x,\cdot)$ is convex for all $(t,x)\in[0,1]\times\R^d$.
    Suppose that
    \begin{equation}\label{eq:additive_coercivity}
        \abs{v}^p\leq C\big(1+L(t,x,v)\big),\quad\forall (t,x,v)\in[0,1]\times\R^d\times\cA,
    \end{equation}
    for some constant $C\in(0,\infty)$.
    Suppose also that $\sum_{l\in\dbN}l^rp_l<\infty$ for some $r\in(1,p\wedge2]$.
    If $\kappa\leq 0$ or $\bar{\gamma}<\infty$, then
    the additive form
    \[\ell(t,e,\bar{a})=\sum_{k\in K}L(t,x^k,v^k),\quad (t,e,\bar{a})\in[0,1]\times E\times\bar{\cA}\]
    naturally satisfies Assumptions~\ref{assum:branching_transport_kernel} and \ref{coercivity_branching_transport_kernel}.
    Otherwise, we can take
    \[\ell(t,e,\bar{a})=\sum_{k\in K}L(t,x^k,v^k)+c\kappa_+\sum_{k\in K}\gamma^k\big((\# K)^{r-1}+1+|x^k|^p\big),\]
    with any constant $c\in(0,\infty)$.
\end{rem}

The main duality theorem above is based upon the regularity of $C_D$ as follows.
\begin{prop}\label{prop:branching_regularity}
    Let Assumptions~\ref{assum:branching_transport_kernel} and \ref{coercivity_branching_transport_kernel} hold.
    Then the optimal transport $C_D$ defined by \eqref{eq:branching_OT} is convex and lower semi-continuous on $\cM_p(\R^d)\times\cM_p(\R^d)$.
\end{prop}
The proofs of Proposition~\ref{prop:branching_regularity} and Theorem~\ref{thm:branching_duality} are given in Subsections~\ref{subsec:proof_regularity} and~\ref{subsec:proof_duality}, respectively.

\subsection{Existence of a dual optimizer}\label{subsec:dual_attainment}
In this subsection, we study dual attainment of the optimal transport problem~\eqref{eq:branching_OT}, \ie,
existence of a dual optimizer $\varphi^*$ such that, for $\mu,\nu\in\cM_p(\R^d)$, (recall~\eqref{eq:branching_duality})
\[D_\nu(\varphi^*)=\sup_{\varphi\in\cC_p(\R^d)} D_\nu(\varphi)=C_D(\mu,\nu).\]
This dual maximizer, however, does not necessarily exist in $\cC_p(\R^d)$ (see Remark~\ref{rem:attainment_example} below).
Following the approach of~\cite{beiglbock2025fundamental} for weak OT, we extend the domain of $D_\nu$ as follows:
\begin{equation}\label{eq:dual_cost_extended}
    \begin{aligned}
    D_\nu(\varphi):=\,&\inf_{\dbP\in\cP_{ad}(\mu),\,\langle\abs{\varphi},\mu^\dbP_1\rangle<\infty}\big\{J(\dbP)+\langle\varphi,\mu^\dbP_1-\nu\rangle\big\}\\
    =\,&\inf_{\eta\in\cM_p(\R^d),\,\langle\abs{\varphi},\eta\rangle<\infty}\big\{C_D(\mu,\eta)+\langle\varphi,\eta-\nu\rangle\big\}\in[-\infty,\infty],\quad\varphi\in\dbL^1(\nu).
    \end{aligned}
\end{equation}
In the first line, we use the convention $J(\dbP)+\langle\varphi,\mu^\dbP_1-\nu\rangle=\infty$ if $J(\dbP)=\infty$.
The two lines coincide: if $J(\dbP)<\infty$, then $\eta:=\mu^\dbP_1\in\cM_p(\R^d)$ by Lemma~\ref{lem:endpoint_moment}, and $J(\dbP)\geq C_D(\mu,\eta)$; conversely, for $\eta$ with $C_D(\mu,\eta)<\infty$, the infimum defining $C_D(\mu,\eta)$ runs over $\dbP\in\cP_{ad}(\mu,\eta)$.
Moreover, for $\varphi\in\cC_p(\R^d)$, we have $\langle\abs\varphi,\mu^\dbP_1\rangle<\infty$ whenever $J(\dbP)<\infty$, again by Lemma~\ref{lem:endpoint_moment}, so that~\eqref{eq:dual_cost_extended} agrees with the definition of $D_\nu$ in~\eqref{eq:branching_duality}.

\begin{rem}\label{rem:pointwise_L1}
    In \eqref{eq:dual_cost_extended}, we abuse the notation by denoting by $\dbL^1(\nu)$ the space of all pointwise defined Borel functions $\varphi:\R^d\to[-\infty,+\infty]$ such that $\langle\abs{\varphi},\nu\rangle<\infty$.
    The values of $\varphi$ on $\nu$-null sets can affect its integral on $\nu$-singular $\mu^\dbP_1$, and thus change the value of $D_\nu(\varphi)$.
\end{rem}

\begin{rem}\label{rem:additive}
    If both Assumptions~\ref{assum:additive} and~\ref{coercivity_branching_transport_kernel} hold,
    then $L$ satisfies the coercivity of \eqref{eq:additive_coercivity}
    and we have either $\kappa\leq0$ or $\bar{\gamma}<\infty$, with both scenarios addressed by the following assumption.
\end{rem}

\begin{assu}\label{assum:cone}
    Either of the following properties holds for $\cA$ and $L$.\\
    \emph{(A)} For some (and thus all) $\theta>1$, it holds that
    \[\theta\cA:=\{\theta v:\,v\in\cA\}\subset\cA.\]
    \emph{(B)} It holds that $\bar{\gamma}<\infty$ (recall \eqref{eq:death_rate_bound}), and, for the initial measure $\mu$ under consideration, the following \emph{rate-slack condition} holds:
    for every $\eta\in\cM_p(\R^d)$ with $C_D(\mu,\eta)<\infty$ and $\eta(\R^d)\in I_\mu$, and every $\varepsilon>0$, there exist $\theta_0>1$ and $\dbP\in\cP_{ad}(\mu,\eta)$ with $J(\dbP)\leq C_D(\mu,\eta)+\varepsilon$ whose control $\bar a=(v^k)_{k\in\dbK}$ satisfies
    \[\theta_0v^k_t\in\cA,\quad\dd t\otimes\dd\dbP\text{-a.e.},\ \forall k\in\dbK.\]
    Here $I_\mu:=\{\mu(\R^d)\exp(\kappa s):\,s\in(0,\bar\gamma)\}$ if $\kappa\neq0$, and $I_\mu:=\{\mu(\R^d)\}$ if $\kappa=0$.
\end{assu}

\begin{rem}\label{rem:rate_slack}
    The rate-slack condition in (B) can be equivalently written as
    \begin{equation}\label{eq:rate_slack}
        \lim_{q\uparrow 1}C_D^q(\mu,\eta)=C_D(\mu,\eta),\quad\forall\eta\in\cM_p(\R^d)\text{ with }\eta(\R^d)\in I_\mu,\,C_D(\mu,\eta)<\infty,
    \end{equation}
    where $C_D^q$, for $q\in(0,1]$, denotes the value~\eqref{eq:branching_OT} with $\cA$ replaced by $q\cA=\{qv:\,v\in\cA\}\subset\cA$.
    This is naturally fulfilled under (A), where $q\cA=\cA$ for all $q>0$.
    
    Note that $\eta(\R^d)\in I_\mu$ cannot be dropped: if $\kappa\neq0$ and $\eta(\R^d)=\mu(\R^d)\exp(\kappa\bar\gamma)$, then, by Lemma~\ref{lem:mass_balance} below, every $\dbP\in\cP_{ad}(\mu,\eta)$ uses the maximal rate $\gamma^k\equiv\bar\gamma$.
    Such $\eta$ are handled by a convexity argument in the proof of Theorem~\ref{thm:dual_attainment}.
\end{rem}

\begin{rem}
    A structural condition that ensures the rate-slack condition in (B) of Assumption~\ref{assum:cone} is $L\in\cC_p([0,1]\times\R^d\times\cA)$, combined with $\bar{\gamma}<\infty$ and Assumptions~\ref{assum:additive} and \ref{coercivity_branching_transport_kernel}.

    In fact, write $F_q(\cdot):=C_D^q(\mu,\cdot)$ with $F(\cdot):=F_1(\cdot)$ and denote by
    $\hat C_D^q$ the value~\eqref{eq:OT_classical} with $\cA$ replaced by $q\cA$.
    Let $m:=\mu(\R^d)>0$, with $M_p$ large enough.
    By Theorem~\ref{thm:classical_equivalence}, we have
    \[F_q(\cdot)=C_D(\mu,\cdot)=\hat C_D(\mu,\cdot),\]
    and thus we consider Definition~\ref{admissible_canonical_classical} with the control set $q\cA$.
    For each fixed $\varepsilon>0$, let $\dbP$ be an admissible law with characteristics $v^\dbP=(\alpha,\beta,\gamma)$ and cost
    \[\hat J(\dbP)\leq F(\eta)+\varepsilon,\quad \eta=\mu^\dbP_1.\] 
    Let us write $(X,\Gamma)=(X^\dbP,\Gamma^\dbP)$,
    and by the Burkholder--Davis--Gundy inequality we have
    \[
     \dbE\int_0^1 |v_s|^p\dd s + \dbE\sup_{s\in[0,1]}|X_s|^p<\infty.
    \]
    For $q\in(1/2,1]$, we can choose some admissible $\dbP^q$, where the canonical process is a.s. equal to
    \[
     (X^q_t,\Gamma^q_t):=
     \begin{cases}
     (X_0+q(X_{t/q}-X_0),\ q^2\Gamma_{t/q}),&0\leq t\leq q,\\
     (X_0+t(X_1-X_0),\ q^2\Gamma_1),&q<t\leq1,
     \end{cases}
    \]
    with controls $v^{\dbP^q}_t\in q\cA$ a.e. and  $\mu^{\dbP^q}_1=:\eta_q$ satisfying
    \[\langle \varphi,\eta_q\rangle=\dbE^\dbP[m\exp(\kappa q^2\Gamma_1)\varphi(X_1)],\quad\forall\varphi\in\cC_b(\R^d).\]
    By growth rate and continuity of $L$, we can apply the dominated convergence theorem to $\hat{J}(\dbP^q)$ and obtain
    \[\lim_{q\uparrow 1}\hat J(\dbP^q)=\hat{J}(\dbP)\leq F(\eta)+\varepsilon.\]
    Additionally, we observe, for some constant $C>0$ independent of $q$, that
    \[
     \norm{\frac{\dd\eta_q}{\dd\eta}-1}_{\dbL^\infty(\eta)}
     \leq \exp(|\kappa|(1-q^2)\bar\gamma)-1\leq C(1-q).
    \]
    Hence, let $\xi_q=(\eta-(1-d_q)\eta_q)/d_q$ with $d_q=\sqrt{1-q}$,
    and we have
    \[\norm{\frac{\dd\xi_q}{\dd\eta}-1}_{\dbL^\infty(\eta)}\leq Cd_q,\]
    for some $C\in(0,\infty)$ independent of $q$.
    Therefore, $\xi_q\in\cM_p(\R^d)$ for $q$ close to one, with $F_q(\xi_q)$ uniformly bounded by Lemma~\ref{lem:reachable} applied to $C_D^q$.
    Since $\eta=(1-d_q)\eta_q+d_q\xi_q$, by convexity we have
    \[
     F(\eta)\leq F_q(\eta)
     \leq (1-d_q)F_q(\eta_q)+d_q F_q(\xi_q)\leq (1-d_q)\hat{J}(\dbP^q)+d_q F_q(\xi_q).
    \]
    Consequently, \eqref{eq:rate_slack} holds by letting $q\uparrow 1$ and then $\varepsilon\downarrow 0$.
\end{rem}

Combining the above assumptions, we obtain the existence of an extended-real-valued dual optimizer as follows.
\begin{thm}\label{thm:dual_attainment}
    Let Assumptions~\ref{assum:additive}, \ref{coercivity_branching_transport_kernel} and \ref{assum:cone} hold.
    Let $\mu,\nu\in\cM_p(\R^d)\setminus\{0\}$, and suppose that the constant $M_p$ of Definition~\ref{admissible_branching_canonical} satisfies
    \begin{equation}\label{eq:Mp_bound}
        M_p\geq\big(1+\mu(\R^d)\big)^p.
    \end{equation}
    If
    $C_D(\mu,\nu)<\infty$
    and, if $\kappa\neq 0$ (recall~\eqref{eq:average_birth_death}),
    \begin{equation}\label{eq:mass_strict}
        0<\frac{1}{\kappa}\log\big(\frac{\nu(\R^d)}{\mu(\R^d)}\big)<\bar{\gamma},
    \end{equation}
    then there exists a dual optimizer $\varphi^*\in\dbL^1(\nu)$ (recall Remark~\ref{rem:pointwise_L1}) for \eqref{eq:branching_OT} such that
    \[D_\nu(\varphi^*)=\sup_{\varphi\in\cC_p(\R^d)}D_\nu(\varphi)=C_D(\mu,\nu).\]
    In particular, there exists a maximizing sequence $(\varphi_n)_{n\geq 1}\subset\cC_p(\R^d)$ converging $\nu$-a.e. to $\varphi^*$.
\end{thm}

The proof of Theorem~\ref{thm:dual_attainment}, given in Subsection~\ref{subsec:proof_attainment}, mainly follows the approach of~\cite{beiglbock2025fundamental} to dual attainment in weak optimal transport: an $\dbL^1(\nu)$-bounded maximizing sequence, Koml\'os' theorem, and an Egorov-type argument to identify the limit as a dual optimizer.
The main new ingredients in our setting are the perturbation estimates of Lemmas~\ref{lem:local_perturbation}--\ref{lem:egorov_sets}, which rely on explicit constructions of branching diffusions.

\begin{rem}\label{rem:attainment_example}
    Let $d=1,\,p=r=2$ and
    \[p_0=p_2=\frac{1}{2},\quad\cA=\{0\}\times\R\times[0,\infty)\]
    in the branching dynamics, and take
    \[L(t,x,v)=\frac{1}{2}\big(\beta^2+(\gamma-1)^2\big),\quad \big(t,x,v=(0,\beta,\gamma)\big)\in [0,1]\times\R\times\cA.\]
    We can check that conditions of Theorem~\ref{thm:dual_attainment} are fulfilled, and by Benamou--Brenier formula, that
    \[C_D(\mu,\nu)=\frac{1}{2}\big(\cW_2(\mu,\nu)\big)^2,\quad\forall \mu,\nu\in\cP_2(\R).\]
    Consider $\mu=\sum_{n\geq1}2^{-n}\delta_n,\,\nu=\delta_0$, with
    \[C_D(\mu,\nu)=\frac{1}{2}\sum_{n\geq 1}2^{-n}n^2=3.\]
    Assume $\varphi$ is a finite-valued dual optimizer.
    Then it holds by \eqref{eq:dual_cost_extended} that
    \[D_\nu(\varphi)=C_D(\mu,\nu)\leq C_D\big(\mu,\nu+2^{-n}(\delta_1-\delta_0)\big)+2^{-n}(\varphi(1)-\varphi(0)),\]
    and thus
    \[\varphi(1)-\varphi(0)\geq \frac{1}{2}\big(n^2-(n-1)^2\big)=  n-\frac{1}{2},\]
    for all $n\geq 1$, which leads to contradiction.
    Hence, there is no finite-valued dual optimizer; in particular, the supremum in~\eqref{eq:branching_duality} is not attained in $\cC_2(\R)$.
    On the other hand, consider a sequence $(\varphi_j)_{j\geq 1}\subset\cC_2(\R)$ such that
    \[\varphi_j(y):=\frac{j y^2}{2},\quad y\in\R,\]
    and we have
    \[D_\nu(\varphi_j)=\inf_{\eta\in\cP_2(\R)}\big\{\frac{1}{2}(\cW_2(\mu,\eta))^2+\langle\varphi_j,\eta\rangle\big\}\]
    \[\geq\int_\R\inf_{y\in\R}\big\{\varphi_j(y)+\frac{1}{2}(x-y)^2\big\}\,\mu(\dd x)=\frac{3j}{j+1}\uparrow3=C_D(\mu,\nu).\]
    Therefore, $(\varphi_j)_{j\geq 1}$ is a maximizing sequence of $D_\nu$, where we can check that
    \[\varphi^*(y):=\lim_{j\to\infty}\varphi_j(y)=
    \begin{cases}
        \infty, &y\neq0,\\
        0, &y=0,
    \end{cases}\quad y\in\R,\]
    is a dual optimizer in this scenario.
\end{rem}

\begin{rem}
Dual attainment results based on compactness arguments have also been obtained for the optimal Skorokhod embedding problem (cf.~\cite{beiglbock2021fine}), multi-period martingale optimal transport (cf.~\cite{che2026dual}), the martingale Benamou--Brenier problem (cf.~\cite{backhoff2026existence,schachermayer2025stretched}), the martingale Schr\"odinger bridge (cf.~\cite{nutz2024martingale}), and weak OT with moment constraints (cf.~\cite{carlier2025weak}).
\end{rem}

Under the conditions of Theorem~\ref{thm:dual_attainment}, we observe, for each dual optimizer $\varphi^*$ and $\eta\in\cM_p(\R^d)$ with $\langle\abs{\varphi^*},\eta\rangle<\infty$, that
\[C_D(\mu,\eta)\geq C_D(\mu,\nu)+\langle -\varphi^*,\eta-\nu\rangle,\]
which reveals the following link between primal and dual optimizers.

\begin{cor}\label{cor:primal_dual}
    Suppose that the conditions of Theorem~\ref{thm:dual_attainment} hold, and let $\varphi^*$ be a dual optimizer of $C_D(\mu,\nu)$ given by Theorem~\ref{thm:dual_attainment}.
    Then $\dbP\in\cP_{ad}(\mu,\nu)$ is a primal optimizer of $C_D(\mu,\nu)$ if and only if
    \[\dbP\in\argmin\Big\{J(\dbP')+\langle\varphi^*,\mu^{\dbP'}_1\rangle:\quad\dbP'\in\cP_{ad}(\mu),\,\langle\abs{\varphi^*},\mu^{\dbP'}_1\rangle<\infty\Big\}.\]
\end{cor}

\section{Proofs}\label{sec:proofs}

\subsection{Proofs of the results in Subsections~\ref{subsec:strong} and~\ref{subsec:relaxed}}\label{subsec:proofs_sec2}

\begin{proof}[Proof of Proposition~\ref{prop:Pad_convex}]
Consider $\dbP^1,\dbP^2\in\cP_{ad}$ with characteristics $\bar{a}^1=(v^{1,k})_{k\in\dbK},\bar{a}^2=(v^{2,k})_{k\in\dbK}$, respectively, and
\[
    \dbP:=(1-\theta)\dbP^1+\theta\dbP^2,
\]
for some $\theta\in(0,1)$.
Note that $\dbP^1,\dbP^2\ll \dbP$, and thus we define
\[
    R^i:=\frac{\dd\dbP^i}{\dd\dbP},
    \qquad
    R^i_t:=\dbE^\dbP[R^i\mid\cF_t],\,t\in[0,1],
    \qquad i=1,2,
\]
and consequently,
\[
    \bar{a}_t:=(1-\theta)R^1_{t-}\bar{a}^1_t+\theta R^2_{t-}\bar{a}^2_t\in\cF_{t-},\quad t\in[0,1].
\]
Since $R^1,R^2\geq0$ and $(1-\theta)R^1+\theta R^2=1$, $\dbP$-a.s., we have
\[(1-\theta)R^1_{t-},\,\theta R^2_{t-}\geq 0,\quad(1-\theta)R^1_{t-}+\theta R^2_{t-}=1,\quad\dd t\otimes\dd\dbP\text{-a.e.},\]
so that each $v^k_t$ is a convex combination of $v^{1,k}_t,v^{2,k}_t\in\cA$.
By convexity of $\cA$, we obtain
\[v^k_t\in\cA\quad\dd t\otimes\dd\dbP\text{-a.s.},\quad k\in\dbK.\]
Utilizing Tonelli's theorem and predictability of $\bar{a}^1,\bar{a}^2$, we have
\[
\begin{aligned}
    I(\dbP)\leq\,& (1-\theta)\dbE^\dbP\Big[\int_0^1 R^1_{t-}\sum_{k\in K_{t-}}\abs{v^{1,k}_t}\,\dd t\Big]+\theta\dbE^\dbP\Big[\int_0^1 R^2_{t-}\sum_{k\in K_{t-}}\abs{v^{2,k}_t}\,\dd t\Big]\\
    =\,& (1-\theta)\dbE^\dbP\bigg[\int_0^1 \dbE^\dbP\Big[R^1\sum_{k\in K_{t-}}|v^{1,k}_t|\big\vert\cF_{t-}\Big]\,\dd t\bigg]+\theta\dbE^\dbP\bigg[\int_0^1 \dbE^\dbP\Big[R^2\sum_{k\in K_{t-}}|v^{2,k}_t|\big\vert\cF_{t-}\Big]\,\dd t\bigg]\\
    =\,& (1-\theta)\dbE^\dbP\Big[R^1\int_0^1 \sum_{k\in K_{t-}}|v^{1,k}_t|\,\dd t\Big]+\theta\dbE^\dbP\Big[R^2\int_0^1 \sum_{k\in K_{t-}}|v^{2,k}_t|\,\dd t\Big]\\
    =\,& (1-\theta)\dbE^{\dbP^1}\Big[\int_0^1 \sum_{k\in K_{t-}}|v^{1,k}_t|\,\dd t\Big]+\theta\dbE^{\dbP^2}\Big[\int_0^1 \sum_{k\in K_{t-}}|v^{2,k}_t|\,\dd t\Big]\\
    =\,& (1-\theta)I(\dbP^1)+\theta I(\dbP^2)<\infty.
\end{aligned}
\]
We can then check, by \eqref{branching_martingale_problem}, that $\bar{a}$ is the admissible characteristic of $\dbP$.
Additionally, it is clear that initial constraints of (ii) of Definition~\ref{admissible_branching_canonical} still hold for $\dbP$.
\end{proof}

We next show that the integrated generator is continuous on the enlarged canonical space; this is used repeatedly below.
\begin{lem}\label{lem:integrated_generator}
    For each test function $f=\Phi_{\tilde\varphi}$ such that $\Phi\in\cC_b^2(\R),\tilde{\varphi}\in\cC_b^2(\dbK\times\R^d)$, let
    \begin{equation}\label{eq:B}
        B_t^f(Z,\Lambda):=\int_{[0,t]\times\bar{\cA}}
                  \cH^{\bar a}f(Z_s)\,\Lambda(\dd s,\dd\bar a).
    \end{equation}
    Then $B_t^f\in\cC_1(\bar{\Omega})$ for all $t\in[0,1]$.
\end{lem}
\begin{proof}
By regularity of $f$, we can check the continuity of
\[(e,\bar{a})\mapsto \cH^{\bar{a}}f(e)\]
on $E\times\bar{\cA}$ and that
\[\abs{\cH^{\bar{a}}f(e)}\leq C\norm{\bar{a}}_1,\quad \forall(e,\bar{a})\in E\times\bar{\cA}\]
for some positive constant $C$ dependent on $f$.
Hence, it holds that
\[\abs{B^f_t}\leq C\norm{\Lambda}_1\]
for some constant $C>0$.

For continuity of $B_t^f$, consider
$(Z^{(n)},\Lambda^{(n)})\to(Z,\Lambda),\,n\to\infty$ in $\bar{\Omega}$.
Let us consider the complete separable metric space
\[\bar{\cX}:=[0,1]\times\big(E,d_E\wedge 1\big)\times\bar{\cA},\]
along with
\[
 Q_n(\dd s,\dd e,\dd\bar a)
   :=\Lambda^{(n)}(\dd s,\dd\bar a)\delta_{Z^{(n)}_s}(\dd e),n\geq 1,
 \quad
 Q(\dd s,\dd e,\dd\bar a)
   :=\Lambda(\dd s,\dd\bar a)\delta_{Z_s}(\dd e)\in\cP(\bar{\cX}).
\]
For any bounded Lipschitz $\psi:\bar{\cX}\to\R$ with the Lipschitz constant $\abs{\psi}_\Lip$, we have
\[
\begin{aligned}
    \abs{\langle\psi,Q_n-Q\rangle}=\,&\Big|\int_{[0,1]\times\bar{\cA}}\big(\psi(s,Z^{(n)}_s,\bar a)-\psi(s,Z_s,\bar a)\big)\,\Lambda^{(n)}(\dd s,\dd\bar{a})\\
    &\quad+\int_{[0,1]\times\bar{\cA}}\psi(s,Z_s,\bar a)\,(\Lambda^{(n)}-\Lambda)(\dd s,\dd\bar{a})\Big|\\
    \leq\,&\abs{\psi}_\Lip\int_{[0,1]\times\bar{\cA}}\big(d_E(Z^{(n)}_s,Z_s)\wedge1\big)\,\Lambda^{(n)}(\dd s,\dd\bar{a})\\
    &\quad+\abs{\int_{[0,1]\times\bar{\cA}}\psi(s,Z_s,\bar a)\,(\Lambda^{(n)}-\Lambda)(\dd s,\dd\bar{a})}\\
    =\,&\abs{\psi}_\Lip \int_0^1\big(d_E(Z^{(n)}_s,Z_s)\wedge1\big)\,\dd s\\
    &\quad+\abs{\int_{[0,1]\times\bar{\cA}}\psi(s,Z_s,\bar a)\,(\Lambda^{(n)}-\Lambda)(\dd s,\dd\bar{a})}\\
\end{aligned}
\]
Note that $Z$ is c\`adl\`ag, and thus has at most countable discontinuity points.
Hence, $d_E(Z^{(n)}_s,Z_s)\to0$ a.e. as $n\to\infty$ and $(s,\bar a)\mapsto\psi(s,Z_s,\bar a)$ is $\Lambda$-a.s. continuous.
Consequently, we have, by dominated convergence theorem and $\Lambda^{(n)}\to\Lambda$ in $\cW_1$, (recall Remark~\ref{rem:as_continuity})
\[\lim_{n\to\infty}\langle\psi,Q_n-Q\rangle=0,\]
which implies that $Q_n$ converges weakly to $Q$ (recall Remark~\ref{rem:weak_lipschitz}).
Since $(E,d_E\wedge1)$ has the same topology as $E=(E,d_E)$, weak convergences on $\cP(\bar{\cX})$ and $\cP([0,1]\times E\times\bar{\cA})$ are equivalent.

For each $R\in(0,\infty)$, we consider $g_R\in\cC([0,\infty);[0,1])$ such that
$g_R|_{[0,R]}\equiv1,\,g_R|_{[2R,\infty)}\equiv0$,
which induces the bounded and $Q$-a.s. continuous function
\[
 \psi_R:(s,e,\bar a)\longmapsto
 \1_{[0,t]}(s)g_R(\|\bar a\|_1)\cH^{\bar a}f(e).
\]
By $Q_n\to Q$ in $\cP(\bar{\cX})$, it holds that
\[
\begin{aligned}
    \limsup_{n\to\infty}\abs{B_t^f(Z^{(n)},\Lambda^{(n)})- B_t^f(Z,\Lambda)}\leq\,&\limsup_{n\to\infty}\Big(\abs{\langle\psi_R,Q_n-Q\rangle}\\
    &\quad+\abs{\langle\psi_R,Q_n\rangle-B_t^f(Z^{(n)},\Lambda^{(n)})}+\abs{\langle\psi_R,Q\rangle-B_t^f(Z,\Lambda)}\Big)\\
    \leq\,& C\sup_{n\geq 1}\int_{[0,1]\times\bar{\cA}}\norm{\bar{a}}_1\mathbbm{1}_{\norm{\bar{a}}_1>R}(\Lambda^{(n)}+\Lambda)(\dd s,\dd\bar{a})
\end{aligned}
\]
As $\Lambda^{(n)}\to\Lambda$ in $\cW_1$, we let $R\to\infty$ and obtain,
by \cite[Proposition A.1]{lacker2015mean},
\[B_t^f(Z^{(n)},\Lambda^{(n)})\to B_t^f(Z,\Lambda),\]
which proves continuity.
\end{proof}

\begin{proof}[Proof of Proposition~\ref{branching_closedness_enlarged}]
    Consider a sequence $(\bar{\dbP}^n)_{n\geq1}\subset\bar{\cP}_{ad}$ converging in $\cW_1$ to some $\bar{\dbP}\in\cP_1(\bar{\Omega})$.

    \emph{Step 1:}
    Note that the value at $t=0$ is continuous in Skorokhod topology, and thus
    $(Z,\Lambda)\mapsto Z_0$ is continuous.
    Hence, we have
    \[
     \dbE^{\bar{\dbP}}[(N_0)^p]
     \leq\liminf_{n\to\infty} \dbE^{\bar{\dbP}^n}[(N_0)^p]\leq M_p.
    \]
    Moreover, note that the normalization
    \[K_0=\{k_1,k_2,...,k_{N_0}\}\]
    can be equivalently written as
    \[\sum_{i=1}^{\langle 1,Z_0\rangle}\langle\mathbf{1}_{k_i},Z_0\rangle=\langle 1,Z_0\rangle.\]
    Hence, let us define
    \[h_{\mathscr{K}}(e):=\Big|\sum_{i=1}^{\langle 1,e\rangle}\langle\mathbf{1}_{k_i},e\rangle-\langle 1,e\rangle \Big|,\quad e\in E.\]
    For $e_n\to e$ in $E$, we observe that set $K=K(e_n)$ of particles alive stays invariant for large enough $n$, which implies continuity of $h_{\mathscr{K}}$.
    Therefore, we have
    \[\dbE^{\bar{\dbP}}[h_{\mathscr{K}}(Z_0)]\leq\liminf_{n\to\infty} \dbE^{\bar{\dbP}^n}[h_{\mathscr{K}}(Z_0)]=0,\]
    and thus the normalization of $K_0$ holds for $\bar{\dbP}$.

    \emph{Step 2:}
    Now we recall, for any test function $f=\Phi_{\tilde\varphi}$,
    \[\bar{M}^f_t:=f(Z_t)-f(Z_0)-B^f_t,\quad t\in[0,1],\]
    which is clearly $\bar{\dbF}$-adapted.
    Hence, it remains to prove, for all $0\leq t<s\leq 1$ and $\bar{\cF}_t$-measurable $g\in\cC_b(\bar{\Omega})$, that
    \[\dbE^{\bar{\dbP}}[(\bar{M}^f_s-\bar{M}^f_t)g]=0.\]
    Let us write
    \[
     \Psi_{t,s}:=(\bar{M}^f_s-\bar{M}^f_t)g,
    \]
    which satisfies, by Lemma~\ref{lem:integrated_generator},
    \begin{equation}\label{eq:M-bound}
        \abs{\bar{M}^f_t(Z,\Lambda)},\abs{\Psi_{t,s}(Z,\Lambda)}\leq C(1+\norm{\Lambda}_1),\quad\forall(Z,\Lambda)\in\bar{\Omega},
    \end{equation}
    for some positive constant $C$.
    Note that for $t\in(0,1)$
    \[Z\mapsto Z_t\]
    is not necessarily continuous in Skorokhod topology,
    and thus we firstly consider a countable dense set $D\subset[0,1]$
    such that
    \[
     0,1\in D,\quad Z_t=Z_{t-}\text{ a.s. }\forall t\in(0,1)\cap D.
    \]
    Hence, the map $(Z,\Lambda)\mapsto Z_r$ is continuous for all $r\in D,\,(Z,\Lambda)\in\bar{\Omega}$, which implies, for all $t,s\in D,\,t<s$, $\Psi_{t,s}$ is $\bar{\dbP}$-a.s. continuous (recall Lemma~\ref{lem:integrated_generator}) and consequently,
    \begin{equation}\label{eq:dense-martingale}
        \dbE^{\bar{\dbP}}[\Psi_{t,s}]=\lim_{n\to\infty}\dbE^{\bar{\dbP}^n}[\Psi_{t,s}]=0
    \end{equation}
    as $\bar{\dbP}^n\to\bar{\dbP}$ in $\cW_1$.

    \emph{Step 3:}
    For general $0\leq t<s\leq1$ and $\bar{\cF}_t$-measurable $g\in\cC_b(\bar{\Omega})$, we consider sequences $t_j,s_j\in D,\,j\geq 1,$ decreasing to $t,s$,
    respectively, with $t_j<s_j$ for each $j$.
    Since $g$ is $\bar\cF_t$-measurable and $\bar\cF_t\subset\bar\cF_{t_j}$, we obtain, by \eqref{eq:dense-martingale},
    \[
     \dbE^{\bar{\dbP}}[(\bar{M}^f_{s_j}-\bar{M}^f_{t_j})g]=0.
    \]
    Combining the right continuity of $t\mapsto\bar{M}^f_t$ with the bound \eqref{eq:M-bound},
    we let $j\to\infty$ and obtain, by dominated convergence theorem,
    \[
     \dbE^{\bar{\dbP}}[(\bar{M}^f_s-\bar{M}^f_t)g]=\lim_{j\to\infty}\dbE^{\bar{\dbP}}[(\bar{M}^f_{s_j}-\bar{M}^f_{t_j})g]=0.
    \]
    Hence, $\bar{M}^f$ is a $(\bar{\dbP},\bar\dbF)$-martingale.
    Since the test function $f$ is arbitrary, it holds that $\bar{\dbP}\in\bar\cP_{ad}$ and consequently $\bar{\cP}_{ad}\subset\cP_1(\bar\Omega)$ is closed.

    \emph{Step 4:}
    Let $\bar{\dbP}=(1-r)\bar{\dbP}_1+r \bar{\dbP}_2$ for $\bar{\dbP}_1,\bar{\dbP}_2\in\bar{\cP}_{ad}$ and
    $r\in[0,1]$.
    It is clear that $\bar{\dbP}\in\cP_1(\bar{\Omega})$ and that the initial moment boundedness holds.
    In addition, we check, for any cylindrical function $f$ and bounded $\bar\cF_t$-measurable $g$,
    \begin{align*}
     \dbE^{\bar{\dbP}}[(\bar{M}^f_s-\bar{M}^f_t)g]
     =(1-r)\dbE^{\bar{\dbP}_1}[(\bar{M}^f_s-\bar{M}^f_t)g]+r \dbE^{\bar{\dbP}_2}[(\bar{M}^f_s-\bar{M}^f_t)g]=0,
    \end{align*}
    which implies the martingale property.
    Hence, $\bar{\dbP}\in\bar{\cP}_{ad}$ and thus convexity is also proved.
\end{proof}

\begin{proof}[Proof of Proposition~\ref{prop:Jbar_lsc}]
\emph{Step 1:}
For $(Z,\Lambda)\in\bar{\Omega}$, we write
\[
    F(Z,\Lambda):=\int_{[0,1]\times\bar{\cA}}
       \ell(t,Z_{t-},\bar a)\,\Lambda(\dd t,\dd\bar a),
\]
and thus $\bar J(\bar\dbP)=\dbE^{\bar{\dbP}}[F]$.
For $N\geq 1$, we define the truncation
\[
 \ell_N(t,e,\bar a):=\ell(t,e,\bar a)\wedge N,\quad (t,e,\bar{a})\in[0,1]\times E\times\bar{\cA},
\]
and consequently,
\[
    F_N(Z,\Lambda):=\int_{[0,1]\times\bar{\cA}}
         \ell_N(t,Z_{t-},\bar a)\,\Lambda(\dd t,\dd\bar a),\quad (Z,\Lambda)\in\bar{\Omega}.
\]

\emph{Step 2:}
For $(Z^{(n)},\Lambda^{(n)})\to(Z,\Lambda),\,n\to\infty$ in $\bar\Omega$, we define probability measures
on $[0,1]\times E\times\bar{\cA}$ by
\[
 Q_n(\dd s,\dd e,\dd\bar a)
   :=\Lambda^{(n)}(\dd s,\dd\bar a)\delta_{Z^{(n)}_s}(\dd e),n\geq 1,
 \quad
 Q(\dd s,\dd e,\dd\bar a)
   :=\Lambda(\dd s,\dd\bar a)\delta_{Z_s}(\dd e).
\]
Analogously to the proof of Lemma~\ref{lem:integrated_generator}, we can check that $Q_n\to Q$ in $\cP([0,1]\times E\times\bar{\cA})$.
Note that all $Q_n$ and $Q$ have the Lebesgue time marginal $\dd t$.
Hence, we apply the $p=0$ version of \cite[Lemma A.3]{lacker2015mean} and obtain
\[
    \langle\ell_N,Q_n\rangle\to\langle\ell_N,Q\rangle,\quad n\to\infty,
\]
which implies that $F_N$ is bounded continuous on $\bar{\Omega}$.

\emph{Step 3:}
For each $N$, the weak convergence $\bar{\dbP}^n\to\bar{\dbP}$ implies
\[\liminf_{n\to\infty}\bar{J}(\bar{\dbP}^n)=\liminf_{n\to\infty}\dbE^{\bar{\dbP}^n}[F]\geq\liminf_{n\to\infty}\dbE^{\bar{\dbP}^n}[F_N]\geq\dbE^{\bar{\dbP}}[F_N].\]
We observe that $F_N\uparrow F$ as $N\to\infty$, and thus the monotone convergence theorem implies that
\[
 \bar{J}(\bar\dbP)
    =\dbE^{\bar{\dbP}}[F]=\lim_{N\to\infty}\dbE^{\bar{\dbP}}[F_N]\leq \liminf_{n\to\infty}\bar{J}(\bar{\dbP}^n),
\]
which completes the proof.
\end{proof}

\begin{proof}[Proof of Proposition~\ref{prop:branching_probability_enlarged}]
\emph{(i)}
Let $\bar{a}=\bar{a}^\dbP(Z)=\big(\bar{a}_t=(v^k_t)_{k\in\dbK}\big)_{t\in[0,1]}$ be the characteristic given by Definition~\ref{admissible_branching_canonical}.
We define $\Lambda=\Lambda^\dbP(Z)$ by
\[
 \Lambda(\dd t,\dd\bar a)
     :=\dd t\,\delta_{\bar{a}_t}(\dd\bar a),
\]
and consequently,
\[\iota:Z\mapsto(Z,\Lambda),\quad \bar\dbP:=\iota_\#\dbP.\]
Recall that $v^k_t|_{\{k\notin K_{t-}\}}\equiv0$ and $K_{t-}$ is finite for each $t$, which implies $\bar{a}_t\in\bar{\cA},\,\dd t\otimes\dd\dbP$-a.e..
Additionally, the $I(\dbP)<\infty$ ensures
$\Lambda\in\dbM$, $\dbP$-a.s., and
\[
 \dbE^{\bar\dbP}\norm{\Lambda}_1=I(\dbP)<\infty.
\]
Combined the above with $\dbP\in\cP_1(\Omega)$, we have $\bar{\dbP}\in\cP_1(\bar\Omega)$.

For each $t$, the restriction of $\Lambda$ to $[0,t]$ is clearly $\cF_t$-measurable and satisfies, for each test function $f$,
\[
 \int_{[0,t]\times\bar\cA}\cH^{\bar a}f(Z_s)
                \,\Lambda(\dd s,\dd\bar a)
   =\int_0^t\cH^{\bar a_s}f(Z_s)\,\dd s
 \quad\bar\dbP\text{-a.s..}
\]
Hence, we can check $\bar{\dbP}$ satisfies the martingale problem given by Definition~\ref{branching_admissible_enlarged}, along with all marginal constraints.
Therefore, we have $\bar{\dbP}\in\bar{\cP}_{ad}(\mu,\nu)$, and
\[\dbP=(\pi_Z)_\#\bar{\dbP},\quad J(\dbP)=\bar{J}(\bar{\dbP}),\]
clearly follows.

\emph{(ii) Step 1:}
Recall $\Lambda(\dd t,\dd\bar a)=\dd t\Lambda_t(\dd\bar a)$ and write, for each $k\in\dbK$
\[
 m^k_t:=\int_{\bar\cA}v^k\,\Lambda_t(\dd\bar a),\qquad
 I_t^k:=\1_{\{k\in K_{t-}\}},\qquad r_t^k:=I_t^k m_t^k.
\]
It holds, by closedness and convexity of $\cA$, that $m^k_t,r^k_t\in\cA$, $\dd t\otimes\dd\bar{\dbP}$-a.e., and
\begin{equation}\label{eq:barycentre-bound}
    \dbE^{\bar\dbP}\int_0^1\sum_{k\in\dbK}|r_t^k|\,\dd t
    \leq\dbE^{\bar\dbP}\int_0^1\sum_{k\in\dbK}|m_t^k|\,\dd t
    \leq\dbE^{\bar\dbP}\norm{\Lambda}_1<\infty.
\end{equation}

On the enlarged space $\bar{\Omega}$, we consider the filtration
\[
 \mathbb G:=(\mathcal G_t)_{0\leq t\leq1},\quad
 \mathcal G_t:=\sigma_{\bar{\Omega}}(Z_s:0\leq s\leq t),
\]
along with its predictable sigma-field
\[\mathcal G_{\mathrm{pred}}:=\sigma\Big(\big\{\{0\}\times B:\,B\in\mathcal{G}_0\big\}\cup \big\{(t,s]\times B:\,0\leq t<s\leq 1,B\in\mathcal{G}_t\big\}\Big)\]
on $[0,1]\times\bar\Omega$.
We define $\mathsf Q\in\cP([0,1]\times\bar{\Omega})$ by
\[\dd\mathsf Q=\dd t\otimes\dd\bar{\dbP},\]
and consequently, the projected control
\begin{equation}\label{eq:projection}
 \hat u^k=\hat{u}^k(t,Z,\Lambda)
   :=\dbE^{\mathsf Q}[r^k\mid\mathcal G_{\mathrm{pred}}]
   =I^k\dbE^{\mathsf Q}[m^k\mid\mathcal G_{\mathrm{pred}}],\quad \mathsf{Q}\text{-a.s.}.
\end{equation}
Here we use the $\mathbb G$-predictability of $I^k$.
Note that $\hat u_t^k\in\cA$, $\dd t\otimes\dd\bar{\dbP}$-a.e., and takes zero if $k\notin K_{t-}$.

Now we recall the natural filtration
\[\dbF=(\cF_t)_{t\in[0,1]},\quad\cF_t=\sigma_\Omega(Z_s:0\leq s\leq t)\]
on the canonical space $\Omega$.
We observe that $\mathcal G_{\mathrm{pred}}$ coincides with the pullback of the predictable sigma-field of $\dbF$ on $\Omega$ under
$(t,z,\Lambda)\mapsto(t,z)$.
By \eqref{eq:projection}, we can choose some $\dbF$-predictable $\hat{v}^k$ such that
\[\hat v^k(t,Z)=\hat{u}^k(t,Z,\Lambda).\]
By Tonelli's theorem and property of conditional expectation, we have (recall $\dbP=(\pi_Z)_\#\bar{\dbP}$)
\begin{equation}\label{eq:projected-moment}
 \dbE^{\dbP}\int_0^1\sum_{k\in\dbK}|\hat v_t^k|\,\dd t
 =\dbE^{\bar\dbP}\int_0^1\sum_{k\in\dbK}|\hat u_t^k|\,\dd t
 \leq\dbE^{\bar\dbP}\int_0^1\sum_{k\in\dbK}|r_t^k|\,\dd t
 \leq\dbE^{\bar\dbP}\norm{\Lambda}_1<\infty.
\end{equation}
We obtain an
$\bar\cA$-valued predictable control
$\hat{\bar a}=(\hat v^k)_{k\in\dbK}$, where $\hat v^k_t=0$ if $k\notin K_{t-}$, and
\[I(\dbP)\leq\dbE^{\bar{\dbP}}\norm{\Lambda}_1<\infty.\]

\emph{Step 2:}
For any fixed test function $f=\Phi_{\tilde\varphi}$ such that $\Phi\in\cC_b^2(\R),\tilde{\varphi}\in\cC_b^2(\dbK\times\R^d)$,
we can check, for all $\bar{a}\in\bar{\cA},e\in E$,
\begin{equation}\label{eq:generator-bound}
     |\cH^{\bar a}f(e)|\leq C\|\bar a\|_1.
\end{equation}
for some positive constant $C$ dependent on $f$.
Recall $m^k,r^k,\,k\in\dbK$ and \eqref{eq:barycentre-bound} in Step 1, and write
\[\bar{m}_t=(m^k_t)_{k\in\dbK},\, \bar{r}_t=(r^k_t)_{k\in\dbK}\in\bar{\cA},\quad\dd t\otimes\dd\bar{\dbP}\text{-a.e.}.\]
Utilizing the linearity of $\cH^{\bar{a}}f(e)$ with respect to $\bar{a}$, we have
\begin{equation}\label{eq:relaxed-generator}
 \int_{\bar\cA}\cH^{\bar a}f(Z_{t-})\,\Lambda_t(\dd\bar a)
    =\cH^{\bar m_t}f(Z_{t-})
    =\cH^{\bar r_t}f(Z_{t-}).
\end{equation}
Combining $\mathcal G_{\mathrm{pred}}$-measurability of $Z_{t-}$, the regularity of $f$ and \eqref{eq:barycentre-bound}, we obtain
\begin{equation}\label{eq:generator-projection}
 \dbE^{\mathsf Q}\left[
     \cH^{\bar r_t}f(Z_{t-})\mid\mathcal G_{\mathrm{pred}}\right]
    =\cH^{\widehat{\bar a}_t(Z)}f(Z_{t-})
    \quad\mathsf Q\text{-a.e.}.
\end{equation}

\emph{Step 3:}
It is clear that the process $M^f$ given by Definition~\ref{admissible_branching_canonical} is adapted and integrable by \eqref{eq:projected-moment} and \eqref{eq:generator-bound}.
Consider $0\leq t<s\leq1$ and $\cF_t$-measurable $g\in\cC_b(\Omega)$.
We observe that $\1_{(t,s]}(\tau)g(Z),\,\tau\in[0,1]$ is $\mathbb G$-predictable,
and obtain, by \eqref{eq:generator-projection},
\begin{align*}
 &\dbE^{\bar\dbP}\Big[
     g(Z)\int_t^s\cH^{\bar r_\tau}f(Z_{\tau-})\,\dd \tau\Big]=
 \dbE^{\bar\dbP}\Big[
     g(Z)\int_t^s\cH^{\widehat{\bar a}_\tau(Z)}f(Z_{\tau-})\,\dd\tau \Big].
\end{align*}
Since c\`adl\`ag functions have at most countable discontinuity points,
replacing $Z_t$ with $Z_{t-}$ does not change the value of integrals with respect to time in this proof.
Hence, we have, by \eqref{eq:relaxed-generator} and relaxed martingale problem for $\bar{\dbP}\in\bar{\cP}_{ad}$,
\[
 \dbE^{\dbP}\Big[
 \big(M^f_s-M^f_t \big)
                    g\Big]=\dbE^{\dbP}\Big[
 \Big(f(Z_s)-f(Z_t)
       -\int_t^s\cH^{\hat{\bar a}_\tau}f(Z_\tau)\,\dd \tau \Big)
                    g\Big]=0,
\]
which implies that $M^f$ is an $(\dbF,\dbP)$-martingale.

It is clear that the projection $\pi_Z$ is Lipschitz, and thus
$\dbP=(\pi_Z)_\#\bar{\dbP}\in\cP_1(\Omega)$.
Additionally, all marginal constraints are naturally inherited by $\dbP$.
Hence, we have $\dbP\in\cP_{ad}(\mu,\nu)$.

\emph{Step 4:}
Recall $\bar{m}_t=(m^k_t)_{k\in\dbK},\,\bar{r}_t=(r^k_t)_{k\in\dbK}$ in Step 2, and we observe that
\[\hat{\bar{a}}=\hat{\bar{a}}(t,Z)=\dbE^{\mathsf{Q}}[\bar{r}_t\mid\mathcal{G}_{\mathrm{pred}}].\]
By Assumption~\ref{assum:branching_transport_kernel},
$\ell(t,e,\cdot)$ is convex for all $(t,e)$ and relies only on living particles of $e\in E$.
Hence, we have, by Jensen's inequality and $\mathbb{G}$-predictability of $(Z_{t-})_{t\in[0,1]}$,
\[\ell\big(t,Z_{t-},\hat{\bar{a}}_t(Z)\big)
 \leq\dbE^{\mathsf Q}\big[
       \ell(t,Z_{t-},\bar{r}_t)\mid\mathcal G_{\mathrm{pred}}\big]
 =\dbE^{\mathsf Q}\big[
      \ell(t,Z_{t-},\bar{m}_t)\mid\mathcal G_{\mathrm{pred}}\big],\quad\mathsf{Q}\text{-a.s.}.\]
Here conditional expectations take value in $[0,\infty]$.

Integrating the above over $\dd\mathsf{Q}=\dd t\otimes\dd\bar\dbP$, we obtain
\begin{align*}
 J(\dbP)
 =\,&\dbE^{\bar\dbP}\int_0^1
            \ell\big(t,Z_{t-},\hat{\bar{a}}_t(Z)\big)\,\dd t\\
 \leq\,&\dbE^{\bar\dbP}\int_0^1
             \ell(t,Z_{t-},\bar{m}_t)\,\dd t\\
 \leq\,&\dbE^{\bar\dbP}\int_0^1\!\int_{\bar\cA}
             \ell(t,Z_{t-},\bar{a})
                              \,\Lambda_t(\dd\bar a)\,\dd t
   =\bar J(\bar\dbP),
\end{align*}
which finishes the proof.
\end{proof}

\begin{proof}[Proof of Proposition~\ref{prop:enlarged_pre_compact}]
For simplicity, we write $\dbE_n:=\dbE^{\bar{\dbP}^n},\,n\geq 1$.
Denote by
\[
    B_t:=\sum_{k\in\dbK}\sup_{0\leq u\leq t}\1_{k\in K_u},
    \quad  t\in[0,1].
\]
the counts of all particles ever born on $[0,t]$, and by \eqref{eq:abstract} we have,
(recall $N_0=\# K_0,\bar{a}=(v^k=(\alpha^k,\beta^k,\gamma^k))_{k\in\dbK}$)
\begin{equation}\label{eq:birthfirst}
    \dbE_n B_1\leq \dbE_n N_0+\big(\sum_l lp_l\big)\dbE_n\int_{[0,1]\times\bar{\cA}} \sum_{k\in K_t}\gamma^k\Lambda(\dd t,\dd\bar{a})\leq C,\quad n\geq1,
\end{equation}
for some constant $C\in(0,\infty)$.
Here \eqref{eq:birthfirst} can be obtained analogously to the proof of~\cite[Lemma 3.1]{claisse2024mckean}.

Recall the normalization
\[K_0=\{k_1,k_2,...,k_{N_0}\}\subset\mathscr{K},\quad \bar{\dbP}^n\text{-a.s.},\]
of the initial value.
For $b\in\Z_{>0}$, we write
\[\mathscr{K}_b:=\{k_1,\ldots,k_b\}\subset\mathscr{K},\quad F_b=\bigcup_{j=1}^{b}\Big(\mathscr{K}_b\times\{1,\ldots,b\}^{j-1}\Big)\subset\dbK.\]
We observe, conditioned on $\{B_1\leq b\}$, that all labels of particles ever born lie in $F_b$.
Consequently, we consider, for $b,N\in\Z_{>0}$, the compact set
\[\mathbf{C}(b,N):=\Big\{e=\sum_{k\in K}\delta_{(k,x^k)}:\quad K\subset F_b,\,\abs{x^k}\leq N\Big\}\subset E,\]
and obtain, by \eqref{eq:abstract},
\begin{equation}\label{eq:containment}
 \sup_n\bar\dbP^n\big(Z_t\notin \mathbf{C}(b,N)\text{ for some }t\in[0,1]\big)
 \leq C/b+C/N^q.
\end{equation}
for some constant $C\in(0,\infty)$ independent of $n$.
In particular, $(\bar{\dbP}^n\circ (Z_t)^{-1})_{n\geq 1}$ is tight for all $t\in[0,1]$.

For any test function $f=\Phi_{\tilde\varphi}$ with $\Phi\in \cC_b^2(\R),\tilde\varphi\in \cC_b^2(\dbK\times\R^d)$, we let $Y:=f(Z)$ and consider the semi-martingale decomposition
\[Y_t=Y_0+A^f_t+M^f_t,\quad t\in[0,1],\]
where
\[A^f_t:=\int_0^t\int_{\bar{\cA}}\cH^{\bar{a}}f(Z_u)\,\Lambda_u(\dd\bar{a})\dd u\]
and $M^f$ is a $\bar{\dbP}^n$-martingale.
Applying It\^o's formula for c\`adl\`ag semi-martingales
(cf.~\cite[Chapter I, Theorem 4.57]{jacod1987limit}) to $Y^2$,
we have
\[
\begin{aligned}
    Y_t^2-Y_0^2=\,&2\int_0^t Y_{u-}\,\dd Y_u+\int_0^t\dd\langle Y^c\rangle_u\\
    &\quad +\sum_{0\leq u\leq t}\big(Y_u^2-Y_{u-}^2-2Y_{u-}(Y_u-Y_{u-})\big)\\
    =\,&2\int_0^t Y_{u-}\,\dd Y_u+[Y]_t\\
    =\,&2\int_0^t Y_{u-}\,\dd A^f_u+2\int_0^t Y_{u-}\,\dd M^f_u+[M^f]_t.
\end{aligned}\]
Here we use the continuity and bounded variation of $A^f$.
Since $\Phi^2\in\cC_b^2(\R)$, $(f)^2=(\Phi^2)_{\tilde{\varphi}}$ is also an admissible cylindrical test function as required by Definitions~\ref{admissible_branching_canonical} and \ref{branching_admissible_enlarged}.
Therefore, the process
\[Y_t^2-Y_0^2-\int_0^t{\cal H}^{\bar a}[(f)^2](Z_u)\,\Lambda_u(\dd\bar{a})\dd u,\quad t\in[0,1],\]
is a $\bar{\dbP}^n$-martingale, which implies that
\[[M^f]_t-\int_0^t\Big({\cal H}^{\bar a}[(f)^2](Z_{u-})-2f(Z_{u-}){\cal H}^{\bar a}f(Z_{u-})\Big)\,\Lambda_u(\dd\bar{a})\dd u,\quad t\in[0,1],\]
is also a $\bar{\dbP}^n$-martingale.
Let us write, for all $(e,\bar{a})\in E\times\bar{\cA}$,
\begin{align*}
    \Gamma^{\bar a}f(e)
    :=\,&{\cal H}^{\bar a}[(f)^2](e)-2f(e){\cal H}^{\bar a}f(e)\\
    =\,&\Phi'(\langle\tilde\varphi,e\rangle)^2
       \sum_{k\in K}D\varphi^k(x^k)^\top\alpha^kD\varphi^k(x^k)\\
    &\quad+\sum_{k\in K}\gamma^k\sum_{l\geq0}p_l
                       \Big(f\big(e-\delta_{(k,x^k)}+\sum_{i=1}^l\delta_{(ki,x^k)}\big)-f(e)\Big)^2,
\end{align*}
and the predictable quadratic variation of $M^f$ satisfies
\[\langle M^f\rangle_t=\int_0^t\int_{\bar{\cA}}\Gamma^{\bar a}f(Z_{u-})\,\Lambda_u(\dd\bar{a})\dd u,\quad t\in[0,1].\]
Let us write
\[h_t=h_t(Z,\Lambda)=\int_{\bar{\cA}} \sum_{k\in K_{t-}}|v^k|
    \,\Lambda_t(\dd\bar a),\quad t\in[0,1].\]
We observe that
\begin{equation}\label{eq:characteristics}
 |{\cal H}^{\bar a}f(e)|+\Gamma^{\bar a}f(e)
 \leq C_f \sum_{k\in K}|v^k|,\quad\forall (e,\bar{a})\in E\times\bar{\cA},
\end{equation}
and consequently,
\[
 \dd\mathrm{V}(A^f)_t+\dd\langle M^f\rangle_t
 \leq C_f h_t\dd t.
\]
for some constant $C_f\in(0,\infty)$, whose value is dependent on $f$ only and can change through lines.
Here $\mathrm{V}(\cdot)$ denotes the total variation of a continuous time process.
For $\delta>0$, denote by $\cT^n_\delta$ the collection of all pairs $(\tau,\sigma)$ of $\bar{\dbF}$-stopping times such that
\[0\leq\tau\leq\sigma\leq(\tau+\delta)\wedge1,\quad\bar{\dbP}^n\text{-a.s.}.\]
For all $(\tau,\sigma)\in\cT^n_\delta$ we obtain, by H\"older's inequality and \eqref{eq:abstract},
\begin{equation}\label{eq:aldous}
\begin{aligned}
    \dbE_n|f(Z_\sigma)-f(Z_\tau)|=\,&\dbE_n|Y_\sigma-Y_\tau|\\
    \leq\,& \dbE_n|A^f_\sigma-A^f_\tau|+\dbE_n|M^f_\sigma-M^f_\tau|\\
    \leq\,& \dbE_n[\mathrm{V}(A^f)_\sigma-\mathrm{V}(A^f)_\tau]+(\dbE_n[\langle M^f\rangle_\sigma-\langle M^f\rangle_\tau])^{1/2}\\
    \leq\,& C_f\dbE_n\Big[\int_\tau^\sigma h_t\,\dd t\Big]+C_f\Big(\dbE_n\int_\tau^\sigma h_t\,\dd t\Big)^{1/2}\\
    \leq\,& C_f\left(\delta^{1-1/s}+\delta^{(1-1/s)/2}\right).
\end{aligned}
\end{equation}
Here we use
\[\dbE_n\Big[\int_\tau^\sigma h_t\,\dd t\Big]
\leq \Big(\dbE_n\big(\int_\tau^\sigma h_t\,\dd t\big)^s\Big)^{1/s}
\leq \Big(\dbE_n[\delta^{s-1}\int_\tau^\sigma (h_t)^s\,\dd t] \Big)^{1/s}\leq \delta^{1-1/s}(\dbE_n\norm{\Lambda}_s)^{1/s}.\]

Now we claim that $(\bar{\dbP}^n\circ Z^{-1})_{n\geq 1}$ satisfies the Aldous condition that
\[\lim_{\delta\downarrow0}\sup_{n}\sup_{(\tau,\sigma)\in\cT^n_\delta}\bar{\dbP}^n\big(d_E(Z_\sigma,Z_\tau)\geq\eta\big)=0,\quad\forall\eta>0,\]
and thus weakly tight (cf.~\cite[Theorem 1]{aldous1978stopping}).
In fact, we recall the compact set $\mathbf{C}=\mathbf{C}(b,N)\subset E,\,b,N\in\Z_{>0}$, and define, for each fixed $\eta>0$,
\[\mathbf{C}_\eta:=\big\{(z,z^\prime)\in\mathbf{C}^2:\quad d_E(z,z^\prime)\geq\eta\big\},\]
which is closed in $\mathbf{C}^2$ by continuity of $d_E$ and thus also compact.
Fix some $\varepsilon>0$, and we can find, for each $(z,z^\prime)\in\mathbf{C}_\eta$, an admissible cylindrical test function $f$ such that
\[\abs{f(z)-f(z^\prime)}\geq\varepsilon.\]
Consequently, there exists, by continuity of $f$, some open neighborhood $U$ of $(z,z^\prime)$ such that
\[\abs{f(z^1)-f(z^2)}\geq\frac{\varepsilon}{2},\quad\forall(z^1,z^2)\in U.\]
Note that such open neighborhoods cover $\mathbf{C}_\eta$, and thus we can find, by compactness, a finite collection $\{f_i\}_{i=1}^m$ of cylindrical functions that satisfies, for all $(z,z^\prime)\in\mathbf{C}_\eta$,
\[\abs{f_i(z)-f_i(z^\prime)}\geq\frac{\varepsilon}{2}\]
for some $1\leq i\leq m$.
Hence, we have, by \eqref{eq:containment} and \eqref{eq:aldous},
\[
\begin{aligned}
    \bar{\dbP}^n\big(d_E(Z_\sigma,Z_\tau)\geq\eta\big)\leq\,& \bar{\dbP}^n\big((Z_\sigma,Z_\tau)\notin\mathbf{C}^2\big)+\bar{\dbP}^n\big(\max_{1\leq i\leq m}\abs{f_i(Z_\sigma)-f_i(Z_\tau)}\geq\varepsilon/2\big)\\
    \leq\,&2(C/b+C/N^q)+\frac{2}{\varepsilon}\sum_{i=1}^m C_{f_i}\left(\delta^{1-1/s}+\delta^{(1-1/s)/2}\right).
\end{aligned}\]
Here $C,b,N,m,C_{f_i},\varepsilon$ are independent of $n,\delta,\tau,\sigma$.
Hence, we take supremum over $(\tau,\sigma)\in\cT^n_\delta$ and $n\geq 1$, and obtain
\[\lim_{\delta\downarrow0}\sup_{n}\sup_{(\tau,\sigma)\in\cT^n_\delta}\bar{\dbP}^n\big(d_E(Z_\sigma,Z_\tau)\geq\eta\big)\leq 2(C/b+C/N^q).\]
By letting $b,N\to\infty$, the Aldous condition holds.

On $\dbM$, we define, for each $b,N\in\Z_{>0}$,
\[\bar\cA_{F_b}:=\big\{\bar{a}=(v^k)_{k\in\dbK}:\,v^k|_{k\notin F_b}\equiv 0\big\},\]
and consequently,
\[
 \dbM_{(b,N)}:=\Big\{\Lambda\in\mathbb M:\quad
 \Lambda([0,1]\times\bar\cA_{F_b})=1,\,
 \norm{\Lambda}_s\leq N\Big\}
\]
is a compact subset of $(\dbM,\cW_1)$.
By \eqref{eq:inactive}, \eqref{eq:abstract}, and \eqref{eq:birthfirst}, we have
\[\bar{\dbP}^n(\Lambda\notin\dbM_{(b,N)})\leq \bar{\dbP}^n(B_1> b)+\bar{\dbP}^n(\norm{\Lambda}_s>N)\leq C/b+C/N\]
for some constant $C\in(0,\infty)$.
Hence, we obtain the weak tightness of $(\bar{\dbP}^n\circ\Lambda^{-1})_{n\geq 1}$ by taking supremum over $n$ and letting $b,N\to\infty$.
Consequently, the joint law $(\bar{\dbP}^n)_{n\geq 1}$ are weakly tight (cf.~\cite[Lemma A.2]{lacker2015mean}).
By \eqref{eq:abstract}, we can check that $(\bar{\dbP}^n)_{n\geq 1}$ satisfies the uniform integrability of \cite[Proposition A.1, (2)]{lacker2015mean} and thus relatively compact in $\cP_1(\bar\Omega)$.
Consequently, the proof is complete by closedness of $\bar{\cP}_{ad}$ (recall Proposition~\ref{branching_closedness_enlarged}).
\end{proof}

\subsection{Moment estimates}\label{subsec:moments}
Throughout this subsection, let $r\in(1,p\wedge2]$ be the constant of Assumption~\ref{coercivity_branching_transport_kernel}.
We introduce the auxiliary functions
\begin{equation}\label{eq:spatial-weight}
 N(e):=\langle 1,e\rangle=\# K,\quad w_p(x)=(1+|x|^2)^{p/2},\quad
 \bar{W}_p(e)=\sum_{k\in K}w_p(x^k).
\end{equation}
for all $x\in\R^d,\,e=\sum_{k\in K}\delta_{(k,x^k)}\in E$, and the Lyapunov function
\[V(e):=N^r(e)+\bar{W}_p(e),\quad e\in E.\]
Note that the map $x\mapsto\abs{x}^u$ does not lie in $\cC^2(\R)$ for $u\leq 2$, and thus we naturally extend the definition of $\cH^{\bar{a}}$ by
\begin{equation}\label{generator:extension}
    \cH^{\bar{a}}N^u(e):=\sum_{k\in K}\gamma^k\sum_{l\ge0}p_l
       \big((N(e)+l-1)^u-N(e)^u\big),
       \quad \bar{a}\in\cA^\dbK,\,e\in E,
\end{equation}
for all $u\geq 1$.
For $R>0$, we define the localizing stopping time
\begin{equation}\label{eq:localizing-times}
    \rho_R:=1\wedge\inf\Big\{t\in[0,1]:\quad d(Z_t,0)>R\text{ or }\int_0^t h_s\,\dd s>R \Big\},
\end{equation}
where
\[h_t=h_t(Z,\Lambda):=\int_{\bar{\cA}}\sum_{k\in K_{t-}}|v^k|\,\Lambda_t(\dd\bar{a}).\]

\begin{lem}\label{lem:stopped-gronwall}
Let $U=(U_t)_{t\in[0,1]}$ be a nonnegative c\`adl\`ag semi-martingale such that
\begin{equation}\label{eq:lyapunov-decomposition}
 U_t=U_0+\int_0^t b_s\,\dd s+M_t,\qquad 0\le t\le 1,
\end{equation}
where $M=(M_t)_{t\in[0,1]}$ is a martingale and $b$ is a progressive process such that $\int_0^1|b_s|\,\dd s<\infty$ a.e..
Suppose that
$\dbE U_0<\infty$ and that there exists some constant $c\ge0$ and a nonnegative progressive process $\xi$ such that
\begin{equation}\label{eq:lyapunov-drift}
 b_t\le cU_{t-}+\xi_t
 \quad \dd t\otimes \dd\dbP\text{-a.e.},
 \qquad
 \dbE\int_0^1\xi_t\,\dd t<\infty.
\end{equation}
Then it holds, for each stopping time $\tau$ such that $\tau\le 1$ a.s.,
that
\[
 \dbE\bigl[\exp(-c\tau)U_\tau\bigr]
 \le \dbE U_0+\dbE\int_0^\tau \exp(-cs)\xi_s\,\dd s.
\]
In particular, we have
\[
 \dbE U_\tau
 \le \exp(c)\Big(\dbE U_0+\dbE\int_0^1 \exp(-cs)\xi_s\,\dd s\Big)
 \le \exp(c)\Big(\dbE U_0+\dbE\int_0^1\xi_s\,\dd s\Big).
\]
\end{lem}

\begin{proof}
For all $t\in[0,1]$, we have
\begin{equation}\label{gronwall_by_parts}
    \begin{aligned}
         \exp(-ct)U_t
         =\,&U_0+\int_0^t \exp(-cs)(b_s-cU_{s-})\,\dd s+\int_0^t \exp(-cs)\,\dd M_s\\
         \leq\,&U_0+\int_0^t \exp(-cs)\xi_s\,\dd s+\int_0^t \exp(-cs)\,\dd M_s.
    \end{aligned}
\end{equation}
Utilizing
\[\int_0^t \exp(-cs)\,\dd M_s=\exp(-ct)M_t+c\int_0^t \exp(-cs)M_s\,\dd s,\]
we can check that $\int_0^t \exp(-cs)\,\dd M_s,\,t\in[0,1]$ is a martingale.
Hence, by optional stopping theorem we have
\[\dbE\int_0^\tau \exp(-cs)\,\dd M_s=0,\]
for each stopping time $\tau$ such that $\tau\le 1$ a.s..
Consequently, let $t=\tau$ and take expectation in \eqref{gronwall_by_parts}, and the proof is complete.
\end{proof}

\begin{lem}\label{lem:localization}
Consider a fixed admissible law $\bar{\dbP}\in\bar{\cP}_{ad}(\mu)$ with $p>1$ in the initial constraint and $\mu\in\cM_p(\R^d)$, along with some $1<r\leq p$ such that $\sum_{l}l^r p_l<\infty$.
Throughout this lemma, all computation and argument are fixed on the filtered probability space $(\bar{\Omega},\bar{\dbF},\bar{\dbP})$.
Recall $N(\cdot),w_p(\cdot),\bar{W}_p(\cdot)$ defined by \eqref{eq:spatial-weight} and the extended infinitesimal generator \eqref{generator:extension}.
For each $R>0$, let $\rho_R$ be the stopping time given by \eqref{eq:localizing-times}.
Then for either $U(\cdot)=N^r(\cdot)$ or $U(\cdot)=\bar{W}_p(\cdot)$, the process
\[
 M_t^{U,R}:=U(Z_{t\wedge\rho_R})-U(Z_0)
   -\int_0^{t\wedge\rho_R}\int_{\bar{\cA}} \cH^{\bar{a}}U(Z_{s-})
                           \,\Lambda_s(\dd\bar{a})\,\dd s,\quad t\in[0,1],
\]
is a martingale.
\end{lem}

\begin{proof}
It is clear that $M^{U,R}$ is adapted.
We prove its integrability and martingale property by approximating $U(\cdot)$ as follows.
\emph{Step 1:}
By definition of $\rho_R$, we have (recall $h_t=\int_{\bar{\cA}}\sum_{k\in K_{t-}}|v^k|\,\Lambda_t(\dd\bar{a})$)
\begin{equation}\label{eq:pre-stopping-bounds}
 N(Z_{t-})\leq R,\,
 |X^k_{t-}|\leq R,\quad\text{if }t\leq\rho_R;\quad
 \int_0^{\rho_R}h_t\,\dd t\le R.
\end{equation}
In particular, we observe that $\rho_R\uparrow1$ a.s. as $R\to\infty$, since
\[\sup_{t\in[0,1]}d_E(Z_t,0)=d_\Omega(Z,0)<\infty,\quad \int_0^1 h_t\,\dd t\leq\norm{\Lambda}_1<\infty.\]

\emph{Step 2:}
Let us choose $\chi\in \cC_c^\infty(\R;[0,1])$ such that $\chi|_{[-1,1]}\equiv1$
and $g\in C^\infty(\R)$ such that
\[g\geq 0,\quad g|_{(-\infty,1/4]}=0,\quad g(x)=x^r,\text{ if }x\geq\frac{1}{2}.\]
For $J\in\Z_{>0}$, define
\[
 \Phi_J(\cdot)=\chi(\cdot/J)g(\cdot)\in\cC_b^2(\R)
\]
and consequently, the admissible cylindrical test function
\[f_J^N(\cdot)=\Phi_J(N(\cdot))=\Phi_J(\langle 1,\cdot\rangle).\]
Note that
\begin{equation}\label{eq:mass-approximation}
 0\le f_J^N(e)\le N^r(e),\qquad
 \lim_{J\to\infty}f_J^N(e)=N(e)^r.
\end{equation}
for all $e\in E$.

By definition of $\cH^{\bar{a}}$, it holds, for all $e,\bar{a}$, that
\[
 \cH^{\bar{a}}f_J^N(e)
   =\sum_{k\in K}\gamma^k\sum_{l\ge0}p_l
       \big(\Phi_J(N(e)+l-1)-\Phi_J(N(e))\big).
\]
If $1\le N\le R$, we have
\[
 |\Phi_J(N+l-1)-\Phi_J(N)|
 \le(N+l-1)^r+N^r\le C_R(1+l^r).
\]
The value of the constant $C_R\in(0,\infty)$ here and below can change through lines, while it remains dependent on $R$ only and independent of $J,\bar{a},e,l$.
Since $\sum_l l^rp_l<\infty$, we obtain
\begin{equation}\label{eq:mass-generator-bound}
    |\cH^{\bar{a}}f_J^N(e)|+|\cH^{\bar{a}}N^r(e)|\le C_R\sum_{k\in K}|v^k|\quad\text{if }N(e)\le R,
\end{equation}
and, by dominated convergence theorem on $(\dbN,\mathbf{p}=(p_l))$, that $\cH^{\bar{a}}f_J^N(e)\to \cH^{\bar{a}}N^r(e)$ as $J\to\infty$.

\emph{Step 3:}
Let $\zeta\in C_c^\infty(\mathbb R^d;[0,1])$ such that
$\zeta(x)=1$ if $\abs{x}\leq 1$.
and
\[
 w_{p,J}(x):=\zeta(x/J)w_p(x),\,x\in\R^d;\quad
 \Psi_J(y)=\chi(y/J)y,\,y\in\R;\quad
 f_J^W(e):=\Psi_J\Big(\sum_{k\in K}w_{p,J}(x^k)\Big),\,e\in E.
\]
Then $f_J^W$ is an admissible test function, and we have
\begin{equation}\label{eq:weight-approximation}
 0\le f_J^W(e)\le \bar{W}_p(e),\quad
 \lim_{J\to\infty}f_J^W(e)=\bar{W}_p(e),
\end{equation}
for all $e\in E$.

For each $e\in E$, we can find some $R\geq d_E(e,0)$ and for all $J>R(1+R^2)^{p/2}$ we have
\[w_{p,J}(x^k)=w_p(x^k),\quad w_{p,J}^\prime(x^k)=w_p^\prime(x^k),\quad w_{p,J}''(x^k)=w_p''(x^k),\]
for each $k\in K$, and
\[\Psi_J(\bar{W}_p(e))=\bar{W}_p(e),\quad\Psi_J^\prime(\bar{W}_p(e))=1,\quad\Psi_J''(\bar{W}_p(e))=0.\]
Additionally, denote by $e^{k,l}:=e-\delta_{(k,x^k)}+\sum_{i=1}^l\delta_{(ki,x^k)}$ for $e\in E,\,k\in K,\,l\geq 0$,
and we have
\[
 \bar{W}_p(e^{k,l})=\bar{W}_p(e)+(l-1)w_p(x^k).
\]
Consequently,
\[
 |f_J^W(e^{k,l})-f_J^W(e)|
 \le \bar{W}_p(e^{k,l})+\bar{W}_p(e)\le C_R(1+l).
\]
Since $\sum_l lp_l\leq (\sum_l l^r p_l)^{1/r}<\infty$, we obtain, by dominated convergence theorem, that
\[\lim_{J\to\infty}\sum_l p_l\big(f_J^W(e^{k,l})-f_J^W(e)\big)=\sum_l p_l\big(\bar{W}_p(e^{k,l})-\bar{W}_p(e)\big)\]
for each $e\in E,\,k\in K$.

Combining the above, we have $\cH^{\bar{a}}f_J^W(e)\to \cH^{\bar{a}}\bar{W}_p(e)$ as $J\to\infty$.
Moreover, for each $R\geq 1$ and $e\in E$ such that $d_E(e,0)\leq R$, we observe that
\begin{equation}\label{eq:weight-generator-bound}
 |\cH^{\bar{a}}f_J^W(e)|+|\cH^{\bar{a}}\bar{W}_p(e)|\le C_R \sum_{k\in K}|v^k|,
\end{equation}
for large enough $J$.

\emph{Step 4:}
Fix $R\geq 1$, and denote by $f_J:=f_J^U$ for either $U=N^r$ or $U=\bar{W}_p$.
By Definition~\ref{branching_admissible_enlarged} and optional stopping theorem, the process
\[
 M_t^{J,R}:=f_J(Z_{t\wedge\rho_R})-f_J(Z_0)
   -\int_0^{t\wedge\rho_R}\int\cH^{\bar{a}}f_J(Z_{s-})
                            \,\Lambda_s(\dd\bar{a})\dd s,\quad t\in[0,1].
\]
is a martingale.
Combining \eqref{eq:pre-stopping-bounds}, \eqref{eq:mass-generator-bound}, and \eqref{eq:weight-generator-bound}, we obtain,
for large enough $J$,
\begin{align*}
    \dbE[f_J(Z_{t\wedge\rho_R})]
    =\,&\dbE[f_J(Z_0)]
    +\dbE\int_0^{t\wedge\rho_R}\int\cH^{\bar{a}}f_J(Z_{s-})
                                      \,\Lambda_s(\dd\bar{a})\,\dd s\\
    \leq\,&\dbE[U(Z_0)]+C_R\dbE\int_0^{\rho_R}\int_{\bar{\cA}}\sum_{k\in K_{s-}}|v^k|\,\Lambda_s(\dd\bar{a})\dd s\\
    \leq\,&\dbE[U(Z_0)]+C_R\dbE\int_0^{\rho_R}h_s\dd s\\
    \leq\,&\dbE[U(Z_0)]+C_R.
\end{align*}
Let $J\to\infty$, and by Fatou's lemma we have
\[
    \dbE[U(Z_{t\wedge\rho_R})]\le\dbE[U(Z_0)]+C_R<\infty,
\]
where we use
\[\dbE[N^r(Z_0)]\leq (\dbE[N^p(Z_0)])^{r/p}<\infty,\quad\dbE[\bar{W}_p(Z_0)]\leq C\langle 1+\abs{\cdot}^p,\mu\rangle<\infty\]
to obtain $\dbE[U(Z_0)]<\infty$.
Recall $0\leq f_J\leq U$, and by dominated convergence theorem we have, for each $t\in[0,1]$,
\begin{equation}\label{eq:endpoint-l1}
 f_J(Z_{t\wedge\rho_R})\longrightarrow U(Z_{t\wedge\rho_R})
 \quad\text{in } \mathbb{L}^1(\bar\dbP),\quad J\to\infty.
\end{equation}
Analogously, for generator $\cH^{\bar{a}}$ we apply the dominated convergence theorem again and obtain
\begin{equation}\label{eq:generator-l1}
 \dbE\int_0^{\rho_R}\int_{\bar{\cA}}
   |\cH^{\bar{a}}f_J(Z_{s-})-\cH^{\bar{a}}U(Z_{s-})|
                   \,\Lambda_s(\dd\bar{a})\dd s\to0,
\end{equation}
as $J\to\infty$.
Combining \eqref{eq:endpoint-l1} and \eqref{eq:generator-l1}, we have, for each $t\in[0,1]$
\[
 M_t^{J,R}\longrightarrow M_t^{U,R}\quad\text{in }\mathbb{L}^1(\bar\dbP),
\]
as $J\to\infty$.
Hence, for all $0\leq t\leq s\leq 1$ and bounded
$\bar{\cF}_t$-measurable random variable $\eta$, it holds that
\[
 \dbE\big[(M_s^{U,R}-M_t^{U,R})\eta\big]
   =\lim_{J\to\infty}
      \dbE\big[(M_s^{J,R}-M_t^{J,R})\eta\big]=0,
\]
which implies that $M^{U,R}$ is a martingale and completes the proof.
\end{proof}

\begin{lem}\label{lem:lyapunov}
    Let Assumptions~\ref{assum:branching_transport_kernel} and~\ref{coercivity_branching_transport_kernel} hold, let $\mu\in\cM_p(\R^d)$ and $\bar\dbP\in\bar\cP_{ad}(\mu)$.
    Then there exists a constant $C\in(0,\infty)$, depending only on $p$, $r$, $\mathbf{p}$, $\bar\gamma$ and the constant in Assumption~\ref{coercivity_branching_transport_kernel}, such that, for every stopping time $\tau\leq1$,
    \[\dbE^{\bar\dbP}[V(Z_\tau)]\leq C\Big(\dbE^{\bar\dbP}[V(Z_0)]+1+\bar J(\bar\dbP)\Big),\qquad \dbE^{\bar\dbP}[V(Z_0)]\leq M_p^{r/p}+C\langle1+\abs{\cdot}^p,\mu\rangle.\]
\end{lem}
\begin{proof}
Throughout this proof, we write $\dbE:=\dbE^{\bar\dbP}$, and $C\in(0,\infty)$ denotes a constant depending only on the quantities in the statement, whose value may change from line to line.
We may assume $\bar J(\bar\dbP)<\infty$.

\emph{Step 1:}
By Lemma~\ref{lem:localization}, for all $R\geq1$, the process
\[M^{V,R}_t:=V(Z_{t\wedge\rho_R})-V(Z_0)-\int_0^{t\wedge\rho_R}\!\int_{\bar\cA}\big(\cH^{\bar{a}}N^r(Z_{s-})+\cH^{\bar{a}}\bar{W}_p(Z_{s-})\big)\,\Lambda_s(\dd\bar{a})\dd s,\quad t\in[0,1],\]
is a $\bar{\dbP}$-martingale.
Recall $1<r\leq p\wedge 2$ and $\sum_l l^r p_l<\infty$, and we have
\[
 (n+l-1)^r-n^r-rn^{r-1}(l-1)\leq C|l-1|^r
\]
for all $n\geq1,\,l\geq0$, and consequently, by Assumption~\ref{coercivity_branching_transport_kernel},
\begin{equation}\label{eq:massgenerator}
    \begin{aligned}
         \cH^{\bar a}N^r(e)
         \leq\,& r\kappa_+ N^{r-1}(e)\sum_{k\in K}\gamma^k+C\sum_{k\in K}\gamma^k\\
         \leq\,& C\big(\kappa_+ N^{r-1}(e)\sum_{k\in K}\gamma^k+\sum_{k\in K}(1+|v^k|^p)\big)\\
         \leq\,& C\big(N^r(e)+\ell(t,e,\bar{a})\big).
    \end{aligned}
\end{equation}
By direct computation and Young's inequality, we have, for all $x\in\R^d,\,v=(\alpha,\beta,\gamma)\in\cA$,
\[
 \beta\cdot Dw_p(x)+\tfrac12\trace(\alpha D^2w_p(x))
 \leq C\big(w_p(x)+|\beta|^p+|\alpha|^p\big).
\]
Here the Hessian matrix $D^2w_p$ is bounded for $1<p\leq2$ , while
$|D^2w_p|\leq C w_p^{1-2/p}$ and $|\alpha|^{p/2}\leq C(1+|\alpha|^p)$ are used for $p>2$.
Consequently, we obtain
\begin{equation}\label{eq:spacegenerator}
    {\cH}^{\bar a}\bar{W}_p(e)\leq C\big(\bar{W}_p(e)+\sum_{k\in K}|v^k|^p\big)+\kappa_+ \sum_{k\in K}\gamma^k w_p(x^k)\leq C\big(\bar{W}_p(e)+N(e)+\ell(t,e,\bar{a})\big).
\end{equation}
Under (II) of Assumption~\ref{coercivity_branching_transport_kernel}, the same bounds hold, using $\gamma^k\leq\bar\gamma$ instead.

\emph{Step 2:}
Combining \eqref{eq:massgenerator} and \eqref{eq:spacegenerator}, we have
\[\cH^{\bar{a}}N^r(e)+\cH^{\bar{a}}\bar{W}_p(e)\leq C\big(1+V(e)+\ell(t,e,\bar{a})\big),\]
and thus
\[\int_{\bar{\cA}}\big(\cH^{\bar{a}}N^r(Z_{t-})+\cH^{\bar{a}}\bar{W}_p(Z_{t-})\big)\,\Lambda_t(\dd\bar{a})\leq C\Big(V(Z_{t-})+1+\int_{\bar{\cA}}\ell(t,Z_{t-},\bar{a})\,\Lambda_t(\dd\bar{a})\Big).\]
Applying Lemma~\ref{lem:stopped-gronwall} to $U_t:=V(Z_{t\wedge\rho_R})$, with $c=C$ and $\xi_t:=C\big(1+\int_{\bar\cA}\ell(t,Z_{t-},\bar a)\,\Lambda_t(\dd\bar a)\big)$, we obtain, for any stopping time $\tau\leq1$,
\[\dbE\Big[\exp\big(-C(\tau\wedge\rho_R)\big)V(Z_{\tau\wedge\rho_R})\Big]\leq\dbE[V(Z_0)]+C\big(1+\bar J(\bar\dbP)\big),\]
where $C$ does not depend on $R$.
By Step 1 of the proof of Lemma~\ref{lem:localization}, $\rho_R=1$ for all $R$ large enough, $\bar\dbP$-a.s.
Letting $R\to\infty$, Fatou's lemma yields
\[\dbE[V(Z_\tau)]\leq \exp(C)\Big(\dbE[V(Z_0)]+C\big(1+\bar J(\bar\dbP)\big)\Big).\]
Finally, by (ii) of Definition~\ref{branching_admissible_enlarged} and $\mu_0^{\bar\dbP}=\mu$,
\[\dbE[V(Z_0)]=\dbE[N_0^r]+\langle w_p,\mu\rangle\leq\big(\dbE[N_0^p]\big)^{r/p}+C\langle 1+\abs{\cdot}^p,\mu\rangle\leq M_p^{r/p}+C\langle 1+\abs{\cdot}^p,\mu\rangle,\]
which completes the proof.
\end{proof}

\begin{proof}[Proof of Lemma~\ref{lem:endpoint_moment}]
Let $\dbP\in\cP_{ad}(\mu)$ with $J(\dbP)<\infty$ (otherwise there is nothing to prove), and let $\bar\dbP\in\bar\cP_{ad}(\mu)$ be given by (i) of Proposition~\ref{prop:branching_probability_enlarged}, so that $(\pi_Z)_\#\bar\dbP=\dbP$ and $\bar J(\bar\dbP)=J(\dbP)$.
Since $1+\abs{x}^p\leq 2w_p(x)$, Lemma~\ref{lem:lyapunov} with $\tau=t$ yields
\[\langle 1+\abs{\cdot}^p,\mu^\dbP_t\rangle\leq 2\dbE^{\bar\dbP}[\bar W_p(Z_t)]\leq 2\dbE^{\bar\dbP}[V(Z_t)]\leq C\big(M_p^{r/p}+\langle1+\abs{\cdot}^p,\mu\rangle+1+J(\dbP)\big),\]
for all $t\in[0,1]$, which proves the claim.
\end{proof}

\begin{lem}\label{lem:uniform_estimates}
    Let Assumptions~\ref{assum:branching_transport_kernel} and~\ref{coercivity_branching_transport_kernel} hold.
    Let $(\mu^n)_{n\geq1}$ converge in $\cM_p(\R^d)$, and let $\bar\dbP^n\in\bar\cP_{ad}(\mu^n)$, $n\geq1$, satisfy~\eqref{eq:inactive} and $\sup_n\bar J(\bar\dbP^n)<\infty$.
    Set $q_*:=\frac{pr}{p+r-1}\in(1,p\wedge r)$.
    Then
    \[\sup_n\dbE^{\bar\dbP^n}\norm{\Lambda}_{q_*}<\infty,\qquad\sup_n\dbE^{\bar\dbP^n}\Big[\sup_{t\in[0,1]}d_E(Z_t,0)^q\Big]<\infty,\quad\forall q\in(1,q_*).\]
    In particular, $(\bar\dbP^n)_{n\geq1}$ is relatively compact in $(\bar\cP_{ad},\cW_1)$.
\end{lem}
\begin{proof}
We write $\dbE_n:=\dbE^{\bar{\dbP}^n}$, and $C\in(0,\infty)$ denotes a constant independent of $n$, whose value may change from line to line.
Since $\mu^n$ converges in $\cM_p(\R^d)$, we have $\sup_n\langle 1+\abs{\cdot}^p,\mu^n\rangle<\infty$.
Hence, Lemma~\ref{lem:lyapunov} yields
\begin{equation}\label{eq:uniform_V}
    \sup_n\sup_{\tau}\dbE_n[V(Z_\tau)]\leq C,
\end{equation}
where the supremum is taken over all stopping times $\tau\leq 1$.

\emph{Step 1:}
Now we consider
\[d_E(e,0)=\sum_{k\in K}(1+|x^k|)\leq CN(e)^{1-1/p}\bar{W}_p(e)^{1/p},\quad\forall e\in E.\]
Let
\[q_*:=\frac{pr}{p+r-1}\in(1,p\wedge r)\]
such that
\[\frac{1}{q_*}=\frac{1}{p}+\frac{1-1/p}{r},\]
and we have, by Young's inequality,
\[d_E(e,0)^{q_*}\leq CV(e).\]
Hence, by~\eqref{eq:uniform_V}, it holds for all stopping times $\tau\leq 1$ that
\[\dbE_n [d_E(Z_\tau,0)^{q_*}]\leq C.\]
For each $y\in(0,\infty)$, we take $\tau=1\wedge\inf\{t:d_E(Z_t,0)\geq y\}$ and obtain
\[\bar{\dbP}^n\Big(\sup_{t\in[0,1]}d_E(Z_t,0)> y\Big)\leq y^{-q_*}\dbE_n [d_E(Z_\tau,0)^{q_*}]\leq Cy^{-q_*}.\]
Consequently, we have, for $1<q<q_*$,
\[\dbE_n\Big[\sup_{t\in[0,1]}d_E(Z_t,0)^q\Big]\leq C\big(1+\int_1^\infty y^{q-q_*-1}\,\dd y\big)\leq C.\]

\emph{Step 2:}
By~\eqref{eq:inactive}, we have $\norm{\bar a}_1=\sum_{k\in K_{t-}}\abs{v^k}$ for $\Lambda_t$-a.e.\ $\bar a$, $\dd t\otimes\dd\bar\dbP^n$-a.e.
Hence, by H\"older's inequality (first over $K_{t-}$, then by Jensen's inequality with respect to $\Lambda_t$ as $q_*/p<1$, and finally over $\dd t\otimes\dd\bar\dbP^n$), we have
\begin{align*}
 \dbE_n\norm{\Lambda}_{q_*}
 =\,&\dbE_n\int_0^1\!\int_{\bar\cA}\Big(\sum_{k\in K_{t-}}|v^k|\Big)^{q_*}\,\Lambda_t(\dd\bar a)\dd t
 \leq\dbE_n\int_0^1 N_{t-}^{\frac{(p-1)q_*}{p}}\Big(\int_{\bar\cA}\sum_{k\in K_{t-}}|v^k|^p\,\Lambda_t(\dd\bar a)\Big)^{\frac{q_*}{p}}\,\dd t\\
 \leq\,&\Big(\dbE_n\int_0^1N_{t-}^r\,\dd t\Big)^{\frac{p-1}{p+r-1}}
       \Big(\dbE_n\int_0^1\!\int_{\bar\cA} \sum_{k\in K_{t-}}|v^k|^p\,\Lambda_t(\dd\bar a)\dd t\Big)^{\frac{r}{p+r-1}}\leq C.
\end{align*}
Here, in the last step, we use $\dbE_n N_t^r\leq\dbE_n V(Z_t)\leq C$ by~\eqref{eq:uniform_V}, together with Assumption~\ref{coercivity_branching_transport_kernel} and $\sup_{n}\bar{J}(\bar\dbP^n)<\infty$.

\emph{Step 3:}
Since $\sum_l lp_l\leq(\sum_l l^rp_l)^{1/r}<\infty$, Steps 1 and 2 show that the conditions of Proposition~\ref{prop:enlarged_pre_compact} are satisfied with $s=q_*$ and any $q\in(1,q_*)$, which concludes the proof.
\end{proof}

\subsection{Proof of Proposition~\ref{prop:branching_regularity}}\label{subsec:proof_regularity}
\paragraph{Convexity.}
Consider $\mu^1,\mu^2,\nu^1,\nu^2\in\cM_p(\R^d)$ such that $C_D(\mu^1,\nu^1),C_D(\mu^2,\nu^2)<\infty$.
For all $\varepsilon>0$, there exists some $\dbP^1\in\cP_{ad}(\mu^1,\nu^1),\dbP^2\in\cP_{ad}(\mu^2,\nu^2)$ such that
\[J(\dbP^1)\leq C_D(\mu^1,\nu^1)+\varepsilon,\quad J(\dbP^2)\leq C_D(\mu^2,\nu^2)+\varepsilon.\]
We find, by Proposition~\ref{prop:branching_probability_enlarged},
\[\bar{\dbP}^1\in\bar{\cP}_{ad}(\mu^1,\nu^1),\quad\bar{\dbP}^2\in\bar{\cP}_{ad}(\mu^2,\nu^2)\]
such that
\[(\pi_Z)_\#\bar{\dbP}^1=\dbP^1,\,\bar{J}(\bar{\dbP}^1)=J(\dbP^1);\quad(\pi_Z)_\#\bar{\dbP}^2=\dbP^2,\,\bar{J}(\bar{\dbP}^2)=J(\dbP^2).\]
For each $\theta\in[0,1]$, let
\[\bar{\dbP}:=(1-\theta)\bar{\dbP}^1+\theta\bar{\dbP}^2\in\bar{\cP}_{ad}\big((1-\theta)\mu^1+\theta\mu^2,(1-\theta)\nu^1+\theta\nu^2\big),\]
and consequently,
\[\dbP=(\pi_Z)_\#\bar{\dbP}\in\cP_{ad}\big((1-\theta)\mu^1+\theta\mu^2,(1-\theta)\nu^1+\theta\nu^2\big).\]
We have
\[J(\dbP)\leq\bar{J}(\bar{\dbP})=(1-\theta) \bar{J}(\bar{\dbP}^1)+\theta \bar{J}(\bar{\dbP}^2)=(1-\theta)J(\dbP^1)+\theta J(\dbP^2).\]
Hence, it holds by definition that
\[C_D\big((1-\theta)\mu^1+\theta\mu^2,(1-\theta)\nu^1+\theta\nu^2\big)\leq J(\dbP)\leq (1-\theta)C_D(\mu^1,\nu^1)+\theta C_D(\mu^2,\nu^2)+\varepsilon.\]
Letting $\varepsilon\to0$, we prove convexity of $C_D$.

\paragraph{Lower semi-continuity.}
For $(\mu^n,\nu^n)\to (\mu,\nu)$ in $\cM_p(\R^d)\times\cM_p(\R^d)$, we may assume that $\liminf_nC_D(\mu^n,\nu^n)<\infty$, and, passing to a subsequence realizing the $\liminf$, that
\[\sup_{n\geq 1}C_D(\mu^n,\nu^n)<\infty,\quad\lim_{n\to\infty}C_D(\mu^n,\nu^n)=\liminf_{n\to\infty}C_D(\mu^n,\nu^n).\]
There exists a sequence $(\dbP^n)_{n\geq 1}$ such that
\[\dbP^n\in\cP_{ad}(\mu^n,\nu^n),\quad 0\leq J(\dbP^n)-C_D(\mu^n,\nu^n)\to0,\]
which implies
\[\liminf_{n\to\infty}C_D(\mu^n,\nu^n)=\liminf_{n\to\infty}J(\dbP^n).\]
By (i) of Proposition~\ref{prop:branching_probability_enlarged}, we can find $\bar{\dbP}^n\in\bar\cP_{ad}(\mu^n,\nu^n)$ such that $\bar{J}(\bar{\dbP}^n)=J(\dbP^n)$, $n\geq1$, which satisfy~\eqref{eq:inactive} by construction.
By Lemma~\ref{lem:uniform_estimates}, $(\bar\dbP^n)_{n\geq1}$ admits a subsequence converging in $\cW_1$ to some $\bar\dbP\in\bar\cP_{ad}$.
Without loss of generality, we assume $\lim_{n\to\infty}\cW_1(\bar{\dbP}^n,\bar{\dbP})=0$.
For each $\varphi\in\cC_b(\R^d)$, we can check
\[\langle\varphi,\mu_0^{\bar{\dbP}}\rangle=\dbE^{\bar{\dbP}}\big[\langle\varphi,Z_0\rangle\big]=\lim_{n\to\infty}\dbE^{\bar{\dbP}^n}\big[\langle\varphi,Z_0\rangle\big]=\lim_{n\to\infty}\langle\varphi,\mu^n\rangle=\langle\varphi,\mu\rangle,\]
which implies $\mu_0^{\bar{\dbP}}=\mu$.
Similarly, we have $\mu_1^{\bar{\dbP}}=\nu$, and hence $\bar{\dbP}\in\bar{\cP}_{ad}(\mu,\nu)$.
By lower semi-continuity of $\bar{J}$, we have
\[\bar{J}(\bar{\dbP})\leq \liminf_{n\to\infty}\bar{J}(\bar{\dbP}^n)=\liminf_{n\to\infty}J(\dbP^n)=\liminf_{n\to\infty}C_D(\mu^n,\nu^n).\]
Consequently, we can find, by (ii) of Proposition~\ref{prop:branching_probability_enlarged}, some $\dbP\in\cP_{ad}(\mu,\nu)$ such that $J(\dbP)\leq\bar{J}(\bar{\dbP})$, and obtain
\[C_D(\mu,\nu)\leq J(\dbP)\leq\liminf_{n\to\infty}C_D(\mu^n,\nu^n).\]
Hence, we prove the lower semi-continuity of $C_D$.

Combining the above two parts, we complete the proof of Proposition~\ref{prop:branching_regularity}.

\subsection{Proof of Theorem~\ref{thm:branching_duality}}\label{subsec:proof_duality}
\paragraph{Proof of (i).}
For each fixed $\mu\in\cM_p(\R^d)$, we show that $C_D(\mu,\cdot)= V_D(\mu,\cdot)$ on $\cM_p(\R^d)$.
If $C_D(\mu,\cdot)\equiv\infty$, then $J(\dbP)=\infty$ for all $\dbP\in\cP_{ad}(\mu)$ and by \eqref{eq:branching_duality} we have
\[C_D(\mu,\cdot)=V_D(\mu,\cdot)\equiv\infty.\]
On the other hand, if $C_D(\mu,\cdot)$ is not always infinite we extend it to a proper convex function on $\tilde{\cM}_p(\R^d)$ (recall \eqref{eq:signed_p_order}) by setting $C_D(\mu,\cdot)\equiv\infty$ on $\tilde{\cM}_p(\R^d)\setminus\cM_p(\R^d)$.
Let us check that $F(\cdot):=C_D(\mu,\cdot)$ is lower semi-continuous on $(\tilde{\cM}_p(\R^d),\cT_{\cC_p})$.
For $c\in\R$, the sublevel set $S_c:=\{\eta:\,F(\eta)\leq c\}$ is contained, by Lemma~\ref{lem:endpoint_moment}, in
\[B_c:=\big\{\eta\in\cM_p(\R^d):\,\langle 1+\abs{\cdot}^p,\eta\rangle\leq C(1+c)\big\},\]
which is $\cT_{\cC_p}$-closed.
Since $f\in\cC_p(\R^d)$ if and only if $f/(1+\abs{\cdot}^p)\in\cC_b(\R^d)$, the map $\eta\mapsto(1+\abs{\cdot}^p)\eta$ identifies $(B_c,\cT_{\cC_p})$ with a set of finite measures of bounded mass endowed with the weak topology, which is metrizable.
Hence, the $\cT_{\cC_p}$-closure of $S_c$ is contained in $B_c$ and coincides with its sequential closure, which equals $S_c$ by Proposition~\ref{prop:branching_regularity}.
Therefore, $F$ is a proper, convex and lower semi-continuous function on $\tilde{\cM}_p(\R^d)$, and we can apply the Fenchel--Moreau theorem \cite[Theorem 2.2.15]{MR997938}, obtaining
\begin{equation}\label{eq:dual_fenchel}
    \begin{aligned}
    C_D(\mu,\cdot)=\,&\sup_{\varphi\in\cC_p(\R^d)}\Big\{\langle \varphi,\cdot\rangle-\sup_{\eta\in\tilde\cM_p(\R^d)}\big(\langle\varphi,\eta\rangle-C_D(\mu,\eta)\big)\Big\}\\
    =\,&\sup_{\varphi\in\cC_p(\R^d)}\Big\{\langle -\varphi,\cdot\rangle-\sup_{\eta\in\tilde\cM_p(\R^d)}\big(\langle-\varphi,\eta\rangle-C_D(\mu,\eta)\big)\Big\}\\
    =\,&\sup_{\varphi\in\cC_p(\R^d)}\Big\{ \inf_{\eta\in\tilde\cM_p(\R^d)}\big(\langle\varphi,\eta\rangle+C_D(\mu,\eta)\big)-\langle\varphi,\cdot\rangle\Big\}\\
    =\,&\sup_{\varphi\in\cC_p(\R^d)}\bigg\{ \inf_{\substack{\nu\in\cM_p(\R^d)\\\\ \dbP\in\cP_{ad}(\mu,\nu),\,J(\dbP)<\infty}}\big(J(\dbP)+\langle\varphi,\mu^\dbP_1\rangle\big)-\langle\varphi,\cdot\rangle\bigg\}\\
    =\,&\sup_{\varphi\in\cC_p(\R^d)}\Big\{ \inf_{\dbP\in\cP_{ad}(\mu),\,J(\dbP)<\infty}\big(J(\dbP)+\langle\varphi,\mu^\dbP_1\rangle\big)-\langle\varphi,\cdot\rangle\Big\},
\end{aligned}
\end{equation}
where we use Lemma~\ref{lem:endpoint_moment} in the last line.
Hence, $C_D(\mu,\cdot)=V_D(\mu,\cdot)$ on $\cM_p(\R^d)$.

\paragraph{Proof of (ii).}
Let $\mu,\nu\in\cM_p(\R^d)$ with $C_D(\mu,\nu)<\infty$, and consider a sequence $(\dbP^n)_{n\geq 1}\subset\cP_{ad}(\mu,\nu)$ such that $J(\dbP^n)\downarrow C_D(\mu,\nu)$.
We choose the lifted sequence $(\bar\dbP^n)_{n\geq 1}\subset\bar\cP_{ad}(\mu,\nu)$ by (i) of Proposition~\ref{prop:branching_probability_enlarged}, which satisfies~\eqref{eq:inactive}.
By Lemma~\ref{lem:uniform_estimates} (with $\mu^n\equiv\mu$), up to a subsequence, $\bar{\dbP}^n\to\bar{\dbP}$ in $\cW_1$ for some $\bar\dbP\in\bar\cP_{ad}$, and, as in the proof of Proposition~\ref{prop:branching_regularity}, $\bar\dbP\in\bar\cP_{ad}(\mu,\nu)$.
Let $\dbP\in\cP_{ad}(\mu,\nu)$ be given by (ii) of Proposition~\ref{prop:branching_probability_enlarged}.
By Proposition~\ref{prop:Jbar_lsc}, we have
\[J(\dbP)\leq \bar{J}(\bar{\dbP})\leq\liminf_{n\to\infty}\bar{J}(\bar{\dbP}^n)=\liminf_{n\to\infty}J(\dbP^n)=C_D(\mu,\nu),\]
which implies $J(\dbP)=C_D(\mu,\nu)$.

\subsection{Proof of Theorem~\ref{thm:dual_attainment} and Corollary~\ref{cor:primal_dual}}\label{subsec:proof_attainment}
The proof follows the strategy of~\cite{beiglbock2025fundamental}, adapted to the present setting.
Throughout this subsection, we fix $\mu,\nu$ as in Theorem~\ref{thm:dual_attainment}, and write $F(\cdot):=C_D(\mu,\cdot)$ on $\cM_p(\R^d)$, so that $F(\nu)<\infty$.
By~\eqref{eq:dual_cost_extended}, we have, for all $\varphi\in\dbL^1(\nu)$ (recall Remark~\ref{rem:pointwise_L1}),
\begin{equation}\label{eq:dual_competing}
    D_\nu(\varphi)=\inf_{\eta\in\cM_p(\R^d),\,\langle\abs{\varphi},\eta\rangle<\infty}\big\{F(\eta)+\langle\varphi,\eta-\nu\rangle\big\}.
\end{equation}
Taking $\eta=\nu$ shows $D_\nu(\varphi)\leq F(\nu)$ for all $\varphi\in\dbL^1(\nu)$, while $\sup_{\varphi\in\cC_p(\R^d)}D_\nu(\varphi)=F(\nu)$ by Theorem~\ref{thm:branching_duality}.
Hence, it suffices to construct $\varphi^*\in\dbL^1(\nu)$ such that
\begin{equation}\label{eq:subgradient}
    F(\eta)\geq F(\nu)-\langle\varphi^*,\eta-\nu\rangle,\quad\forall\eta\in\cM_p(\R^d)\text{ with }\langle\abs{\varphi^*},\eta\rangle<\infty.
\end{equation}
Throughout, $m:=\mu(\R^d)>0$, and $M_p\geq(1+m)^p$ by~\eqref{eq:Mp_bound}.
Recall that $\sum_l lp_l\leq(\sum_l l^rp_l)^{1/r}<\infty$ under Assumption~\ref{coercivity_branching_transport_kernel}, so that $\kappa\in[-1,\infty)$.

\paragraph{Step 0: mass balance and an explicit transport plan.}
\begin{lem}\label{lem:mass_balance}
    Suppose $\sum_l lp_l<\infty$, and let $\dbP\in\cP_{ad}$.
    Then, for all $t\in[0,1]$,
    \[\mu^\dbP_t(\R^d)=\dbE^\dbP[N_t]=\dbE^\dbP[N_0]+\kappa\,\dbE^\dbP\int_0^t\sum_{k\in K_{u-}}\gamma^k_u\,\dd u.\]
    In particular, if $\kappa=0$, then $\mu^\dbP_t(\R^d)=\mu^\dbP_0(\R^d)$ for all $t\in[0,1]$.
    If moreover $\bar\gamma<\infty$, then $\mu^\dbP_1(\R^d)$ lies in the closed interval with endpoints $\mu^\dbP_0(\R^d)$ and $\mu^\dbP_0(\R^d)\exp(\kappa\bar\gamma)$.
    If $\kappa\neq0$, the second endpoint is attained only if $\sum_{k\in K_{t-}}\gamma^k_t=\bar\gamma N_{t-}$, $\dd t\otimes\dd\dbP$-a.e.
\end{lem}
\begin{proof}
Let $\psi\in\cC^2(\R)$ be nondecreasing and bounded, with $\psi''$ bounded, $\psi(y)=y$ for $\abs{y}\leq1$, $0\leq\psi'\leq1$, and $\psi$ concave on $[0,\infty)$.
For $J\geq1$, set $\Phi_J(y):=J\psi(y/J)$, so that $\Phi_J\in\cC_b^2(\R)$ and $\Phi_J$ is $1$-Lipschitz, and $\Phi_J(n)=n$ for $0\leq n\leq J$.
Moreover, for $n\in\dbN$, $J\mapsto\Phi_J(n)$ is nondecreasing, since $y\mapsto\psi(y)/y$ is nonincreasing on $(0,\infty)$, and hence $\Phi_J(n)\uparrow n$ as $J\to\infty$.
Apply Definition~\ref{admissible_branching_canonical} to $f_J:=\Phi_J(\langle1,\cdot\rangle)$, \ie, $\tilde\varphi\equiv1$.
The diffusion terms of $\cH^{\bar a}f_J$ vanish, since $D\tilde\varphi=0$, and
\[\cH^{\bar a}f_J(e)=\sum_{k\in K}\gamma^k\sum_{l\in\dbN}p_l\big(\Phi_J(N(e)+l-1)-\Phi_J(N(e))\big),\qquad\abs{\cH^{\bar a}f_J(e)}\leq(\kappa+2)\sum_{k\in K}\gamma^k,\]
where we use $\sum_lp_l\abs{l-1}\leq\kappa+2$.
Moreover, $\cH^{\bar a}f_J(e)\to\kappa\sum_{k\in K}\gamma^k$ as $J\to\infty$ for every $(e,\bar a)$.
Since $\dbE^\dbP\int_0^1\sum_{k\in K_{u-}}\gamma^k_u\,\dd u\leq I(\dbP)<\infty$, the martingale property, monotone convergence on the left-hand side and dominated convergence on the right-hand side yield
\[\dbE^\dbP[N_t]=\lim_{J\to\infty}\dbE^\dbP[f_J(Z_t)]=\lim_{J\to\infty}\Big(\dbE^\dbP[f_J(Z_0)]+\dbE^\dbP\int_0^t\cH^{\bar a_u}f_J(Z_u)\,\dd u\Big)=\dbE^\dbP[N_0]+\kappa\,\dbE^\dbP\int_0^t\sum_{k\in K_{u-}}\gamma^k_u\,\dd u.\]
Finally, $\mu^\dbP_t(\R^d)=\dbE^\dbP[N_t]$ follows from~\eqref{eq:branching_environment} by monotone convergence.

Now let $\bar\gamma<\infty$ and $n(t):=\dbE^\dbP[N_t]$, and write $g(t):=\dbE^\dbP\big[\sum_{k\in K_{t-}}\gamma^k_t\big]$, so that $n'=\kappa g$ a.e.
Since $0\leq\gamma^k\leq\bar\gamma$ and $\dbE^\dbP[N_{t-}]=n(t)$ for a.e.\ $t$, we have $0\leq g\leq\bar\gamma n$ a.e.
If $\kappa>0$, this gives $0\leq n'\leq\kappa\bar\gamma n$, hence $n(0)\leq n(1)\leq n(0)\exp(\kappa\bar\gamma)$ by Gronwall's lemma.
If $\kappa<0$, it gives $\kappa\bar\gamma n\leq n'\leq0$, hence $n(0)\exp(\kappa\bar\gamma)\leq n(1)\leq n(0)$.
In both cases, $n(1)=n(0)\exp(\kappa\bar\gamma)$ forces $g=\bar\gamma n$ a.e.
Since $\bar\gamma N_{t-}-\sum_{k\in K_{t-}}\gamma^k_t\geq0$, this is the last claim.
\end{proof}

\begin{lem}\label{lem:reachable}
    Let (i) of Assumption~\ref{assum:additive} hold, and suppose $\sum_l lp_l<\infty$.
    Let $\mu\in\cM_p(\R^d)\setminus\{0\}$ with $m=\mu(\R^d)$ and $M_p\geq(1+m)^p$.
    Let $s\in[0,\bar\gamma]\cap\R$ and $\eta\in\cM_p(\R^d)$ with $\eta(\R^d)=m\exp(\kappa s)$.
    Then
    \[C_D(\mu,\eta)\leq 2^pC_s\,\exp(\kappa_+s)\Big(m+\langle\abs{\cdot}^p,\mu\rangle+\exp(-\kappa s)\langle\abs{\cdot}^p,\eta\rangle\Big),\]
    where $C_s$ is the constant of (i) of Assumption~\ref{assum:additive}.
\end{lem}
\begin{proof}
Let $\hat\eta:=\eta/\eta(\R^d)$ and $\pi:=(\mu/m)\otimes\hat\eta\in\cP(\R^d\times\R^d)$.
We construct a branching diffusion in which every particle moves along a straight line from its initial position to a randomly chosen destination and branches at the constant rate $s$.
Let $N_0$ take values in $\{\lfloor m\rfloor,\lceil m\rceil\}$ with $\dbE[N_0]=m$, so that $\dbE[N_0^p]\leq(1+m)^p\leq M_p$.
Conditionally on $N_0$, let $(x_i,y_i)_{1\leq i\leq N_0}$ be i.i.d.\ with law $\pi$.
The initial particle $k_i$ starts at $x_i$, and every particle descending from $k_i$ moves along the path
\[t\mapsto x_i+t(y_i-x_i),\]
dies at rate $s$ and is replaced by $l$ offspring with probability $p_l$, independently of everything else.
Since $\sum_l lp_l<\infty$, the population descending from $k_i$ is a non-explosive continuous-time Galton--Watson process $(N^{(i)}_t)_{t\in[0,1]}$, independent of $(x_j,y_j)_{j\leq N_0}$ given $N_0$, with $\dbE[N^{(i)}_t]=\exp(\kappa st)$; this is the classical mean of a Galton--Watson process with branching rate $s$ (cf.~\cite[Chapter III]{athreya2012branching}), and it also follows from Lemma~\ref{lem:mass_balance}, which yields $\frac{\dd}{\dd t}\dbE[N^{(i)}_t]=\kappa s\,\dbE[N^{(i)}_t]$.
Denote by $\dbP$ the law of the resulting process $Z$.

\emph{Admissibility.}
For $k\in\dbK$, let $r(k)$ denote the unique $k_i\in K_0$ with $k_i\preceq k$, when it exists.
Set
\[v^k_t:=\Big(0,\ \frac{X^k_{t-}-X^{r(k)}_0}{t},\ s\Big)\quad\text{if }t>0,\ k\in K_{t-},\qquad v^k_t:=0\ \text{otherwise}.\]
This is an $\dbF$-predictable functional of the path, and, under $\dbP$, $v^k_t=(0,y_i-x_i,s)\in\cA$ for $k\in K_{t-}$ with $r(k)=k_i$, by (i) of Assumption~\ref{assum:additive}.
Between branching times, each particle moves along a $\cC^1$ path with velocity $y_i-x_i$, and each living particle branches with intensity $s$; hence, the processes $M^{\Phi_{\tilde\varphi}}$ of~\eqref{branching_martingale_problem} are martingales (cf.~\cite{claisse2024mckean}).
Since the expected number of particles ever born from each root is at most $1+s(\kappa+1)\exp(\kappa_+s)$ and is independent of $(x_i,y_i)$, we have $\dbE^\dbP[\sup_td_E(Z_t,0)]<\infty$ and $I(\dbP)<\infty$.
Hence $\dbP\in\cP_{ad}$.

\emph{Marginals and cost.}
For every nonnegative measurable $h$, we have $\sum_{k\in K_t}h(X^k_t)=\sum_{i=1}^{N_0}N^{(i)}_t\,h\big(x_i+t(y_i-x_i)\big)$, and thus
\[\dbE^\dbP\Big[\sum_{k\in K_t}h(X^k_t)\Big]=m\exp(\kappa st)\int h\big(x+t(y-x)\big)\,\pi(\dd x,\dd y).\]
With $t=0$ and $t=1$, we obtain $\mu^\dbP_0=\mu$ and $\mu^\dbP_1=m\exp(\kappa s)\hat\eta=\eta$, so that $\dbP\in\cP_{ad}(\mu,\eta)$.
By (i) of Assumption~\ref{assum:additive}, together with $\abs{x+t(y-x)}^p\leq\abs{x}^p+\abs{y}^p$ and $\abs{y-x}^p\leq2^{p-1}(\abs{x}^p+\abs{y}^p)$, we have
\[L\big(t,x+t(y-x),0,y-x,s\big)\leq 2^pC_s\big(1+\abs{x}^p+\abs{y}^p\big).\]
Applying the identity above with $h=L(t,\cdot,0,y-x,s)$, which is legitimate since the velocity is a function of $(x_i,y_i)$, we obtain
\[C_D(\mu,\eta)\leq J(\dbP)\leq 2^pC_s\exp(\kappa_+s)\,m\int\big(1+\abs{x}^p+\abs{y}^p\big)\,\pi(\dd x,\dd y),\]
which is the claim, since $m\langle\abs{\cdot}^p,\hat\eta\rangle=\exp(-\kappa s)\langle\abs{\cdot}^p,\eta\rangle$.
\end{proof}

We also fix $s_0\in[0,\bar\gamma]\cap\R$ such that $\nu(\R^d)=m\exp(\kappa s_0)$.
If $\kappa\neq0$, we take $s_0:=\kappa^{-1}\log(\nu(\R^d)/m)$, which lies in the \emph{open} interval $(0,\bar\gamma)$ by~\eqref{eq:mass_strict}.
If $\kappa=0$, then $\nu(\R^d)=m$ by Lemma~\ref{lem:mass_balance}, since $\cP_{ad}(\mu,\nu)\neq\emptyset$, and we take $s_0:=0$.

\paragraph{Step 1: an $\dbL^1(\nu)$-bounded maximizing sequence.}
\begin{prop}\label{prop:L1_uniform}
    There exists a sequence $(\varphi_n)_{n\geq 1}\subset\cC_p(\R^d)$ such that
    \[\sup_{n\geq 1}\norm{\varphi_n}_{\dbL^1(\nu)}<\infty,\quad \lim_{n\to\infty}D_\nu(\varphi_n)=F(\nu).\]
\end{prop}
\begin{proof}
Let $(\varphi_n)_{n\geq1}\subset\cC_p(\R^d)$ be a maximizing sequence such that $D_\nu(\varphi_n)=F(\nu)-\varepsilon_n$ with $\varepsilon_n\downarrow0$.
Then, for all $n\geq 1$ and $\eta\in\cM_p(\R^d)$,
\begin{equation}\label{eq:potential_dominate}
    \langle\varphi_n,\nu-\eta\rangle\leq F(\eta)-F(\nu)+\varepsilon_n.
\end{equation}

\emph{(a) Bound on the oscillation (cf.~\cite[Theorem 4.1]{carlier2025weak}).}
Denote by
\[\cX_\nu:=\Big\{f\in\dbL^\infty(\nu):\quad\langle f,\nu\rangle=0,\,\norm{f}_\infty\leq 1\Big\}.\]
\begin{lem}\label{lem:local_perturbation}
    There exists $\delta\in(0,1)$ such that $C_\delta:=\sup_{f\in\cX_\nu}F\big((1+\delta f)\nu\big)<\infty$.
\end{lem}
\begin{proof}
We show that $\delta=1/2$ works.
Let $f\in\cX_\nu$ and $\eta:=(1+\delta f)\nu$.
Then $\eta\geq\frac12\nu\geq0$, $\eta(\R^d)=\nu(\R^d)=m\exp(\kappa s_0)$, and $\langle\abs{\cdot}^p,\eta\rangle\leq\frac32\langle\abs{\cdot}^p,\nu\rangle$.
Hence, by Lemma~\ref{lem:reachable} with $s=s_0$,
\[F\big((1+\delta f)\nu\big)\leq 2^pC_{s_0}\exp(\kappa_+s_0)\Big(m+\langle\abs{\cdot}^p,\mu\rangle+2\exp(-\kappa s_0)\langle\abs{\cdot}^p,\nu\rangle\Big),\]
and the right-hand side does not depend on $f$.
\end{proof}
Since $\cX_\nu=-\cX_\nu$, taking $\eta=(1-\delta f)\nu$ in~\eqref{eq:potential_dominate} yields
\[\sup_{f\in\cX_\nu}\langle\varphi_n f,\nu\rangle\leq \frac{C_\delta-F(\nu)+\varepsilon_n}{\delta},\quad n\geq1.\]
Let $c_n:=\inf\{c\in\R:\,\nu(\varphi_n\leq c)\geq\nu(\R^d)/2\}$, so that
\[\nu(\varphi_n\geq c_n)\geq \nu(\R^d)/2,\quad \nu(\varphi_n\leq c_n)\geq \nu(\R^d)/2.\]
If $\nu(\varphi_n= c_n)>0$, we take
\[f_n:=\1_{\{\varphi_n>c_n\}}-\1_{\{\varphi_n<c_n\}}+\frac{\nu(\varphi_n<c_n)-\nu(\varphi_n>c_n)}{\nu(\varphi_n=c_n)}\1_{\{\varphi_n=c_n\}};\]
otherwise, we take $f_n:=\sgn(\varphi_n-c_n)$.
The two inequalities above imply $\abs{\nu(\varphi_n<c_n)-\nu(\varphi_n>c_n)}\leq\nu(\varphi_n=c_n)$, so that $f_n\in\cX_\nu$ and $(\varphi_n-c_n)f_n=\abs{\varphi_n-c_n}$.
Since $\langle f_n,\nu\rangle=0$, we obtain
\[\norm{\varphi_n-c_n}_{\dbL^1(\nu)}=\langle\varphi_n f_n,\nu\rangle\leq \frac{C_\delta-F(\nu)+\varepsilon_n}{\delta},\quad n\geq1.\]

\emph{(b) Bound on the mean (cf.~\cite[Lemma 4.8]{liero2018optimal}).}
If $\kappa=0$, the expected total mass is preserved by Lemma~\ref{lem:mass_balance}, so that $\mu^\dbP_1(\R^d)=\mu(\R^d)=\nu(\R^d)$ for all $\dbP\in\cP_{ad}(\mu)$.
Hence, $D_\nu(\varphi_n-c_n)=D_\nu(\varphi_n)$, and $(\varphi_n-c_n)_{n\geq1}$ is the desired sequence.
If $\kappa\neq0$, we use the following lemma.
\begin{lem}\label{lem:mass_perturbation}
    Suppose $\kappa\neq 0$.
    Then there exist $\delta_-,\delta_+\in(0,1)$ such that $F\big((1-\delta_-)\nu\big)<\infty$ and $F\big((1+\delta_+)\nu\big)<\infty$.
\end{lem}
\begin{proof}
Since $\kappa\neq0$, we have $s_0\in(0,\bar\gamma)$, and $s_0+\kappa^{-1}\log(1\pm\delta)\to s_0$ as $\delta\downarrow0$.
Hence, we can choose $\delta_\pm\in(0,1)$ such that $s_\pm:=s_0+\kappa^{-1}\log(1\pm\delta_\pm)\in(0,\bar\gamma)$.
The measures $(1\pm\delta_\pm)\nu\in\cM_p(\R^d)$ have total mass $m\exp(\kappa s_\pm)$, and Lemma~\ref{lem:reachable} with $s=s_\pm$ yields $F\big((1\pm\delta_\pm)\nu\big)<\infty$.
The strict inequalities in~\eqref{eq:mass_strict} are used here and, under (B), in the proof of~\eqref{eq:subgradient} below, to ensure $\nu(\R^d)\in I_\mu$.
\end{proof}
Taking $\eta=(1\pm\delta_\pm)\nu$ in~\eqref{eq:potential_dominate}, we obtain $\sup_{n}\abs{\langle\varphi_n,\nu\rangle}<\infty$, and consequently,
\[\sup_{n\geq 1}\abs{c_n}\nu(\R^d)=\sup_{n\geq 1}\abs{\langle\varphi_n-(\varphi_n-c_n),\nu\rangle}\leq \sup_{n\geq 1}\Big(\abs{\langle\varphi_n,\nu\rangle}+\norm{\varphi_n-c_n}_{\dbL^1(\nu)}\Big)<\infty.\]
Hence, $(\varphi_n)_{n\geq1}$ is bounded in $\dbL^1(\nu)$.
\end{proof}

\paragraph{Step 2: passage to the limit.}
Let $(\varphi_n)_{n\geq1}$ be given by Proposition~\ref{prop:L1_uniform}.
By Koml\'os' theorem~\cite{komlos1967generalization}, there exist a subsequence $(\varphi_{n_i})_{i\geq1}$ and a $\nu$-a.e.\ finite function $\phi$ such that the Ces\`aro means $\tilde\varphi_m:=\frac1m\sum_{i=1}^m\varphi_{n_i}\in\cC_p(\R^d)$ converge $\nu$-a.e.\ to $\phi$.
Since $D_\nu$ is concave, $D_\nu(\tilde\varphi_m)\geq\frac1m\sum_{i=1}^mD_\nu(\varphi_{n_i})\to F(\nu)$, and $(\tilde\varphi_m)_{m\geq1}$ is still bounded in $\dbL^1(\nu)$.
Relabelling, we may thus assume that $\varphi_n\to\phi$, $\nu$-a.e., in addition to the conclusions of Proposition~\ref{prop:L1_uniform}.

By Egorov's theorem, there exists a decreasing sequence of Borel sets $(A_j)_{j\geq 1}$ with $\nu(A_j)\leq 2^{-j}$ such that, for each $j$, $\varphi_n$ converges uniformly on $A_j^c$.
Let $A:=\bigcap_{j\geq1}A_j$, so that $\nu(A)=0$, and define pointwise
\[\varphi^*:=\lim_{n\to\infty}\varphi_n\ \text{ on }A^c,\qquad\varphi^*:=+\infty\ \text{ on }A.\]
Then $\varphi^*=\phi$, $\nu$-a.e., and $\langle\abs{\varphi^*},\nu\rangle\leq\sup_n\norm{\varphi_n}_{\dbL^1(\nu)}<\infty$ by Fatou's lemma, so that $\varphi^*\in\dbL^1(\nu)$ in the sense of Remark~\ref{rem:pointwise_L1}.
Moreover, as a uniform limit of functions in $\cC_p(\R^d)$, $\varphi^*$ has at most $p$-th order growth on each $A_j^c$.

Now fix $\eta\in\cM_p(\R^d)$ with $\langle\abs{\varphi^*},\eta\rangle<\infty$.
Since $\varphi^*=+\infty$ on $A$, we have $\eta(A)=0$, and thus $\eta(A_j^c)\uparrow\eta(\R^d)$.
\begin{lem}\label{lem:egorov_sets}
    Let $\eta\in\cM_p(\R^d)\setminus\{0\}$ with $\eta(A)=0$, and, under (B) of Assumption~\ref{assum:cone}, assume moreover $\eta(\R^d)\in I_\mu$.
    For $j$ large enough so that $\eta(A_j^c)>\nu(A_j)$, let
    \[\eta_j:=a_j\1_{A_j^c}\eta+\1_{A_j}\nu,\quad a_j:=\frac{\eta(\R^d)-\nu(A_j)}{\eta(A_j^c)}.\]
    Then $\limsup_{j\to\infty}F(\eta_j)\leq F(\eta)$.
\end{lem}
\begin{proof}
The proof compresses a near-optimal branching diffusion in time, and uses the time gained to rearrange a small amount of mass.
Compressing time by a factor $\theta>1$ multiplies the control by $\theta$, and Assumption~\ref{assum:cone} guarantees that this is admissible.

We may assume $F(\eta)<\infty$.
Write $w:=1+\abs{\cdot}^p$ and
\[\sigma_j:=\eta_j-\eta=(a_j-1)\1_{A_j^c}\eta+\1_{A_j}(\nu-\eta),\qquad\varepsilon_j:=\langle w,\abs{\sigma_j}\rangle.\]

\emph{Step 1: the perturbation is small.}
Since $\eta(A)=\nu(A)=0$ and $A_j\downarrow A$, we have $\eta(A_j^c)\to\eta(\R^d)>0$ and $\nu(A_j)\to0$, hence $a_j\to1$.
Moreover, $\langle w\1_{A_j},\eta+\nu\rangle\to0$ by dominated convergence.
Thus
\[\varepsilon_j\leq\abs{a_j-1}\langle w,\eta\rangle+\langle w\1_{A_j},\eta+\nu\rangle\longrightarrow0.\]
Moreover, $\sigma_j(\R^d)=0$ by the choice of $a_j$.
Also $\sigma_j^-\leq(1-a_j)^+\1_{A_j^c}\eta+\1_{A_j}\eta\leq\eta$, since $a_j\geq0$.
Let $M_j:=\sigma_j^-(\R^d)=\sigma_j^+(\R^d)$ and $g_j:=\dd\sigma_j^-/\dd\eta\in[0,1]$.

\emph{Step 2: construction.}
Fix $\varepsilon>0$.
By Remark~\ref{rem:rate_slack} under (A), and by the rate-slack condition under (B), there exist $\theta_0>1$ and $\dbP\in\cP_{ad}(\mu,\eta)$ with $J(\dbP)\leq F(\eta)+\varepsilon$, whose control $\bar a=(v^k)_{k\in\dbK}$ satisfies $\theta_0v^k_t\in\cA$, $\dd t\otimes\dd\dbP$-a.e.
Since $\cA$ is convex and $v^k_t\in\cA$, we also have $\theta v^k_t\in\cA$ for all $\theta\in[1,\theta_0]$.
For $\theta\in(1,\theta_0\wedge2]$, let $t_0:=1/\theta$ and $\tau:=1-t_0$.
Let $(U^k,Y^k)_{k\in\dbK}$ be i.i.d.\ and independent of $Z$, with $U^k$ uniform on $[0,1]$ and $Y^k\sim\sigma_j^+/M_j$ (if $M_j=0$, then $\eta_j=\eta$ and there is nothing to prove).
Define
\[\tilde Z_t:=Z_{\theta t},\quad t\in[0,t_0];\qquad \tilde Z_t:=\sum_{k\in K_1}\delta_{\big(k,\ X^k_1+\1_{\{U^k\leq g_j(X^k_1)\}}\frac{t-t_0}{\tau}(Y^k-X^k_1)\big)},\quad t\in[t_0,1].\]
That is, the dynamics of $\dbP$ run at speed $\theta$ on $[0,t_0]$.
Then, on $[t_0,1]$, there is no branching, and each particle independently either stays where it is or, with probability $g_j(x)$, moves along a straight line from its position $x$ to a destination drawn from $\sigma_j^+/M_j$.
Denote by $\tilde\dbP$ the law of $\tilde Z$.

The natural filtration of $\tilde Z$ satisfies $\tilde\cF_t=\cF_{\theta t}$ for $t\leq t_0$.
Since $\cH^{\theta\bar a}=\theta\cH^{\bar a}$, the substitution $u=\theta t$ shows that $\tilde\dbP$ solves the martingale problem on $[0,t_0]$ with the predictable control $\theta\bar a_{\theta t}$.
This control is $\cA$-valued by the choice of $\theta_0$.
On $(t_0,1]$, we use the predictable control $v^k_t:=\big(0,(X^k_{t-}-X^k_{t_0})/(t-t_0),0\big)$, which, under $\tilde\dbP$, equals either $0$ or $(0,(Y^k-X^k_1)/\tau,0)$, and lies in $\cA$ by (i) of Assumption~\ref{assum:additive}.
Since $\tilde Z$ has no jumps on $[t_0,1]$ and moves along $\cC^1$ paths, the martingale property extends to $[0,1]$.
The integrability conditions and (ii) of Definition~\ref{admissible_branching_canonical} are clearly inherited from $\dbP$ and from $\langle\abs{\cdot},\sigma_j^+\rangle<\infty$.
Since $\tilde Z_0=Z_0$ and $\tilde Z_{t_0}=Z_1$, and since $(U^k,Y^k)$ is independent of $Z$, we have $\mu^{\tilde\dbP}_0=\mu$ and
\[\mu^{\tilde\dbP}_1=(1-g_j)\eta+\Big(\int g_j\,\dd\eta\Big)\frac{\sigma_j^+}{M_j}=\eta-\sigma_j^-+\sigma_j^+=\eta_j.\]
Hence $\tilde\dbP\in\cP_{ad}(\mu,\eta_j)$, and $F(\eta_j)\leq J(\tilde\dbP)=J_1(\theta)+J_2(\theta)$, where $J_1$ and $J_2$ are the costs on $[0,t_0]$ and $[t_0,1]$, respectively.

\emph{Step 3: cost on $[0,t_0]$.}
By the substitution $u=\theta t$,
\[J_1(\theta)=\dbE^\dbP\int_0^1\sum_{k\in K_{u-}}\theta^{-1}L\big(u/\theta,X^k_u,\theta v^k_u\big)\,\dd u.\]
By (ii) of Assumption~\ref{assum:additive} with $b=2$, the integrand is dominated by $C(2)\sum_{k\in K_{u-}}\big(1+\abs{X^k_u}^p+L(u,X^k_u,v^k_u)\big)$.
This bound is $\dd u\otimes\dd\dbP$-integrable, because its expectation is at most $C(2)\big(\int_0^1\langle w,\mu^\dbP_u\rangle\,\dd u+J(\dbP)\big)<\infty$ by Lemma~\ref{lem:endpoint_moment}.
By (ii) of Assumption~\ref{assum:additive}, the integrand has pointwise $\limsup_{\theta\downarrow1}$ at most $\sum_{k}L(u,X^k_u,v^k_u)$.
Hence, the reverse Fatou lemma yields
\[\limsup_{\theta\downarrow1}J_1(\theta)\leq J(\dbP)\leq F(\eta)+\varepsilon.\]

\emph{Step 4: cost on $[t_0,1]$.}
By (i) of Assumption~\ref{assum:additive} with $\Gamma=0$, we have $L(t,x,0)\leq C_0w(x)$.
The particles that stay contribute at most $C_0\tau\langle w,\eta\rangle$.
A particle moving from $x$ to $y$ has velocity $(y-x)/\tau$ and stays on the segment $[x,y]$.
Using $\abs{y-x}^p\leq2^{p-1}(\abs{x}^p+\abs{y}^p)$ and $\tau\leq1$, its cost is at most
\[\tau C_0\big(1+\abs{x}^p+\abs{y}^p+\tau^{-p}\abs{y-x}^p\big)\leq 2^pC_0\tau^{1-p}\big(1+\abs{x}^p+\abs{y}^p\big).\]
Integrating against $\sigma_j^-(\dd x)\,\sigma_j^+(\dd y)/M_j$, we obtain
\[J_2(\theta)\leq C_0\tau\langle w,\eta\rangle+2^pC_0\tau^{1-p}\big(M_j+\langle\abs{\cdot}^p,\sigma_j^-+\sigma_j^+\rangle\big)\leq 2^pC_0\big(\tau\langle w,\eta\rangle+\tau^{1-p}\varepsilon_j\big).\]

\emph{Step 5: conclusion.}
Choose $\tau_j:=\varepsilon_j^{1/p}\vee j^{-1}$ and $\theta_j:=1/(1-\tau_j)$, so that $\theta_j\downarrow1$, and $\theta_j\in(1,\theta_0\wedge2]$ for $j$ large.
Then $\tau_j\to0$, and $\tau_j^{1-p}\varepsilon_j\leq\varepsilon_j^{1/p}\to0$, so that $J_2(\theta_j)\to0$.
By Steps 2--4, $\limsup_jF(\eta_j)\leq\limsup_jJ_1(\theta_j)\leq F(\eta)+\varepsilon$.
Since $\varepsilon>0$ is arbitrary, the proof is complete.
\end{proof}
Assume first that $\eta\neq0$ and, under (B) of Assumption~\ref{assum:cone}, that $\eta(\R^d)\in I_\mu$.
Since $\eta_j-\nu=\1_{A_j^c}(a_j\eta-\nu)$ and $\eta_j\in\cM_p(\R^d)$, we have by~\eqref{eq:dual_competing}, for all $n$ and all $j$ large enough,
\[D_\nu(\varphi_n)\leq F(\eta_j)+\langle\varphi_n\1_{A_j^c},a_j\eta-\nu\rangle.\]
Since $\varphi_n\to\varphi^*$ uniformly on $A_j^c$ and $\eta,\nu$ are finite, letting $n\to\infty$ yields
\[F(\nu)\leq F(\eta_j)+\langle\varphi^*\1_{A_j^c},a_j\eta-\nu\rangle.\]
As $j\to\infty$, we have $a_j\to1$ and $\1_{A_j^c}\to\1_{A^c}$, while $\eta(A)=\nu(A)=0$ and $\varphi^*\in\dbL^1(\eta)\cap\dbL^1(\nu)$.
Hence, by Lemma~\ref{lem:egorov_sets} and dominated convergence,
\[F(\nu)\leq\limsup_{j\to\infty}\big( F(\eta_j)+\langle\varphi^*\1_{A_j^c},a_j\eta-\nu\rangle\big)\leq F(\eta)+\langle\varphi^*,\eta-\nu\rangle,\]
which is~\eqref{eq:subgradient} for such $\eta$.

Now let $\eta\in\cM_p(\R^d)$ be arbitrary with $\langle\abs{\varphi^*},\eta\rangle<\infty$, and assume $F(\eta)<\infty$, since otherwise~\eqref{eq:subgradient} is trivial.
For $\lambda\in(0,1)$, let $\eta_\lambda:=(1-\lambda)\nu+\lambda\eta$.
Then $\eta_\lambda\neq0$ and $\langle\abs{\varphi^*},\eta_\lambda\rangle<\infty$.
Under (B), we also have $\eta_\lambda(\R^d)\in I_\mu$.
Indeed, if $\kappa=0$, then $\eta(\R^d)=\nu(\R^d)=m$ by Lemma~\ref{lem:mass_balance}.
If $\kappa\neq0$, then $\nu(\R^d)\in I_\mu$ by~\eqref{eq:mass_strict}, while $\eta(\R^d)$ lies in the closure of $I_\mu$ by Lemma~\ref{lem:mass_balance}, and $I_\mu$ is an open interval.
Hence, the first case yields
\[F(\eta_\lambda)\geq F(\nu)-\lambda\langle\varphi^*,\eta-\nu\rangle.\]
On the other hand, $F(\eta_\lambda)\leq(1-\lambda)F(\nu)+\lambda F(\eta)$ by convexity of $F$ (Proposition~\ref{prop:branching_regularity}).
Combining the two inequalities and dividing by $\lambda$, we obtain $F(\eta)\geq F(\nu)-\langle\varphi^*,\eta-\nu\rangle$, which is~\eqref{eq:subgradient}.
This covers in particular $\eta=0$.
Therefore, $\varphi^*$ is a dual optimizer, and $(\varphi_n)_{n\geq1}\subset\cC_p(\R^d)$ is a maximizing sequence converging $\nu$-a.e.\ to $\varphi^*$.
This completes the proof of Theorem~\ref{thm:dual_attainment}.

\begin{proof}[Proof of Corollary~\ref{cor:primal_dual}]
Let $\mathscr{Q}:=\{\dbP'\in\cP_{ad}(\mu):\,\langle\abs{\varphi^*},\mu^{\dbP'}_1\rangle<\infty\}$, which contains $\cP_{ad}(\mu,\nu)$ since $\varphi^*\in\dbL^1(\nu)$.
By~\eqref{eq:dual_cost_extended} and $D_\nu(\varphi^*)=C_D(\mu,\nu)$, we have
\[\inf_{\dbP'\in\mathscr{Q}}\big\{J(\dbP')+\langle\varphi^*,\mu^{\dbP'}_1\rangle\big\}=C_D(\mu,\nu)+\langle\varphi^*,\nu\rangle.\]
If $\dbP\in\cP_{ad}(\mu,\nu)$ is optimal, then $J(\dbP)+\langle\varphi^*,\mu^{\dbP}_1\rangle=C_D(\mu,\nu)+\langle\varphi^*,\nu\rangle$, so that $\dbP$ attains the infimum.
Conversely, if $\dbP\in\cP_{ad}(\mu,\nu)$ attains the infimum, then $J(\dbP)+\langle\varphi^*,\nu\rangle=C_D(\mu,\nu)+\langle\varphi^*,\nu\rangle$, \ie, $J(\dbP)=C_D(\mu,\nu)$.
\end{proof}

\subsection{Proofs of the results in Subsections~\ref{subsec:classical} and~\ref{subsec:dyn_static}}\label{subsec:proof_equivalences}
Throughout this subsection, $\sum_l lp_l<\infty$, so that $\kappa\in[-1,\infty)$, and $m:=\mu(\R^d)>0$.
Whenever $\bar\gamma<\infty$, we set $c_*:=\exp(-\abs{\kappa}\bar\gamma)\in(0,1]$; all the cumulated rates $\Gamma$ below take values in $[0,\bar\gamma]$, so that $c_*\leq \exp(\kappa\Gamma)\leq c_*^{-1}$.
For $a=(\alpha,\beta,\gamma)\in\cA$ and $g\in\cC_b^2(\R^d\times\R)$, we write
\[\cL^ag(x,y):=\beta\cdot D_xg(x,y)+\frac12\trace\big(\alpha D^2_xg(x,y)\big)+\gamma\,\partial_yg(x,y),\quad(x,y)\in\R^d\times\R.\]

\paragraph{Ancestral lines.}
Let $\dbP\in\cP_{ad}$ with characteristic $\bar a=(v^k)_{k\in\dbK}$, $v^k=(\alpha^k,\beta^k,\gamma^k)$.
By Remark~\ref{rem:dynamics}, every particle alive at time $t$ descends from a unique particle of $K_0$, and, for $k\in K_t$ and $u\in[0,t]$, there is a unique ancestor $a_u(k)\preceq k$ with $a_u(k)\in K_u$.
For $k\in K_t$, we define the ancestral line $\mathfrak L^k_t:=(X^{(k)},\Gamma^{(k)})$ of $k$ up to time $t$ by
\[X^{(k)}_u:=X^{a_u(k)}_u,\qquad \Gamma^{(k)}_u:=\int_0^u\gamma^{a_r(k)}_r\,\dd r,\qquad u\in[0,t],\]
and $(X^{(k)}_u,\Gamma^{(k)}_u):=(X^{(k)}_t,\Gamma^{(k)}_t)$ for $u\in(t,1]$.
Since offspring start at the death position of their parent (Remark~\ref{rem:dynamics}), $X^{(k)}$ is continuous, and so is $\Gamma^{(k)}$; hence $\mathfrak L^k_t$ is an $\hat\Omega$-valued, $\cF_t$-measurable random variable on $\{k\in K_t\}$.
If $\bar\gamma<\infty$, then $\Gamma^{(k)}$ takes values in $[0,\bar\gamma]$.
Note also that $H(\mathfrak L^k_u)=H(\mathfrak L^{a_s(k)}_s)$ for $s\leq u$, $k\in K_u$, and every $\hat\cF_s$-measurable $H$.

\begin{lem}\label{lem:line_ito}
    Let $\dbP\in\cP_{ad}$.
    Then $\dbE^\dbP[\sup_{t\in[0,1]}N_t]<\infty$.
    Moreover, for $s\in[0,1]$, a bounded $\hat\cF_s$-measurable $H:\hat\Omega\to\R$, and $g\in\cC_b^2(\R^d\times\R)$, the process
    \[M_t:=\sum_{k\in K_t}H(\mathfrak L^k_t)\,g\big(X^k_t,\Gamma^{(k)}_t\big)-\int_s^t\sum_{k\in K_u}H(\mathfrak L^k_u)\big(\cL^{v^k_u}g+\kappa\gamma^k_ug\big)\big(X^k_u,\Gamma^{(k)}_u\big)\,\dd u,\quad t\in[s,1],\]
    is an $(\dbF,\dbP)$-martingale.
\end{lem}
\begin{proof}
By Remarks~\ref{rem:dynamics} and~\ref{rem:char_unique}, for each $k\in\dbK$, on $[S_k,T_k)$ we have $X^k_t=X^k_{S_k}+\int_{S_k}^t\beta^k_u\,\dd u+M^k_t-M^k_{S_k}$, where $M^k$ is a continuous local martingale with $\dd\langle M^k\rangle_t=\alpha^k_t\,\dd t$, and $\langle M^k,M^j\rangle=0$ for $k\neq j$, as the generator~\eqref{infinitesimal_branching} has no cross-diffusion terms.
Furthermore, applying the martingale problem~\eqref{branching_martingale_problem} with test functions $\tilde\varphi$ that are constant in $x$ but depend on the label, the random measure $\sum_k\delta_{(T_k,k,L_k)}$, where $L_k$ denotes the number of offspring of $k$, has the $\dbF$-compensator $\1_{\{k\in K_{t-}\}}\gamma^k_t\,\dd t\,\mathbf p(\dd l)$ (cf.~\cite{claisse2024mckean}).
In particular, as $N_t\leq N_0+\sum_{k:\,T_k\leq t}L_k$,
\[\dbE^\dbP\Big[\sup_{t\in[0,1]}N_t\Big]\leq\dbE^\dbP[N_0]+\dbE^\dbP\int_0^1\sum_{k\in K_{u-}}\gamma^k_u\sum_llp_l\,\dd u\leq M_p^{1/p}+(1+\kappa)I(\dbP)<\infty,\]
where we used $\dbE^\dbP[N_0]\leq\dbE^\dbP[N_0^p]^{1/p}\leq M_p^{1/p}$ and $\gamma^k\leq\abs{v^k}$.
Now let $h_k:=H(\mathfrak L^k_u)$ for $k\in K_u$, $u\geq s$, which does not depend on $u$ and is $\cF_{s\vee S_k}$-measurable.
By It\^o's formula applied to $g(X^k_t,\Gamma^{(k)}_t)$ on $[S_k\vee s,T_k)$, using $\dd\Gamma^{(k)}_t=\gamma^k_t\,\dd t$ there, we obtain
\[\dd\big(h_kg(X^k_t,\Gamma^{(k)}_t)\big)=h_k\,\cL^{v^k_t}g(X^k_t,\Gamma^{(k)}_t)\,\dd t+h_kD_xg(X^k_t,\Gamma^{(k)}_t)\cdot\dd M^k_t.\]
At $T_k$, the term of $k$ is replaced by $L_k$ copies with the same weight $h_k$ and the same value of $g$, so that $\sum_{k\in K_t}h_kg(X^k_t,\Gamma^{(k)}_t)$ jumps by $(L_k-1)h_kg(X^k_{T_k-},\Gamma^{(k)}_{T_k})$, whose compensator is $\kappa\gamma^k_th_kg(X^k_t,\Gamma^{(k)}_t)\,\dd t$.
Hence, summing these contributions over the finitely many particles alive on each interval $[\varsigma_n,\varsigma_{n+1})$, where $\varsigma_n$ denotes the $n$-th branching time after $s$ (with $\varsigma_n=1^+$ for $n$ large enough, $\dbP$-a.s., since $\sup_tN_t<\infty$ and the number of branching events is bounded by $\sum_kL_k\1_{\{T_k\leq1\}}+N_0$, which is integrable by the above estimate), $(M_{t\wedge\varsigma_n})_{t\in[s,1]}$ is a local martingale for each $n$, and so is $M$.
Since $g$ and its derivatives are bounded, we have
\[\sup_{t\in[s,1]}\abs{M_t}\leq C\Big(\sup_{t\in[0,1]}N_t+\int_0^1\sum_{k\in K_u}\abs{v^k_u}\,\dd u\Big),\]
with $C$ depending only on $\norm{H}_\infty$, $\norm{g}_{\cC^2_b}$ and $\kappa$, which is integrable; thus $M$ is a martingale.
\end{proof}

\paragraph{Conditioning at stopping times.}
Let $\hat\dbP\in\hat\cP_{ad}(\mu)$ with characteristic $v$.
For $r\geq0$, consider the enlarged space $\hat\Omega_r:=\hat\Omega\times(0,\infty)^r$, equipped with the probability $\hat\dbP_r:=\hat\dbP\otimes\mathrm{Exp}(1)^{\otimes r}$ and the filtration $\hat\dbF^r=(\hat\cF_t\otimes\cB((0,\infty)^r))_{t\in[0,1]}$, and the $\hat\dbF^r$-stopping time
\[\tau_r(\omega,e):=\inf\big\{t\in[0,1]:\,\Gamma_t(\omega)\geq e_1+\cdots+e_r\big\},\qquad(\omega,e)\in\hat\Omega_r,\]
with $\inf\emptyset:=1^+$ (meaning that $\tau_r$ does not occur in $[0,1]$), so that $\tau_0=0$.
Since $e$ is $\hat\cF^r_0$-measurable and independent of $\omega$ under $\hat\dbP_r$, the canonical process $(X,\Gamma)$ still satisfies~\eqref{canonical_decomposition} with characteristic $v$ on the filtered space $(\hat\Omega_r,\hat\dbF^r,\hat\dbP_r)$.
Hence, by~\cite{karoui2013capacities}, there exists a probability kernel $(\omega,e)\mapsto\hat\dbQ_r^{\omega,e}$ from $\hat\Omega_r$ to $\hat\Omega$ such that:
(C1) $\hat\dbQ_r^{\omega,e}\otimes\delta_e$ is a regular conditional probability distribution of $\hat\dbP_r$ given $\hat\cF^r_{\tau_r}$, and $\hat\dbQ_r^{\omega,e}$ is concentrated on paths that coincide with $\omega$ on $[0,\tau_r(\omega,e)]$ (we set $\hat\dbQ_r^{\omega,e}:=\delta_\omega$ on $\{\tau_r=1^+\}$);
(C2) for $\hat\dbP_r$-a.e.\ $(\omega,e)$, the canonical process satisfies~\eqref{canonical_decomposition} on $[\tau_r(\omega,e),1]$ under $\hat\dbQ_r^{\omega,e}$, with the same characteristic $v$, \ie, the martingale problem associated with~\eqref{canonical_decomposition} holds after $\tau_r(\omega,e)$.
In particular, if $(\omega,e)\sim\hat\dbP_r$ and, conditionally on $(\omega,e)$, $\omega'\sim\hat\dbQ_r^{\omega,e}$, then $(\omega',e)\sim\hat\dbP_r$, and $\tau_r(\omega',e)=\tau_r(\omega,e)$ since $\omega'=\omega$ on $[0,\tau_r(\omega,e)]$.

\begin{proof}[Proof of Theorem~\ref{thm:classical_equivalence}]
Let $\nu\in\cM_p(\R^d)$.

\emph{Step 1: $C_D(\mu,\nu)\leq\hat C_D(\mu,\nu)$.}
Let $\hat\dbP\in\hat\cP_{ad}(\mu,\nu)$ with characteristic $v=(\alpha,\beta,\gamma)$ and $\hat J(\hat\dbP)<\infty$.
We construct a branching diffusion in which every particle follows $\hat\dbP$ conditioned on its ancestral line, and dies when the cumulated rate along its ancestral line exceeds the sum of the independent exponential clocks of its ancestors.
On some probability space, let $N_0$ take values in $\{\lfloor m\rfloor,\lceil m\rceil\}$ with $\dbE[N_0]=m$ (so that $\dbE[N_0^p]\leq(1+m)^p\leq M_p$), and let $(E_k)_{k\in\dbK}$ be i.i.d.\ $\mathrm{Exp}(1)$ and $(L_k)_{k\in\dbK}$ be i.i.d.\ with law $\mathbf p$, all independent.
For a label $k=k_ij_2\cdots j_n$ of generation $\abs k:=n$, with ancestors $k_i=b_1\prec b_2\prec\cdots\prec b_n=k$, we write $\mathbf E_k:=(E_{b_1},\ldots,E_{b_n})$.
Define paths $\omega^k\in\hat\Omega$ and times $S_k\leq T_k$ recursively over the generations:
\begin{itemize}
    \item for $i\geq1$, $\omega^{k_i}\sim\hat\dbP$, independent of everything else, and $S_{k_i}:=0$;
    \item for $k\in\dbK$ with $\omega^k,S_k$ defined, $T_k:=\tau_{\abs k}(\omega^k,\mathbf E_k)$, and, for every $j\geq1$, conditionally on everything constructed so far, $\omega^{kj}\sim\hat\dbQ_{\abs k}^{\omega^k,\mathbf E_k}$, independently over $j$, and $S_{kj}:=T_k$.
\end{itemize}
Since $\omega^k$ coincides with the path of its parent on $[0,S_k]$, and since $\Gamma$ is continuous and nondecreasing, we have $\Gamma_{S_k}(\omega^k)=E_{b_1}+\cdots+E_{b_{n-1}}$ on $\{S_k\leq1\}$, and thus
\[T_k=\inf\big\{t\geq S_k:\,\Gamma_t(\omega^k)-\Gamma_{S_k}(\omega^k)\geq E_k\big\},\]
\ie, $k$ dies when its own cumulated rate, counted from its birth, reaches its own clock $E_k$.
The particle $k$ is alive at $t$ if $k=k_ij_2\cdots j_n$ with $i\leq N_0$, $j_{r+1}\leq L_{b_r}$ for $1\leq r<n$, and $S_k\leq t<T_k$, and it is then located at $X^k_t:=X_t(\omega^k)$.
Let $Z_t:=\sum_{k\in K_t}\delta_{(k,X^k_t)}$, let $\bar a_t:=(v_t(\omega^k)\1_{\{k\in K_{t-}\}})_{k\in\dbK}$ and $\Lambda(\dd t,\dd\bar a):=\dd t\,\delta_{\bar a_t}(\dd\bar a)$, and let $\bar\dbP$ be the law of $(Z,\Lambda)$.

\emph{(a) Many-to-one formula.}
Fix $i\geq1$ and a label $k=k_ij_2\cdots j_n$ as above.
By induction over $r$, using the last property following (C1)--(C2) and the independence of $E_{b_{r+1}}$, the vector $(\omega^{b_{r+1}},E_{b_1},\ldots,E_{b_{r+1}})$ has the law $\hat\dbP_{r+1}$; moreover, $\omega^{b_{r+1}}$ coincides with $\omega^{b_r}$ on $[0,T_{b_r}]$, so that $T_{b_r}=\tau_r(\omega^k,E_{b_1},\ldots,E_{b_r})$, \ie,
\[T_{b_r}=\inf\big\{t:\,\Gamma_t(\omega^k)\geq E_{b_1}+\cdots+E_{b_r}\big\},\quad r=1,\ldots,n.\]
Thus $(\omega^k,\mathbf E_k)\sim\hat\dbP_n$, it is independent of $(N_0,(L_j)_{j\in\dbK})$, and $(X^{(k)},\Gamma^{(k)})=(X(\omega^k),\Gamma(\omega^k))$ on $[0,t]$ if $k\in K_t$.
As $\{S_k\leq t<T_k\}=\{E_{b_1}+\cdots+E_{b_{n-1}}\leq\Gamma_t(\omega^k)<E_{b_1}+\cdots+E_{b_n}\}$ has conditional probability $\exp(-\Gamma_t)\Gamma_t^{n-1}/(n-1)!$ given $\omega^k$, writing $\bar p_j:=\sum_{l\geq j}p_l$, so that $\sum_{j\geq1}\bar p_j=1+\kappa$, we obtain, for every nonnegative $\hat\cF_t$-measurable $G$,
\[\dbE\big[\1_{\{k\in K_t\}}G(\omega^k)\,\big|\,N_0\big]=\1_{\{i\leq N_0\}}\dbE^{\hat\dbP}\Big[G\,\exp(-\Gamma_t)\frac{\Gamma_t^{n-1}}{(n-1)!}\Big]\prod_{r=2}^n\bar p_{j_r}.\]
Summing over $j_2,\ldots,j_n\geq1$, $n\geq1$ and $i\geq1$, and using $\dbE[N_0]=m$, we obtain the many-to-one formula
\begin{equation}\label{eq:many_to_one}
    \dbE\Big[\sum_{k\in K_t}G(\omega^k)\Big]=m\,\dbE^{\hat\dbP}\big[G\,\exp(\kappa\Gamma_t)\big]=\dbE^{\hat\dbP}[G\,Y_t].
\end{equation}
Similarly, the expected number of particles descending from $k_i$ and born before time $1$ is bounded by $\sum_{n\geq1}(1+\kappa)^{n-1}\dbP[\mathrm{Poi}(\bar\gamma)\geq n-1]=:C_1<\infty$, and the same computation gives
\[\dbE\Big[\sum_{k:\,S_k\leq1,\,k\text{ alive at some time}}G(\omega^k)\Big]\leq C_1\,m\,\dbE^{\hat\dbP}[G],\quad G\geq0.\]
In particular, the number of branching events is a.s.\ finite, and $Z$ is a well-defined c\`adl\`ag $E$-valued process.

\emph{(b) Moments, marginals and cost.}
Under $\hat\dbP$, by $\hat I(\hat\dbP)<\infty$ and $\exp(\kappa\Gamma)\geq c_*$, we have $\dbE^{\hat\dbP}\int_0^1(\abs{\alpha_t}+\abs{\beta_t})\,\dd t<\infty$, and thus, by the Burkholder--Davis--Gundy inequality, $\dbE^{\hat\dbP}[\sup_t\abs{X_t}]<\infty$.
Hence, by the last display,
\[\dbE\Big[\sup_{t\in[0,1]}d_E(Z_t,0)\Big]\leq\dbE\Big[\sum_{k:\,S_k\leq1}\Big(1+\sup_{t\in[0,1]}\abs{X_t(\omega^k)}\Big)\Big]<\infty.\]
Applying~\eqref{eq:many_to_one} with $G=\abs{v_t}$, which is $\hat\cF_t$-measurable as $v$ is predictable, and noting that $K_{t-}=K_t$ a.s.\ for each fixed $t$, we get $\dbE\norm{\Lambda}_1=\int_0^1\dbE^{\hat\dbP}[\abs{v_t}Y_t]\,\dd t=m\hat I(\hat\dbP)<\infty$.
Therefore $\bar\dbP\in\cP_1(\bar\Omega)$.
Applying~\eqref{eq:many_to_one} with $G=\varphi(X_t)$, we get $\mu^{\bar\dbP}_t=\hat\mu^{\hat\dbP}_t$ for all $t$; in particular, $\mu^{\bar\dbP}_0=\mu$ and $\mu^{\bar\dbP}_1=\nu$.
Applying it with $G=L(t,X_t,v_t)$, we get
\[\bar J(\bar\dbP)=\int_0^1\dbE\Big[\sum_{k\in K_{t}}L\big(t,X^k_t,v_t(\omega^k)\big)\Big]\dd t=\int_0^1\dbE^{\hat\dbP}\big[L(t,X_t,v_t)Y_t\big]\,\dd t=\hat J(\hat\dbP).\]

\emph{(c) Martingale problem.}
Let $\mathbb{H}=(\cH_t)$ be the filtration generated by $N_0$ and, for $k\in\dbK$, by the processes $\1_{\{S_k\leq u\}}$, $\1_{\{S_k\leq u\}}\omega^k_{u\wedge T_k}$, $\1_{\{T_k\leq u\}}$ and $\1_{\{T_k\leq u\}}(L_k,E_k)$, $u\leq t$; that is, $\cH_t$ contains the information on the particles born up to time $t$, observed up to $t$ and up to their death, together with the clocks and offspring numbers of the particles that died up to $t$.
Then $(Z,\Lambda)$ is $\mathbb{H}$-adapted, and $\bar\cF_t$ pulls back into $\cH_t$.
Let $0=\tau_0<\tau_1<\cdots$ be the successive branching times of the population, which are $\mathbb{H}$-stopping times, and $\tau_n=1^+$ for $n$ large enough, a.s.
We claim that, for each $n$, on $\{\tau_n\leq1\}$ and conditionally on $\cH_{\tau_n}$, the pairs $(\omega^k,E_k)_{k\in K_{\tau_n}}$ and the offspring numbers $(L_k)_{k\in K_{\tau_n}}$ are all independent, each $L_k$ has law $\mathbf p$, and, for $k\in K_{\tau_n}$ with $n':=\abs k$, $(\omega^k,E_k)$ is distributed as $(\omega,e_{n'})$ under
\begin{equation}\label{eq:cond_tau_n}
    \hat\dbP_{n'}\Big[\,\cdot\;\Big|\;\omega|_{[0,\tau_n]}=\omega^k|_{[0,\tau_n]},\ (e_1,\ldots,e_{n'-1})=(E_{b_1},\ldots,E_{b_{n'-1}}),\ e_{n'}>\Gamma_{\tau_n}(\omega^k)-\Gamma_{S_k}(\omega^k)\Big],
\end{equation}
where the conditioning is understood through the regular conditional distributions of (C1), at a time which, conditionally on the pairs $(\omega^j,E_j)$ of the other particles, is an $\hat\dbF^{n'}$-stopping time (see the induction step below).
By the memorylessness of the exponential law, under~\eqref{eq:cond_tau_n}, $E_k-(\Gamma_{\tau_n}-\Gamma_{S_k})(\omega^k)$ is $\mathrm{Exp}(1)$ and independent of $\omega^k$, and, by (C1)--(C2), the law of $\omega^k$ after $\tau_n$ solves the martingale problem~\eqref{canonical_decomposition} with characteristic $v$.
For $n=0$, the claim follows directly from the construction.
For the induction step, note that the information revealed on $(\tau_n,\tau_{n+1})$ consists only of the paths of the alive particles, and that $\tau_{n+1}$ is the first time at which one of the conditionally independent pairs $(\omega^k,E_k)_{k\in K_{\tau_n}}$ satisfies $\Gamma_t(\omega^k)-\Gamma_{S_k}(\omega^k)\geq E_k$.
Conditionally on the pairs of all the other particles, $\tau_{n+1}$ is thus a stopping time of the filtration of $(\omega^k,E_k)$ given in (C1), so that~\eqref{eq:cond_tau_n} propagates from $\tau_n$ to $\tau_{n+1}$ for each surviving particle by (C1) and the memorylessness of the exponential law, and the conditional independence is preserved since the conditioning events factorize over the particles.
The particle $k$ dying at $\tau_{n+1}$ has its clock and offspring number revealed, and, by construction, its offspring $(kj)_{j\leq L_k}$ have paths that are conditionally i.i.d.\ with law $\hat\dbQ_{n'}^{\omega^k,\mathbf E_k}$, independent of the other particles, and fresh i.i.d.\ $\mathrm{Exp}(1)$ clocks $E_{kj}$.
By the last property following (C1)--(C2), this is~\eqref{eq:cond_tau_n} for $kj$ at time $\tau_{n+1}=S_{kj}$, since then the condition on $e_{n'+1}$ is void.
This proves the claim.

Consequently, by (C2), conditionally on $\cH_{\tau_n}$, on $[\tau_n,\tau_{n+1})$, the processes $X(\omega^k)$, $k\in K_{\tau_n}$, are independent continuous semimartingales with characteristics $(\alpha,\beta)(\omega^k)$, and the particle $k$ dies with $\mathbb H$-intensity $\gamma_t(\omega^k)$, as $\Gamma(\omega^k)$ is absolutely continuous with density $\gamma(\omega^k)$ and the residual clock is a standard exponential variable in the time scale $\Gamma(\omega^k)$; at its death, the number of offspring is independent with law $\mathbf p$.
For $(\Phi,\tilde\varphi)\in\cC_b^2(\R)\times\cC_b^2(\dbK\times\R^d)$, It\^o's formula on $[\tau_n,\tau_{n+1})$, where the particles are conditionally independent (so that the cross-variations vanish), together with the intensity of the jump at $\tau_{n+1}$, shows that $(M^{\Phi_{\tilde\varphi}}_{t\wedge\tau_{n+1}}-M^{\Phi_{\tilde\varphi}}_{t\wedge\tau_n})_t$ is an $\mathbb{H}$-local martingale, where $M^{\Phi_{\tilde\varphi}}$ is given by~\eqref{branching_martingale_problem} with $\bar a$ as above.
Summing over $n$, $M^{\Phi_{\tilde\varphi}}$ is an $\mathbb{H}$-local martingale, and it is a true martingale since
\[\sup_{t\in[0,1]}\abs{M^{\Phi_{\tilde\varphi}}_t}\leq\norm{\Phi}_\infty+C\int_0^1\sum_{k\in K_t}\abs{v_t(\omega^k)}\,\dd t\]
is integrable by (b), where $C$ depends on $\Phi,\tilde\varphi$ and $\kappa$.
As $M^{\Phi_{\tilde\varphi}}$ is $\bar\dbF$-adapted, it is an $\bar\dbF$-martingale under $\bar\dbP$, \ie, (i) of Definition~\ref{branching_admissible_enlarged} holds.
Moreover, $K_0=\{k_1,\ldots,k_{N_0}\}$ with $\dbE[N_0^p]\leq M_p$.
Hence $\bar\dbP\in\bar\cP_{ad}(\mu,\nu)$.

By (ii) of Proposition~\ref{prop:branching_probability_enlarged}, $\dbP:=(\pi_Z)_\#\bar\dbP\in\cP_{ad}(\mu,\nu)$ and $J(\dbP)\leq\bar J(\bar\dbP)=\hat J(\hat\dbP)$.
As $\hat\dbP$ is arbitrary, $C_D(\mu,\nu)\leq\hat C_D(\mu,\nu)$.

\emph{Step 2: $C_D(\mu,\nu)\geq\hat C_D(\mu,\nu)$.}
Let $\dbP\in\cP_{ad}(\mu,\nu)$ with $J(\dbP)<\infty$ and characteristic $\bar a=(v^k)_{k\in\dbK}$.
We project $\dbP$ onto the ancestral lines, weighted by the additive martingale.
Define $\hat\dbQ\in\cP(\hat\Omega)$ by
\[\dbE^{\hat\dbQ}[H]:=\frac1m\dbE^\dbP\Big[\sum_{k\in K_1}H(\mathfrak L^k_1)\,\exp(-\kappa\Gamma^{(k)}_1)\Big],\quad H\geq0\text{ measurable}.\]

\emph{(a) Projection identity.}
Let $t\in[0,1]$ and $H\geq0$ be $\hat\cF_t$-measurable.
Applying Lemma~\ref{lem:line_ito} with $s=t$ and $g(x,y):=\exp(-\kappa y)$ (modified outside $[-1,\bar\gamma+1]$ to lie in $\cC_b^2$), for which $\cL^{v}g+\kappa\gamma g=0$ on $\R^d\times[0,\bar\gamma]$, and then monotone convergence, we obtain
\begin{equation}\label{eq:line_projection}
    \dbE^{\hat\dbQ}[H]=\frac1m\dbE^\dbP\Big[\sum_{k\in K_t}H(\mathfrak L^k_t)\,\exp(-\kappa\Gamma^{(k)}_t)\Big].
\end{equation}
With $t=0$, $\hat\dbQ$ is a probability measure and $X_0\sim\mu/m$ under $\hat\dbQ$.
With $H=\varphi(X_t)\exp(\kappa\Gamma_t)$, we get $\dbE^{\hat\dbQ}[\varphi(X_t)Y_t]=\dbE^\dbP\big[\sum_{k\in K_t}\varphi(X^k_t)\big]$, \ie, $\hat\mu^{\hat\dbQ}_t=\mu^\dbP_t$; in particular $\hat\mu^{\hat\dbQ}_1=\nu$.

\emph{(b) Projected characteristic.}
Consider the finite measure $\mathfrak m$ on $S:=[0,1]\times\Omega\times\dbK$ given by
\[\mathfrak m(\dd t,\dd\omega,\{k\}):=\1_{\{k\in K_{t-}(\omega)\}}\exp(-\kappa\Gamma^{(k)}_t(\omega))\,\dd t\,\dbP(\dd\omega),\]
and the map $\Psi(t,\omega,k):=(t,\mathfrak L^k_t(\omega))\in[0,1]\times\hat\Omega$.
Let $\hat\cP$ be the predictable $\sigma$-field of $\hat\dbF$ on $[0,1]\times\hat\Omega$.
By~\eqref{eq:line_projection}, $\Psi_\#\mathfrak m=m\,\dd t\otimes\hat\dbQ$ on $\hat\cP$.
Since $\int\abs{v^k_t}\,\dd\mathfrak m\leq c_*^{-1}I(\dbP)<\infty$, there exists an $\hat\cP$-measurable $\hat v=(\hat\alpha,\hat\beta,\hat\gamma)$ such that $\hat v\circ\Psi=\dbE^{\mathfrak m}[v^k_t\,|\,\Psi^{-1}(\hat\cP)]$.
As $\cA$ is closed and convex, we may choose $\hat v\in\cA$ everywhere.

\emph{(c) Admissibility.}
Let $f\in\cC_b^2(\R^d\times\R)$, $0\leq s<t\leq1$ and $H\geq0$ bounded and $\hat\cF_s$-measurable.
By~\eqref{eq:line_projection} at times $s$ and $t$, and Lemma~\ref{lem:line_ito} with $g:=f\exp(-\kappa y)$ (modified as above), for which $\cL^{v}g+\kappa\gamma g=\exp(-\kappa y)\cL^vf$ on $\R^d\times[0,\bar\gamma]$,
\[m\,\dbE^{\hat\dbQ}\big[H\big(f(X_t,\Gamma_t)-f(X_s,\Gamma_s)\big)\big]=\int\1_{(s,t]}(u)H(\mathfrak L^k_u)\,\cL^{v^k_u}f\big(X^k_u,\Gamma^{(k)}_u\big)\,\mathfrak m(\dd u,\dd\omega,\{k\}).\]
The integrand is the product of $v^k_u$ with a bounded $\Psi^{-1}(\hat\cP)$-measurable factor, since $X$ is continuous.
Hence, by (b), we may replace $v^k_u$ with $\hat v\circ\Psi$, and then, by $\Psi_\#\mathfrak m=m\,\dd t\otimes\hat\dbQ$,
\[\dbE^{\hat\dbQ}\big[H\big(f(X_t,\Gamma_t)-f(X_s,\Gamma_s)\big)\big]=\dbE^{\hat\dbQ}\Big[H\int_s^t\cL^{\hat v_u}f(X_u,\Gamma_u)\,\dd u\Big].\]
Thus $f(X_t,\Gamma_t)-\int_0^t\cL^{\hat v_u}f(X_u,\Gamma_u)\,\dd u$ is an $(\hat\dbF,\hat\dbQ)$-martingale for all $f\in\cC_b^2$, so that (cf.~\cite[Chapter II, Theorem 2.42]{jacod1987limit}) $(X,\Gamma)$ is a continuous $\hat\dbQ$-semimartingale with drift $(\hat\beta,\hat\gamma)$ and diffusion matrix $\mathrm{diag}(\hat\alpha,0)$.
In particular, $\Gamma_t=\int_0^t\hat\gamma_u\,\dd u$ and, on an enlargement of the probability space, $X$ admits the representation~\eqref{canonical_decomposition} with $(\hat\beta,\hat\alpha^{1/2})$.
Moreover,
\[\dbE^{\hat\dbQ}\int_0^1\abs{\hat v_t}\exp(\kappa\Gamma_t)\,\dd t=\frac1m\int\abs{\hat v\circ\Psi}\exp(\kappa\Gamma^{(k)}_t)\,\dd\mathfrak m\leq\frac1m\dbE^\dbP\int_0^1\sum_{k\in K_{t-}}\abs{v^k_t}\,\dd t=\frac{I(\dbP)}m<\infty.\]
With $\dbE^{\hat\dbQ}\abs{X_0}=\langle\abs{\cdot},\mu\rangle/m$ and the Burkholder--Davis--Gundy inequality, we get $\dbE^{\hat\dbQ}[\sup_t\abs{X_t}]<\infty$, and $\Gamma\leq\bar\gamma$; hence $\hat\dbQ\in\cP_1(\hat\Omega)$.
By (a), we conclude that $\hat\dbQ\in\hat\cP_{ad}(\mu,\nu)$.

\emph{(d) Cost.}
Let $q(\dd a\,|\,\cdot)$ be a regular conditional distribution of $v^k_t$ given $\Psi^{-1}(\hat\cP)$ under the normalized measure $\mathfrak m/\mathfrak m(S)$, which exists as $\cA$ is Polish; then $\hat v\circ\Psi=\int a\,q(\dd a\,|\,\cdot)$ $\mathfrak m$-a.e.
Since $X^k_t$ is $\Psi^{-1}(\hat\cP)$-measurable, the (unconditional) Jensen inequality for the convex lower semicontinuous function $L(t,X^k_t,\cdot)$ under $q(\dd a\,|\,\cdot)$, which has a finite first moment $\mathfrak m$-a.e., yields, $\mathfrak m$-a.e.,
\[L\big(t,X^k_t,\hat v\circ\Psi\big)\leq\dbE^{\mathfrak m}\big[L(t,X^k_t,v^k_t)\,\big|\,\Psi^{-1}(\hat\cP)\big].\]
Multiplying by the $\Psi^{-1}(\hat\cP)$-measurable weight $\exp(\kappa\Gamma^{(k)}_t)$ and integrating with respect to $\mathfrak m$, we obtain
\[
\begin{aligned}
    \hat J(\hat\dbQ)=\,&m\int_0^1\dbE^{\hat\dbQ}\big[L(t,X_t,\hat v_t)\exp(\kappa\Gamma_t)\big]\dd t\\
    =\,&\int L\big(t,X^k_t,\hat v\circ\Psi\big)\exp(\kappa\Gamma^{(k)}_t)\,\dd\mathfrak m\\
    \leq\,&\dbE^\dbP\int_0^1\sum_{k\in K_{t-}}L(t,X^k_t,v^k_t)\,\dd t=J(\dbP).
\end{aligned}\]
Therefore $\hat C_D(\mu,\nu)\leq J(\dbP)$, and, $\dbP$ being arbitrary, $\hat C_D(\mu,\nu)\leq C_D(\mu,\nu)$.
\end{proof}

\paragraph{The static cost.}
Under the assumptions of Subsection~\ref{subsec:dyn_static}, define $F:\hat\Omega\to[0,\infty]$ by
\[F(\omega):=\int_0^1\exp(\kappa\Gamma_t)L\big(t,X_t,\dot X_t,\dot\Gamma_t\big)\,\dd t\]
if $\omega=(X,\Gamma)$ is absolutely continuous with $\Gamma_0=0$ and $\dot\Gamma_t\in[0,\bar\gamma]$ for a.e.\ $t$, and $F(\omega):=\infty$ otherwise; here $\dot X_t$ and $\dot\Gamma_t$ are defined componentwise as the $\limsup$ of the left difference quotients along rational increments (and set to $0$ where this is not finite), so that they are $\hat\dbF$-predictable and $F$ is Borel.
By the definition of $c_L$, for $x,y\in\R^d$ and $m_0>0$, $m_1\geq0$,
\begin{equation}\label{eq:cL_F}
    c_L(x,m_0;y,m_1)=m_0\,g_{x,y}(m_1/m_0),\qquad g_{x,y}(s):=\inf\big\{F(\omega):\,X_0=x,\,X_1=y,\,\exp(\kappa\Gamma_1)=s\big\},
\end{equation}
while $c_L(x,0;y,m_1)=\infty$ for $m_1>0$, since then $m(\cdot)\equiv0$.
\begin{lem}\label{lem:static_cost}
    For $x,y\in\R^d$, let $\breve g_{x,y}$ be the convex envelope of $g_{x,y}$ on $[0,\infty)$.
    Then $\tilde c_L(x,m_0;y,m_1)=m_0\,\breve g_{x,y}(m_1/m_0)$ for $m_0>0$, and $\tilde c_L(x,0;y,m_1)=\infty\1_{\{m_1>0\}}$.
    Moreover, $c_L$ and $\tilde c_L$ are lower semianalytic, hence universally measurable, functions on $(\R^d\times[0,\infty))^2$.
\end{lem}
\begin{proof}
Let $m_0>0$.
In the definition of $\tilde c_L$, a part with $m_0^a=0<m_1^a$ has infinite cost, and a part with $m_0^a=m_1^a=0$ has zero cost.
Hence, writing $m_0^a=\theta m_0$, $m_0^b=(1-\theta)m_0$ and using~\eqref{eq:cL_F},
\[\tilde c_L(x,m_0;y,m_1)=m_0\inf\big\{\theta g_{x,y}(s_a)+(1-\theta)g_{x,y}(s_b):\,\theta\in[0,1],\,\theta s_a+(1-\theta)s_b=m_1/m_0\big\},\]
and the right-hand side equals $m_0\breve g_{x,y}(m_1/m_0)$ by Carath\'eodory's theorem in dimension one (cf.~\cite[Proposition 4.2]{chizat2018unbalanced}).
The case $m_0=0$ is clear.
Finally, $c_L$ and $\tilde c_L$ are infima, over $\omega\in\hat\Omega$ and over $(\theta,\omega^a,\omega^b)\in[0,1]\times\hat\Omega^2$ respectively, of Borel functions, which are lower semianalytic by~\cite[Proposition 7.47]{bertsekas1972stochastic}.
\end{proof}
In particular, the integral defining $C_{\rm stat}$ is well defined, and the integrand $\tilde c_L(x,\cdot;y,\cdot)$ is convex and positively $1$-homogeneous.

\begin{proof}[Proof of Theorem~\ref{thm:dyn_static}]
\emph{(i)}
Let $\dbP\in\hat\cP_{ad}(\mu,\nu)$ with $\hat J(\dbP)<\infty$, with characteristic $v_t=(0,\beta_t,\gamma_t)$.
Then $X_t=X_0+\int_0^t\beta_s\,\dd s$, and $\dbE^\dbP\int_0^1(\abs{\beta_t}+\gamma_t)Y_t\,\dd t\leq\mu(\R^d)\hat I(\dbP)<\infty$.
Let $\rho_t:=\hat\mu^\dbP_t$, and define the measures $\omega_t$, $\zeta_t$ by
\[\langle\varphi,\omega_t\rangle:=\dbE^\dbP\big[\varphi(X_t)\beta_tY_t\big],\qquad\langle\varphi,\zeta_t\rangle:=\dbE^\dbP\big[\varphi(X_t)\gamma_tY_t\big],\quad\varphi\in\cC_b(\R^d),\]
and $\rho:=\rho_t\,\dd t$, $\omega:=\omega_t\,\dd t$, $\zeta:=\zeta_t\,\dd t$, which are finite measures on $[0,1]\times\R^d$.
If $\rho(B)=0$ for a Borel set $B$, then $\1_B(t,X_t)Y_t=0$, $\dd t\otimes\dd\dbP$-a.e., and since $Y>0$, we get $\omega(B)=\zeta(B)=0$; hence $\omega,\zeta\ll\rho$.
The map $t\mapsto\rho_t$ is weakly continuous by dominated convergence, since $X$ is continuous and $\sup_tY_t\leq\mu(\R^d)\vee Y_1$ is integrable, as $Y$ is monotone and $\dbE^\dbP[Y_1]=\nu(\R^d)<\infty$ by $\hat\mu^\dbP_1=\nu$.
For $\varphi\in\cC_c^1(\R^d)$, the product rule gives
\[\varphi(X_t)Y_t=\varphi(X_0)Y_0+\int_0^t\big(D\varphi(X_s)\cdot\beta_s+\kappa\gamma_s\varphi(X_s)\big)Y_s\,\dd s,\]
and taking expectations shows that $(\rho,\omega,\zeta)$ solves~\eqref{continuity_equation}, with $\rho_0=\mu$ and $\rho_1=\nu$.
Hence, $(\rho,\omega,\zeta)\in\cE(\mu,\nu)$.
Finally, for a.e.\ $t$ with $\rho_t(\R^d)>0$, let $\dbQ_t:=Y_t\,\dd\dbP/\dbE^\dbP[Y_t]$.
Then
\[\frac{\dd\omega}{\dd\rho}(t,X_t)=\dbE^{\dbQ_t}[\beta_t\mid X_t],\qquad\frac{\dd\zeta}{\dd\rho}(t,X_t)=\dbE^{\dbQ_t}[\gamma_t\mid X_t],\quad\dbQ_t\text{-a.s.},\]
and Jensen's inequality for the convex lower semicontinuous function $L(t,x,\cdot)$, applied under a regular conditional distribution of $(\beta_t,\gamma_t)$ given $X_t=x$ under $\dbQ_t$ (which has a finite first moment for $\rho_t$-a.e.\ $x$ and a.e.\ $t$, as $\dbE^\dbP\int_0^1(\abs{\beta_t}+\gamma_t)Y_t\,\dd t<\infty$), yields
\[\dbE^\dbP\big[L(t,X_t,\beta_t,\gamma_t)Y_t\big]\geq\int_{\R^d}L\Big(t,x,\frac{\dd\omega}{\dd\rho}(t,x),\frac{\dd\zeta}{\dd\rho}(t,x)\Big)\,\rho_t(\dd x).\]
Integrating over $t\in[0,1]$, we obtain $\hat J(\dbP)\geq J_{\rm dyn}(\rho,\omega,\zeta)\geq C_{\rm dyn}(\mu,\nu)$, which proves (i).

\emph{(ii)}
By (i), it remains to show $\hat C_D(\mu,\nu)\leq C_{\rm dyn}(\mu,\nu)$.
Let $(\rho,\omega,\zeta)\in\cE(\mu,\nu)$ with $J_{\rm dyn}(\rho,\omega,\zeta)<\infty$.
Then $g:=\dd\zeta/\dd\rho\in[0,\bar\gamma]$ $\rho$-a.e., and we fix Borel versions $b$ of $\dd\omega/\dd\rho$ and $g$ of $\dd\zeta/\dd\rho$ with $g(t,x)\in[0,\bar\gamma]$ for all $(t,x)$.
By~\eqref{eq:quadratic_coercivity},
\[\int_{[0,1]\times\R^d}\big(\abs{b}^2+\abs{\kappa g}^2\big)\,\dd\rho\leq\big(C+\kappa^2\bar\gamma^2\big)\rho([0,1]\times\R^d)+C\,J_{\rm dyn}(\rho,\omega,\zeta)<\infty.\]
Moreover, \eqref{continuity_equation} implies $\partial_t\rho_t+\nabla\cdot(b\rho_t)=\kappa g\rho_t$ in $\cD'((0,1)\times\R^d)$, by the density of linear combinations of $\psi(t)\varphi(x)$ in $\cC_c^\infty((0,1)\times\R^d)$.
The curve $t\mapsto\rho_t$ is narrowly continuous: indeed, for $\varphi\in\cC_c^1(\R^d)$, $t\mapsto\langle\varphi,\rho_t\rangle$ is absolutely continuous with derivative bounded by $\norm{\varphi}_{\cC^1}\int(\abs{b}+\abs{\kappa}g)(t,\cdot)\,\dd\rho_t\in L^1(0,1)$, hence $t\mapsto\rho_t$ is vaguely continuous.
Testing with $\chi_R(x):=\chi(x/R)$, where $\chi\in\cC_c^1(\R^d)$, $\1_{B_1}\leq\chi\leq\1_{B_2}$, and letting $R\to\infty$ by dominated convergence (as $\abs{D\chi_R}\leq\norm{D\chi}_\infty/R$), we get $\rho_t(\R^d)-\rho_s(\R^d)=\kappa\int_s^t\int g\,\dd\rho_u\,\dd u$, so that the total mass is continuous in $t$.
Vague continuity together with continuity of the total mass yields narrow continuity, as required in~\cite[Theorem 1.1]{almi2026lagrangian}.
By the superposition principle of~\cite[Theorem 1.1]{almi2026lagrangian}, applied with $v=b$, $w=\kappa g$, there exists a probability measure $\eta$ on $\cC([0,1];\mathfrak C[\R^d])$, where $\mathfrak C[\R^d]$ denotes the geometric cone over $\R^d$, such that:
(1) $\eta$ is concentrated on absolutely continuous curves $c=[x_c,r_c]$ with $x_c'(t)=b(t,x_c(t))$ and $k_c'(t)=\kappa g(t,x_c(t))k_c(t)$ for a.e.\ $t\in r_c^{-1}(0,\infty)$, where $k_c:=r_c^2$;
(2) $\int\varphi(x_c(t))r_c(t)^2\,\eta(\dd c)=\langle\varphi,\rho_t\rangle$ for all $t\in[0,1]$ and $\varphi\in\cC_b(\R^d)$.
By a monotone class argument and Fubini's theorem, (2) extends to
\begin{equation}\label{eq:superposition_borel}
    \int\int_0^1h\big(t,x_c(t)\big)r_c(t)^2\,\dd t\,\eta(\dd c)=\int_{[0,1]\times\R^d}h\,\dd\rho,\quad h\geq0\text{ Borel}.
\end{equation}

Since $\abs{\kappa g}\leq\abs{\kappa}\bar\gamma$, the mass of a curve can neither vanish nor appear.
Indeed, let $c$ satisfy (1) with $r_c(0)>0$, and let $\tau:=\inf\{t:\,r_c(t)=0\}$.
On $[0,\tau)$, $\log k_c$ is locally absolutely continuous with derivative bounded by $\abs\kappa\bar\gamma$, so $k_c\geq k_c(0)c_*$ on $[0,\tau)$, and, by continuity, $\tau>1$.
Similarly, if $r_c(0)=0$ and $r_c(t_1)>0$, then, with $a:=\sup\{t<t_1:\,r_c(t)=0\}$, we get $k_c\geq k_c(t_1)c_*$ on $(a,t_1]$, which contradicts $k_c(a)=0$; hence $r_c\equiv0$.
Thus, for $\eta$-a.e.\ $c$ with $r_c(0)>0$, $r_c$ is bounded away from $0$ on $[0,1]$, so that $x_c$ is continuous on $[0,1]$, and the cone distance controls $\abs{x_c(t)-x_c(s)}$ locally, so that $x_c$ is absolutely continuous; moreover,
\[x_c(t)=x_c(0)+\int_0^tb\big(s,x_c(s)\big)\,\dd s,\qquad r_c(t)^2=r_c(0)^2\exp\Big(\kappa\int_0^tg\big(s,x_c(s)\big)\,\dd s\Big),\quad t\in[0,1].\]
Here $\int_0^1\abs{b(s,x_c(s))}\,\dd s<\infty$ for $\eta$-a.e.\ such $c$, by~\eqref{eq:superposition_borel} with $h=\abs{b}$ and $r_c^2\geq c_*r_c(0)^2$.

Let $\Theta:=\{c:\,r_c(0)>0\}$; by (2) with $\varphi\equiv1$ and $t=0$, $\int r_c(0)^2\,\eta(\dd c)=m$.
Let $\hat\dbP\in\cP(\hat\Omega)$ be the image of the probability measure $m^{-1}r_c(0)^2\1_\Theta(c)\,\eta(\dd c)$ under the map
\[c\mapsto\Big(x_c(t),\int_0^tg\big(s,x_c(s)\big)\,\dd s\Big)_{t\in[0,1]}.\]
Under $\hat\dbP$, we have $X_t=X_0+\int_0^tb(s,X_s)\,\dd s$ and $\Gamma_t=\int_0^tg(s,X_s)\,\dd s$, so that (i) of Definition~\ref{admissible_canonical_classical} holds with the predictable characteristic $v_t:=(0,b(t,X_t),g(t,X_t))\in\cA$ and $W$ arbitrary.
Since $r_c(t)^2=r_c(0)^2\exp(\kappa\Gamma_t)$ on $\Theta$ and $r_c\equiv0$ off $\Theta$, \eqref{eq:superposition_borel} gives, for all Borel $h\geq0$,
\[\dbE^{\hat\dbP}\Big[\int_0^1h(t,X_t)Y_t\,\dd t\Big]=\int\int_0^1h\big(t,x_c(t)\big)r_c(t)^2\,\dd t\,\eta(\dd c)=\int h\,\dd\rho,\]
and similarly, by (2), $\dbE^{\hat\dbP}[\varphi(X_t)Y_t]=\langle\varphi,\rho_t\rangle$ for every $t$.
Hence $X_0\sim\mu/m$, $\hat\mu^{\hat\dbP}_1=\nu$, $\hat I(\hat\dbP)\leq m^{-1}\int(\abs{b}+g)\,\dd\rho<\infty$, and $\hat J(\hat\dbP)=\int L(t,x,b,g)\,\dd\rho=J_{\rm dyn}(\rho,\omega,\zeta)$.
Since $\dbE^{\hat\dbP}[\sup_t\abs{X_t}]\leq\langle\abs\cdot,\mu\rangle/m+c_*^{-1}m^{-1}\int\abs{b}\,\dd\rho<\infty$ and $\Gamma\leq\bar\gamma$, we have $\hat\dbP\in\cP_1(\hat\Omega)$, and thus $\hat\dbP\in\hat\cP_{ad}(\mu,\nu)$.
Therefore $\hat C_D(\mu,\nu)\leq J_{\rm dyn}(\rho,\omega,\zeta)$, which proves (ii).

\emph{(iii)}
\emph{Step 1: $C_{\rm stat}(\mu,\nu)\leq\hat C_D(\mu,\nu)$.}
Let $\hat\dbP\in\hat\cP_{ad}(\mu,\nu)$ with $\hat J(\hat\dbP)<\infty$.
As $\alpha\equiv0$, $\hat\dbP$-a.s.\ the path $(X,\Gamma)$ is absolutely continuous with $(\dot X_t,\dot\Gamma_t)=(\beta_t,\gamma_t)$ for a.e.\ $t$, so that $\hat J(\hat\dbP)=m\,\dbE^{\hat\dbP}[F(X,\Gamma)]$.
Define the measures on $\R^d\times\R^d$
\[\pi_0:=m\,(X_0,X_1)_\#\hat\dbP,\qquad\pi_1(A):=m\,\dbE^{\hat\dbP}\big[\1_A(X_0,X_1)\exp(\kappa\Gamma_1)\big].\]
Since $X_0\sim\mu/m$ and $\hat\mu^{\hat\dbP}_1=\nu$, $(\pi_0,\pi_1)\in\Pi(\mu,\nu)$, and $\pi_1=\theta\pi_0$ with $\theta(X_0,X_1)=\dbE^{\hat\dbP}[\exp(\kappa\Gamma_1)\,|\,X_0,X_1]$.
Using Lemma~\ref{lem:static_cost} with $\lambda=\pi_0$, Jensen's inequality for the convex function $\breve g_{x,y}$ under a regular conditional distribution of $\exp(\kappa\Gamma_1)$ given $(X_0,X_1)$, then $\breve g\leq g$ and~\eqref{eq:cL_F}, we get
\[C_{\rm stat}(\mu,\nu)\leq m\,\dbE^{\hat\dbP}\big[\breve g_{X_0,X_1}(\theta(X_0,X_1))\big]\leq m\,\dbE^{\hat\dbP}\big[g_{X_0,X_1}(\exp(\kappa\Gamma_1))\big]\leq m\,\dbE^{\hat\dbP}[F(X,\Gamma)]=\hat J(\hat\dbP).\]

\emph{Step 2: $\hat C_D(\mu,\nu)\leq C_{\rm stat}(\mu,\nu)$ if $\bar\gamma<\infty$ and~\eqref{eq:linear_coercivity} holds.}
Let $(\pi_0,\pi_1)\in\Pi(\mu,\nu)$ with finite cost, $\lambda:=\pi_0+\pi_1$, and $f_i:=\dd\pi_i/\dd\lambda$, $i=0,1$.
By Lemma~\ref{lem:static_cost}, $f_1=0$ $\lambda$-a.e.\ on $\{f_0=0\}$, and $\breve g_{x,y}(f_1/f_0)<\infty$ $\lambda$-a.e.\ on $\{f_0>0\}$.
On $\{f_0>0\}\times[0,1]\times\hat\Omega^2$, consider the Borel function (with $0\cdot\infty:=0$)
\[G(x,y,\theta,\omega^a,\omega^b):=\theta F(\omega^a)+(1-\theta)F(\omega^b)\]
if $X^a_0=X^b_0=x$, $X^a_1=X^b_1=y$ and $\theta \exp(\kappa\Gamma^a_1)+(1-\theta)\exp(\kappa\Gamma^b_1)=f_1(x,y)/f_0(x,y)$, and $G:=\infty$ otherwise.
By~\eqref{eq:cL_F} and the proof of Lemma~\ref{lem:static_cost}, $\inf_{\theta,\omega^a,\omega^b}G(x,y,\cdot)=\breve g_{x,y}(f_1/f_0)$.
Let $\varepsilon>0$.
By the measurable selection theorem~\cite[Proposition 7.50]{bertsekas1972stochastic}, there exists a universally measurable map $(x,y)\mapsto(\theta,\omega^a,\omega^b)(x,y)$ such that, $\lambda$-a.e.\ on $\{f_0>0\}$,
\[G\big(x,y,\theta(x,y),\omega^a(x,y),\omega^b(x,y)\big)\leq\breve g_{x,y}(f_1/f_0)+\varepsilon.\]
Define $\hat\dbP\in\cP(\hat\Omega)$ by
\[\hat\dbP:=\frac1m\int\Big(\theta(x,y)\,\delta_{\omega^a(x,y)}+\big(1-\theta(x,y)\big)\,\delta_{\omega^b(x,y)}\Big)\,\pi_0(\dd x,\dd y).\]
Then $\hat\dbP$-a.s., $F(X,\Gamma)<\infty$, so that $(X,\Gamma)$ is absolutely continuous with $\Gamma_0=0$, and~\eqref{canonical_decomposition} holds with $\sigma\equiv0$ and the predictable characteristic $v_t:=\big(0,\dot X_t,(\dot\Gamma_t\vee0)\wedge\bar\gamma\big)\in\cA$.
Since the first marginal of $\pi_0$ is $\mu$, $X_0\sim\mu/m$.
Moreover, for $\varphi\in\cC_b(\R^d)$,
\[\dbE^{\hat\dbP}[\varphi(X_1)Y_1]=\int\varphi(y)\Big(\theta \exp(\kappa\Gamma^a_1)+(1-\theta)\exp(\kappa\Gamma^b_1)\Big)f_0\,\dd\lambda=\int\varphi(y)f_1\,\dd\lambda=\langle\varphi,\nu\rangle,\]
and, by Lemma~\ref{lem:static_cost},
\[\hat J(\hat\dbP)=m\,\dbE^{\hat\dbP}[F(X,\Gamma)]=\int G\big(x,y,\theta,\omega^a,\omega^b\big)f_0\,\dd\lambda\leq\int\tilde c_L(x,f_0;y,f_1)\,\dd\lambda+\varepsilon m.\]
By~\eqref{eq:linear_coercivity} and $c_*\leq \exp(\kappa\Gamma)\leq c_*^{-1}$, $\hat I(\hat\dbP)\leq c_*^{-1}\dbE^{\hat\dbP}\int_0^1\big(C+\bar\gamma+CL(t,X_t,\dot X_t,\dot\Gamma_t)\big)\,\dd t\leq c_*^{-1}(C+\bar\gamma)+Cc_*^{-2}m^{-1}\hat J(\hat\dbP)<\infty$, and $\dbE^{\hat\dbP}[\sup_t\abs{X_t}]\leq\langle\abs\cdot,\mu\rangle/m+\dbE^{\hat\dbP}\int_0^1\abs{\dot X_t}\,\dd t<\infty$.
Hence $\hat\dbP\in\hat\cP_{ad}(\mu,\nu)$, and, as $\varepsilon>0$ and $(\pi_0,\pi_1)$ are arbitrary, $\hat C_D(\mu,\nu)\leq C_{\rm stat}(\mu,\nu)$.

Hence $C_{\rm stat}(\mu,\nu)=\hat C_D(\mu,\nu)$ under the assumptions of (iii).
Finally, \eqref{eq:quadratic_coercivity} implies~\eqref{eq:linear_coercivity}, since $\abs\beta\leq1+\abs\beta^2$, so that, under the assumptions of (ii), $C_{\rm stat}(\mu,\nu)=\hat C_D(\mu,\nu)=C_{\rm dyn}(\mu,\nu)$.
\end{proof}

\bibliographystyle{plain}
\bibliography{myref}

\end{document}